\documentclass[11pt,a4paper]{article}
\usepackage[T1]{fontenc}
\usepackage[utf8]{inputenc}
\usepackage{lmodern,microtype}
\usepackage[margin=27mm]{geometry}
\usepackage{amsmath,amssymb,amsthm,mathtools}
\usepackage{booktabs,array,longtable}
\usepackage{tikz}
\usetikzlibrary{arrows.meta,positioning}
\usepackage[colorlinks=true,linkcolor=blue!45!black,citecolor=blue!45!black,urlcolor=blue!45!black]{hyperref}
\usepackage[nameinlink,noabbrev]{cleveref}
\usepackage{enumitem}
\setlist{itemsep=3pt,topsep=5pt}
\numberwithin{equation}{section}
\newtheorem{theorem}{Theorem}[section]
\newtheorem{proposition}[theorem]{Proposition}
\newtheorem{corollary}[theorem]{Corollary}
\newtheorem{lemma}[theorem]{Lemma}
\theoremstyle{definition}
\newtheorem{definition}[theorem]{Definition}

\newtheorem{remark}[theorem]{Remark}
\newcommand{\Q}{\mathbb Q}
\newcommand{\C}{\mathbb C}
\newcommand{\N}{\mathbb Z_{\ge0}}
\newcommand{\dd}{\mathrm d}

\newcommand{\OEIS}[1]{\href{https://oeis.org/#1}{\texttt{#1}}}
\newcommand{\fall}[2]{#1^{\underline{#2}}}

\title{\textbf{Mapping the OEIS:}\\
A Forest of Generating Functions and Their Projections}
\hypersetup{pdftitle={Mapping the OEIS: A Forest of Generating Functions and Their Projections},pdfsubject={Consolidated draft 22, 14 December 2026}}
\author{Sergii Voloshyn}
\date{Consolidated draft 22 -- 14 December 2026}

\begin{document}
\maketitle
\begin{abstract}
We construct a certified network of multivariate generating functions,
their coefficient projections, and explicit operator transitions. The
network provides a structural layer over a specified part of the OEIS,
recovering shared constructions and transferring mathematical information
between their projections. Its central question is how algebraicity and Liouvillianity
change under these operations, and which additional information is
provided by argument symmetries and compatible differential systems.
Starting from classical prescribed-arity plane-tree functions, we prove
that every positive two-direction coefficient ray of a mixed-arity
parent is D-finite and non-Liouvillian, and determine its minimal
differential order. Fixed coefficient sections are algebraic. For
adjacent arities an explicit Euler operator identity transfers
non-Liouvillianity to every positive coefficient ray of the Geode.
For inverse-Euler companions, algebraicity is equivalent to exactness
of a meromorphic differential on a specified Kummer covering; residue
and genus-one pole-space arguments give explicit classifications and
obstructions. Reciprocal-root repacking yields exchange-symmetric
logarithmic branches and algebraic quotient functions of exact degrees
$3,4,5,\ldots$. Intersecting factorial and Narayana Hadamard families
connect classical arrays while exhibiting a change of analytic class.
A descended Appell family has a common argument group of order twelve
and one cubic parameter-step recursion, yet contains algebraic,
logarithmic Liouvillian, and non-Liouvillian infinite chains. Two
icosahedral constructions distinguish finite argument actions from
geometric monodromy: an algebraic tree section has degree six and
monodromy $A_5$, whereas a projectively $A_5$-invariant rational parent
has an integer coefficient diagonal of degree twenty and monodromy $S_6$.
The classical tree and Geode interpretations are used as established
input. The accompanying register records 50 relations involving
37 distinct OEIS entries. These results classify specified operations and parameter
chains, rather than all generating functions or all equivariant
differential systems.
\end{abstract}

\section{Introduction}

Many entries of the On-Line Encyclopedia of Integer Sequences
(OEIS)~\cite{OEIS} arise as different readings of one coefficient array.
An axis, a fixed row, a weighted row sum, and a diagonal may all produce
recognizable sequences. Recovering the common array records more information
than a list of pairwise numerical coincidences. It also raises a structural
question: which operations preserve algebraicity, and which turn an
algebraic multivariate function into a transcendental univariate one?

There are two related tasks. The constructive task is to recover shared
parents and prove the relations between their readings. The analytic
task is to determine how those relations preserve or change the class
of a selected germ: algebraic, Liouvillian, or non-Liouvillian. Argument
covariance and differential constraints are recorded separately, since
the same argument group can occur in all three classes. Thus the
classification objects used here are specified parents or uniform
families, with their selected germs, gradings, and certified operations;
the OEIS identifiers provide addresses for particular projections.
This is a network of typed relations, not a proposed partition of all
sequences by an abstract group alone.

Our starting objective is \emph{OEIS cartography}: to associate sequences
and triangles with specified projections of common generating functions,
and then to connect those functions by explicit transformations and
recursions. We use the phrase \emph{a forest of generating functions} for
this organization. Some branches are literal generating functions of
forests of trees. The atlas itself is a labelled directed graph with
merging branches and cross-connections, rather than a forest in the
graph-theoretic sense.

The proposed architecture is a structural layer built on top of the
OEIS. The OEIS supplies the source corpus of entries, definitions,
interpretations, formulas, and references. The new layer organizes a
specified part of that corpus around shared generating functions and
certified constructive relations. The primary objective is mathematical
understanding: to expose shared constructions, explain relations between
apparently separate entries, and transfer identities and analytic
obstructions along certified operations. The original entries remain
individually addressable projections with their own interpretations.

Three possible benefits should be distinguished. Structural understanding
is the subject of this article. Shorter descriptions of a fixed corpus
would require an explicit common encoding and accounting for extraction
rules and certificates. Lower computation time, memory use, or storage
would require implemented algorithms and benchmarks. A shared parent can
enable reuse without guaranteeing either form of economy; some projections
are easier to compute directly. Description savings and computational
savings are therefore possible consequences to investigate, rather than
assumptions on which the mathematical results depend.

To make such grouping meaningful, we impose the following admission
criteria within a declared parent class and a declared collection of
operations.
\begin{enumerate}
\item \emph{An independently specified parent.} A parent must have a
finite mathematical description, such as an algebraic equation with a
selected branch, a coefficient formula, or a differential system with
normalization data selecting the germ. Its definition must not merely
concatenate the coefficient lists of the entries to be grouped. Parent
families must be uniformly specified in their parameters.
\item \emph{Explicit extraction rules.} Each attached entry must be
obtained by a stated operation from the chosen collection: for example,
a section, diagonal or ray, a justified specialization, a weighted sum,
or a specified differential or inverse-Euler operation. Index offsets,
regradings, normalizations, and the existence of the resulting formal
series are part of the rule. Operations depending on arbitrary imported
coefficient tables are excluded.
\item \emph{An infinite certificate.} An identity of functions, an
all-index coefficient identity, or another exact certificate must prove
the correspondence. Matching a finite prefix is a discovery tool and
does not establish an atlas edge. Unproved candidates are stored with a
different status.
\item \emph{Typed relations and preserved provenance.} Sharing a parent,
having equal projections, belonging to a parameter chain, and being
related by a change of arguments are distinct relations. The relevant
grading, combinatorial meaning, branch data, and source OEIS identifier
are retained. Two parents sharing one projection are connected, not
identified on that evidence alone; an entry may have more than one
certified parent.
\item \emph{Constructive reuse.} A family description and its operations
must allow further coefficients, admissible projections, or parameter
members to be derived without storing each one as a new independent
input. An infinite prolongation is not required for every node; finite
branches and presently isolated nodes remain legitimate objects.
\end{enumerate}
Under these criteria the primary navigation object is a parent with its
projection and transition data. Many sequence records can then be read
as addresses in a common object. This organization records shared
structure while preserving the source entries. The present article
constructs and proves such relations in concrete families; it does not
implement a complete database service or establish a compression rate
or computational speedup. A unique canonical parent or a partition of
all OEIS entries into disjoint families is not assumed.

One example shows what such a record adds. For the binary--ternary
Geode, summing coefficients of equal total degree gives \OEIS{A034015},
an algebraic series. Retaining only equal indices gives \OEIS{A383440}.
An explicit differential relation to the tree diagonal \OEIS{A383439}
proves that this second series is non-Liouvillian. The distinction
depends on how the same array, \OEIS{A383453}, is read.

The first phase developed here concentrates on one- and two-argument
parents and their certified projections. The general finite-arity notation
below allows later extensions, but a systematic theory of higher-dimensional
amalgamation is reserved for a subsequent study. Within the present phase,
discrete argument actions and compatible finite-order linear differential
systems form the main constructive sector. Operators are taken over the
specified rational function field, with any algebraic extension stated
explicitly; arbitrary function-dependent coefficients would make operator
existence an empty criterion. Compatibility means that the argument action,
including its prescribed multiplier, transports the defining operator
system to an equivalent system. Branch selection and normalization remain
additional data. An arbitrary finite differential constraint need not be
holonomic or determine a germ: every function of $x$ alone satisfies
$\partial_yF=0$. Picard--Vessiot conclusions are used only in the stated
finite-rank linear settings, with regularity hypotheses where needed.
The examples are certified instances of this programme, not a classification
of every discrete group or every compatible operator in two variables.

The architecture also retains objects outside this main sector. An entry
may be non-D-finite, may have no known argument symmetry, or may presently
have no certified family connection. Such entries remain legitimate nodes;
finite branches and isolated nodes are allowed. Analytic class, argument
symmetry, and family membership are independent records. A proof that a
symmetry group is trivial within a specified transformation class is
stronger than a record that no symmetry has yet been found.

Continuous argument groups are not ruled out by the number of variables.
For example,
\[
 F(x,y)=\frac1{1-xy},\qquad
 F(\lambda x,\lambda^{-1}y)=F(x,y),\quad \lambda\in\mathbb C^*,
\]
with infinitesimal equation $(x\partial_x-y\partial_y)F=0$.
The focus on discrete groups is a scope choice. Additional continuous
symmetry can be recorded without undertaking its systematic classification
in this article.

The dimension of a coefficient array is not restricted to two.
OEIS already records higher-dimensional arrays through specified
one-dimensional enumerations: for example, the tetrahedron
\OEIS{A144626} uses the ordering of triples in \OEIS{A144625},
while \OEIS{A260617} reads a three-dimensional array by shells.
Our organizing object is a graded multivariate series
\begin{equation}\label{eq:multivar-atlas}
 F(\mathbf z)=\sum_{\mathbf n\in\mathbb Z_{\ge0}^{d}}
 a_{\mathbf n}\mathbf z^{\mathbf n},\qquad d\ge1,
\end{equation}
together with its defining relations and specified extraction
operations. Each finite number of arguments is allowed. This
records the multi-index structure directly and links different
enumerations, sections, diagonals, and weighted sums to a common
parent. The grading and the extraction rule remain part of every
identification; the generating function alone does not prescribe
how an array is flattened.

Most detailed classifications in this paper concern one- and
two-variable examples. The prescribed-arity parent below and
its coefficient formula already allow any finite set of arities;
the finite atlas also includes a three-arity section. Extending
the cartography to more arguments is therefore a natural next
stage, including functions that retain several combinatorial
statistics, physical couplings, or sources simultaneously.
The number of arguments, the dimension of physical space, and
the index of a generating-function hierarchy are separate data.

The initial class is deliberately concrete:
\begin{equation}\label{eq:universal-intro}
 T_{\mathcal A}(\mathbf z)=1+\sum_{j\in\mathcal A}z_j
 T_{\mathcal A}(\mathbf z)^j,\qquad T_{\mathcal A}(\mathbf0)=1,
\end{equation}
where $\mathcal A$ is a finite set of positive integers. The equation
encodes plane rooted trees with allowed nonzero outdegrees in $\mathcal A$.
The familiar Fuss--Catalan functions are its one-arity sections.

The coefficient formulas behind \eqref{eq:universal-intro} belong to the
classical theory of Lagrange inversion, functional composition, and
prescribed tree degrees; see Raney~\cite{Raney} and Gessel~\cite{Gessel}.
Wildberger and Rubine~\cite{WildbergerRubine} study the corresponding
hyper-Catalan array and its Geode factorization.
Rubine~\cite{Rubine} develops recurrences for those arrays.
The Geode already has exact combinatorial interpretations: Gessel
gives nonnegative lattice-path prefixes, and Gossow gives ordered
trees with an eligible marked leaf~\cite{GesselGeode,GossowGeode}.
Section~6 places these known interpretations alongside the forest
decomposition used for the atlas; no new solution of an open Geode
interpretation problem is claimed.
Logarithmic Catalan companions and their combinatorial interpretations
are treated by Jansen and Kolesnikov~\cite{JansenKolesnikov}.
The present draft uses these results as a foundation. It does not claim
the hyper-Catalan formulas or the identification of the binary--ternary
array with \OEIS{A104978} as new.

A second foundation is the pair of Narayana--GWW hierarchies
in~\cite{VoloshynRecursions}, using the published version of
20 November 2026. In that work the reduced hierarchy is algebraic
at every order, the self-dual hierarchy is obtained by finitely many
quadratures, and its distinguished members are proved transcendental
for all orders $p\ge4$. Below we transfer the algebraic-covering and
inverse-differential mechanism to companions of the classical
mixed-arity functions. This gives explicit algebraic cases, a
logarithmic obstruction, and an elliptic obstruction.

Two additional array constructions provide a separate test of
this philosophy. The power-sum factorial family recorded in
\OEIS{A111910} passes through Pascal, Narayana, the self-dual GWW
square array, and squared Narayana numbers. It intersects the
Hadamard-power family of Narayana at two nodes. A polynomial
reflection criterion exhibits projective $S_3$ covariance for their
Horn systems, while a certified fourth-Franel bridge proves a
non-Liouvillian projection at the squared-Narayana node. These
examples do not identify the two array constructions with the
published differential-order hierarchy.

The main results fall into three connected parts.
\begin{enumerate}
\item \emph{Constructive relations between classical parents and projections.}
Mixed-arity rows and columns are derivatives of powers of one-arity
functions, including negative-power and logarithmic cases. Unary
extension produces explicit differential recursions and Horn systems.
Certified ray coincidences connect distinct parents without identifying
them. Bounded-arity chains connect Motzkin, Catalan, and little
Schr\"oder functions. The finite atlas records the extraction rule and
indexing convention for every identified OEIS entry.
\item \emph{Analytic separation under specified operations.}
Every positive two-direction ray of a mixed-arity tree parent is
non-Liouvillian, with a uniform minimal-order formula
(\cref{thm:rays-nonliouv} and \cref{cor:ray-minimal-order}). The obstruction
extends to the Geode for adjacent arities
(\cref{cor:geode-rays}). Inverse-Euler companions admit
an exactness criterion on a Kummer covering, giving algebraic,
logarithmic, and elliptic-quadrature cases. The cyclic transfer
principle relates this criterion to a prescribed character and
vanishing order. The squared-Narayana example connects factorial and
Hadamard constructions and supplies a non-Liouvillian projection.
\item \emph{Symmetry as additional structure, rather than an analytic classifier.}
An obstruction to diagonal symmetrization in the original mixed-arity
coordinates motivates reciprocal-root repacking. The latter gives an
exchange symmetry, a half-Euler bridge, and exact algebraic quotient
degrees. A common order-twelve argument action and cubic shift coexist
with three different analytic chains in the Appell family. Finally,
the degree-six $A_5$ tree section and the degree-twenty $S_6$ diagonal
of an $A_5$-invariant rational parent separate argument symmetry,
monodromy, algebraicity, and solvability by radicals.
\end{enumerate}
All these statements concern the specified class and operations.
The new argument-action examples are reference nodes alongside the
combinatorial atlas; no integer interpretation is imposed on every
coefficient array. A general classification of argument symmetries or
of all possible differential recursions remains outside the scope.

\section{The coefficient atlas of prescribed arities}

All formal series are over $\Q$ unless stated otherwise. A branch is
selected by its formal expansion at the origin; this choice remains
part of the data when algebraic equations are transformed.

\begin{definition}
For a finite nonempty set $\mathcal A\subseteq\{1,2,\ldots\}$,
let $T_{\mathcal A}$ denote the unique formal solution of
\eqref{eq:universal-intro}. For a multi-index
$\mathbf m=(m_j)_{j\in\mathcal A}$ set
\begin{equation}\label{eq:statistics}
 N=\sum_jm_j,\qquad E=\sum_jjm_j,\qquad
 V=\sum_j(j-1)m_j=E-N.
\end{equation}
\end{definition}
Uniqueness follows recursively in total degree. A tree counted by
$\mathbf m$ has $N$ internal vertices, $E$ edges, and $V+1$ leaves.

\begin{proposition}[Classical coefficient formula]\label[proposition]{prop:coeff}
For every positive integer $r$,
\begin{equation}\label{eq:forest-coeff}
 [\mathbf z^{\mathbf m}]T_{\mathcal A}^{\,r}
 =\frac{r(E+r-1)!}{\bigl(\prod_jm_j!\bigr)(V+r)!}.
\end{equation}
The power $T_{\mathcal A}^r$ enumerates ordered forests with $r$
components. Formula \eqref{eq:forest-coeff} includes the empty forest
of internal vertices, whose coefficient is $1$.
\end{proposition}
\begin{proof}
Adjoin $t$, write $W=T_{\mathcal A}(t\mathbf z)-1$, and observe that
$W=t\sum_jz_j(1+W)^j$. For $N>0$, Lagrange inversion gives
\[
 [t^N](1+W)^r
 =\frac rN[u^{N-1}](1+u)^{r-1}
       \left(\sum_jz_j(1+u)^j\right)^N.
\]
The coefficient of $\mathbf z^{\mathbf m}$ in the last power is
$N!(1+u)^E/\prod_jm_j!$. Taking the remaining coefficient yields
\eqref{eq:forest-coeff}. The case $N=0$ is immediate.
\end{proof}

For $\mathcal A=\{p\}$ we write $C_p(t)$:
\begin{equation}\label{eq:fuss}
 C_p=1+tC_p^p,\qquad
 [t^n]C_p=\frac{(pn)!}{n!((p-1)n+1)!}.
\end{equation}
The one-arity anchors $C_2,C_3,C_4,C_5$ are respectively
\OEIS{A000108}, \OEIS{A001764}, \OEIS{A002293}, and
\OEIS{A002294}, with the constant coefficient indexed by zero.

For $\mathcal A=\{p,q\}$, $2\le p<q$, write
\begin{equation}\label{eq:mixed}
 H_{p,q}(x,y)=1+xH_{p,q}^{p}+yH_{p,q}^{q}.
\end{equation}
Its coefficients are
\begin{equation}\label{eq:mixed-coeff}
 c_{m,n}^{p,q}=[x^my^n]H_{p,q}
 =\frac{(pm+qn)!}{m!\,n!\,((p-1)m+(q-1)n+1)!}.
\end{equation}

\begin{proposition}\label[proposition]{prop:degree}
The algebraic degree of $H_{p,q}$ over $\Q(x,y)$ is $q$.
The formal sections $H_{p,q}(x,0)$ and $H_{p,q}(0,y)$ have
degrees $p$ and $q$, respectively.
\end{proposition}
\begin{proof}
Over $\Q(x)$ the relation between $u=H_{p,q}$ and $y$ is
\[
 y=\frac{u-1-xu^p}{u^q}.
\]
The numerator and denominator are coprime, and this rational
map has degree $q$. Therefore
$[\Q(x,u):\Q(x,y)]=q$. The same argument applied to
$t=(u-1)/u^p$ proves the degree statement for $C_p$.
The section identities follow directly from \eqref{eq:mixed}.
\end{proof}

\begin{figure}[ht]
\centering
\begin{tikzpicture}[>=Stealth, every node/.style={font=\small},
 box/.style={draw,rounded corners=2pt,inner sep=6pt}]
\node[box] (all) at (0,3.1) {$T_{\{2,3,4\}}$};
\node[box] (a) at (-4,1.6) {$H_{2,3}$};
\node[box] (b) at (0,1.6) {$H_{2,4}$};
\node[box] (c) at (4,1.6) {$H_{3,4}$};
\node[box] (p) at (-4,0) {$C_2$: Catalan};
\node[box] (q) at (0,0) {$C_3$: ternary};
\node[box] (r) at (4,0) {$C_4$: quaternary};
\draw[->] (all)--(a);
\draw[->] (all)--(b);
\draw[->] (all)--(c);
\draw[->] (a)--(p);
\draw[->] (a)--(q);
\draw[->] (b)--(p);
\draw[->] (b)--(r);
\draw[->] (c)--(q);
\draw[->] (c)--(r);
\end{tikzpicture}
\caption{Arity-forgetting maps, obtained by setting selected variables
to zero. Merging branches are an essential part of the atlas.}
\label{fig:arity}
\end{figure}
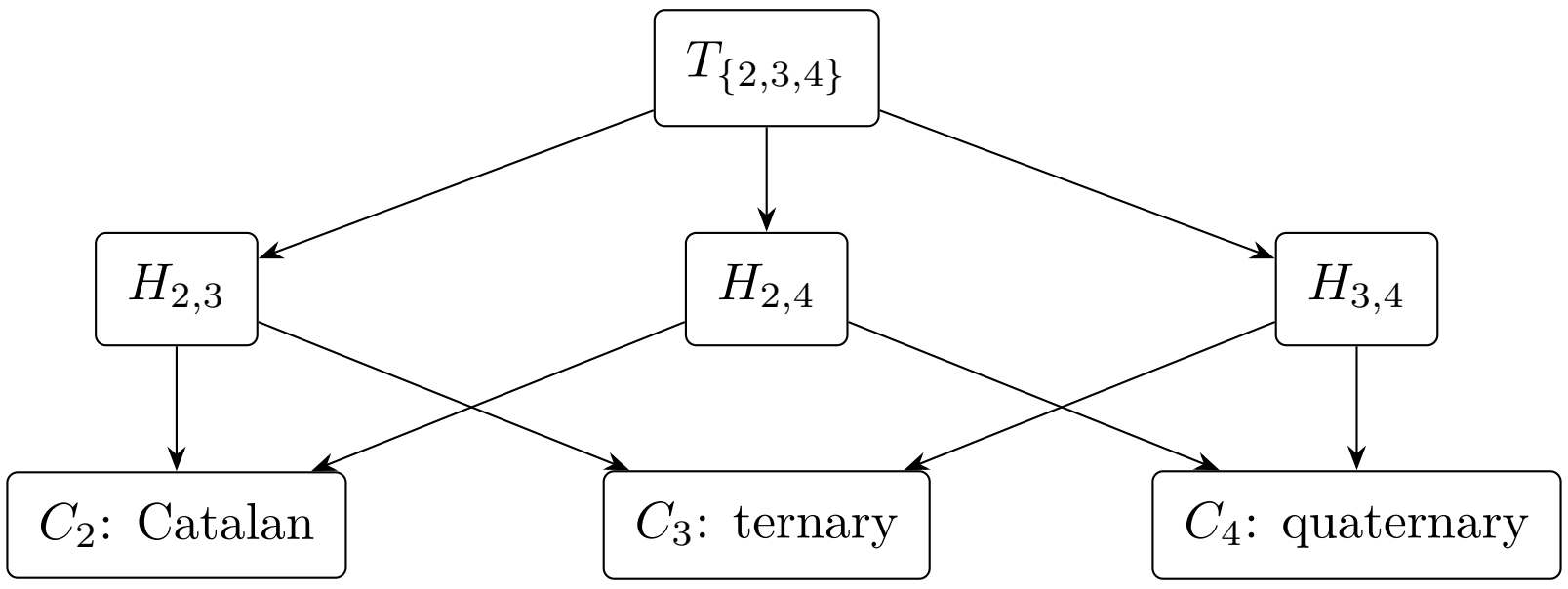

Forgetting allowed arities produces a family of compatible sections.
\Cref{fig:arity} displays a small part of this system.

\section{Companions and compatible differential recursions}

Put $\theta_j=z_j\partial_{z_j}$ and introduce
\[
 \mathcal E=\sum_jj\theta_j,\qquad
 \mathcal V=\sum_j(j-1)\theta_j.
\]
Three useful companion operations are powers, an Euler differential
operation, and a logarithm.

\begin{proposition}\label[proposition]{prop:companions}
Define
\begin{equation}\label{eq:KL}
 K_{\mathcal A}=(1+\mathcal V)T_{\mathcal A},\qquad
 L_{\mathcal A}=\log T_{\mathcal A}.
\end{equation}
Then
\begin{align}
 K_{\mathcal A}
 &=\frac{1}{1-\sum_jjz_jT_{\mathcal A}^{\,j-1}},
 \label{eq:K-rational}\\
 [\mathbf z^{\mathbf m}]K_{\mathcal A}
 &=\frac{E!}{(\prod_jm_j!)V!},\label{eq:K-coeff}\\
 [\mathbf z^{\mathbf m}]L_{\mathcal A}
 &=\frac{(E-1)!}{(\prod_jm_j!)V!}\quad(N>0),\label{eq:L-coeff}\\
 \mathcal E L_{\mathcal A}&=K_{\mathcal A}-1.
 \label{eq:EL}
\end{align}
\end{proposition}
\begin{proof}
Implicit differentiation gives
$\partial_{z_j}T=T^j/J_T$, where
$J_T=1-\sum_jjz_jT^{j-1}$. Thus
\[
 (1+\mathcal V)T
 =\frac{T-\sum_jz_jT^j}{J_T}=\frac1{J_T}.
\]
Multiplication of \eqref{eq:forest-coeff} at $r=1$ by $V+1$
proves \eqref{eq:K-coeff}. Differentiating the coefficient polynomial
in $r$ at $r=0$ proves \eqref{eq:L-coeff}, or it follows from
Lagrange inversion with $\log(1+W)$. Equation \eqref{eq:EL}
then holds coefficientwise, including the zero constant term.
\end{proof}

The function $K_{\mathcal A}$ is algebraic. The formal logarithm
$L_{\mathcal A}$ is transcendental for nonempty $\mathcal A$.
Indeed, a one-arity section is $\log C_p(t)$ (or $-\log(1-t)$ for
$p=1$). In the parameter $u=C_p(t)$ this is $\log u$;
continuation around $u=0$ produces infinitely many values.
Algebraic functions have only finitely many branches.
Specializing a hypothetical polynomial relation for
$L_{\mathcal A}$ to the other variables equal to zero would give a
nonzero relation for this logarithm. To justify the specialization,
first take the lowest homogeneous part of the relation in the
variables being set to zero and extract one nonzero monomial
coefficient. This also excludes a relation whose coefficients all
vanish under the initial specialization.

\subsection{Adjoining a unary variable}
Let $\mathcal A\subseteq\{2,3,\ldots\}$ and define
\begin{equation}\label{eq:F}
 F=1+aF+\sum_{j\in\mathcal A}z_jF^j,\qquad s=1-a.
\end{equation}
The normalization gives
\begin{equation}\label{eq:F-pullback}
 F=s^{-1}T_{\mathcal A}\bigl((z_js^{-j})_{j\in\mathcal A}\bigr).
\end{equation}
Consequently
\begin{equation}\label{eq:F-coeff}
 [\mathbf z^{\mathbf m}]F
 =\frac{E!}{(\prod_jm_j!)(V+1)!}\,s^{-E-1}.
\end{equation}

\begin{theorem}\label{thm:diff}
For each $j\in\mathcal A$,
\begin{equation}\label{eq:diffF}
 \theta_j\prod_{\ell=0}^{j-2}(\mathcal V+1-\ell)F
 =z_j\partial_a^j F.
\end{equation}
For $K_F=(1+\mathcal V)F$, the corresponding identities are
\begin{equation}\label{eq:diffK}
 \theta_j\prod_{\ell=0}^{j-2}(\mathcal V-\ell)K_F
 =z_j\partial_a^j K_F.
\end{equation}
The normalized function $T_{\mathcal A}$ satisfies
\begin{equation}\label{eq:Horn}
 \theta_j\prod_{\ell=0}^{j-2}(\mathcal V+1-\ell)T_{\mathcal A}
 =z_j\prod_{\ell=1}^{j}(\mathcal E+\ell)T_{\mathcal A}.
\end{equation}
\end{theorem}
\begin{proof}
For $m_j>0$, differentiating the coefficient of
$\mathbf z^{\mathbf m-\mathbf e_j}$ in \eqref{eq:F-coeff}
$j$ times multiplies it by the rising product from $E-j+1$ to $E$.
The resulting ratio to the coefficient of $\mathbf z^{\mathbf m}$
is $m_j\fall{(V+1)}{j-1}$. This proves
\eqref{eq:diffF}; replacing $(V+1)!$ by $V!$ gives
\eqref{eq:diffK}. When $m_j=0$, both sides vanish.
Finally $\partial_a^jF|_{a=0}=
\prod_{\ell=1}^j(\mathcal E+\ell)T_{\mathcal A}$ by
\eqref{eq:F-pullback}, proving \eqref{eq:Horn}.
\end{proof}

These are systems of Horn type because their coefficients have rational
successive ratios. We use the displayed equations as annihilating
relations for a specified formal branch; no claim about the full
solution rank or minimality of the system is needed here.

For the single-arity functions $F_p$ and $K_p$, expansion in $b=z_p$
gives the seed $f_{p,0}=k_{p,0}=s^{-1}$ and
\begin{align}
 \partial_a^p f_{p,n-1}
 &=n\prod_{\ell=0}^{p-2}((p-1)n+1-\ell)f_{p,n},
 \label{eq:oneF}\\
 \partial_a^p k_{p,n-1}
 &=n\prod_{\ell=0}^{p-2}((p-1)n-\ell)k_{p,n}.
 \label{eq:oneK}
\end{align}
For $p=2,3,4$ the normalization polynomials are:
\begin{center}
\begin{tabular}{c@{\qquad}cc}
\toprule
$p$ & $F_p$ & $K_p$\\
\midrule
2 & $n(n+1)$ & $n^2$\\
3 & $2n^2(2n+1)$ & $2n^2(2n-1)$\\
4 & $3n^2(3n-1)(3n+1)$ & $3n^2(3n-1)(3n-2)$\\
\bottomrule
\end{tabular}
\end{center}
Here the two hierarchies have the same seed but different recursions.
They are also birationally related:
\begin{equation}\label{eq:FK-birational}
 K_p=\frac{F_p}{p-(p-1)sF_p},\qquad
 F_p=\frac{pK_p}{1+(p-1)sK_p}.
\end{equation}
Thus different recurrence presentations can describe the same
algebraic function field.

\section{Rows, columns, and logarithmic resonance}

The following derivative formulas give explicit transitions from
one-arity forests to rows of a mixed-arity array.

\begin{theorem}[Derivative formulas for sections]\label{thm:Rodrigues}
Let $A_n(x)=[y^n]H_{p,q}(x,y)$. Then
\begin{equation}\label{eq:Rodrigues}
 A_n(x)=\frac{1}{n!((q-p)n+1)}
 \frac{\dd^n}{\dd x^n}C_p(x)^{(q-p)n+1}.
\end{equation}
In the other direction, put $B_m(y)=[x^m]H_{p,q}(x,y)$ and
$r_m=1-(q-p)m$. If $r_m\ne0$, then
\begin{equation}\label{eq:reverse}
 B_m(y)=\frac{1}{m!r_m}
 \frac{\dd^m}{\dd y^m}C_q(y)^{r_m}.
\end{equation}
The only zero-exponent case for $m\in\N$ is $q=p+1$, $m=1$,
and it is given by
\begin{equation}\label{eq:resonance}
 [x]H_{p,p+1}(x,y)=\frac{\dd}{\dd y}\log C_{p+1}(y).
\end{equation}
\end{theorem}
\begin{proof}
For a positive integer $r$ the coefficient formula for $C_p^r$ is
\[
 [x^k]C_p(x)^r
 =\frac{r(pk+r-1)!}{k!((p-1)k+r)!}.
\]
In \eqref{eq:Rodrigues}, take $k=m+n$ and
$r=(q-p)n+1$. The derivative contributes $(m+n)!/m!$,
and division by $n!r$ gives \eqref{eq:mixed-coeff}.

For the reverse direction, the coefficientwise identity
\begin{equation}\label{eq:generalpower}
 [y^k]C_q(y)^r=\frac r{k}\binom{qk+r-1}{k-1}\quad(k\ge1)
\end{equation}
holds for arbitrary $r$. For a fixed $k$ both sides are polynomials
in $r$, so the positive-integer identity proves the general one.
Use $k=n+m$, $r=1-(q-p)m$, and differentiate $m$ times.
The factorial arguments that remain are nonnegative, even when
$r$ is negative. The case $m=0$ is immediate.
When $r=0$ and $m>0$, the constant term in $C_q^r$
is killed by differentiation, and
$(C_q^r-1)/r\to\log C_q$ coefficientwise.
This gives \eqref{eq:resonance}.
\end{proof}

\begin{corollary}\label[corollary]{cor:rows-algebraic}
Every fixed row $A_n$ is in $\Q(x,C_p(x))$, and every fixed column
$B_m$ is in $\Q(y,C_q(y))$. Their algebraic degrees are therefore
at most $p$ and $q$, respectively.
\end{corollary}
\begin{proof}
Derivatives and integer powers of an algebraic function belong
to its algebraic differential field. In the exceptional case,
$(\log C_q)'=C_q'/C_q$ belongs to the same field.
\end{proof}

For $H=H_{2,3}$, the first nontrivial sections are
\begin{align}
 [y]H&=\tfrac12(C_2^2)'=
       \frac{C_2^3}{1-2xC_2},\label{eq:row1}\\
 [x]H&=(\log C_3)'.
\end{align}
Their coefficient sequences are \OEIS{A002054} and
\OEIS{A025174}, with the initial zero of the latter omitted.
The logarithm is a bridge between section formulas even though
the section obtained after differentiation is algebraic.

There is also a recurrence directly between neighboring rows.
\begin{proposition}\label[proposition]{prop:rowladder}
With $\theta=x\partial_x$,
\begin{equation}\label{eq:rowladder}
 (n+1)\prod_{j=2}^{q}\big((p-1)\theta+(q-1)n+j\big)A_{n+1}
 =\prod_{j=1}^{q}(p\theta+qn+j)A_n.
\end{equation}
Together with $A_0=C_p$, this determines all $A_n$ uniquely as
formal power series.
\end{proposition}
\begin{proof}
Divide $c_{m,n+1}^{p,q}$ by $c_{m,n}^{p,q}$ in
\eqref{eq:mixed-coeff}. The numerator is
$\prod_{j=1}^q(pm+qn+j)$ and the denominator is
$(n+1)\prod_{j=2}^q((p-1)m+(q-1)n+j)$.
This is \eqref{eq:rowladder} on each monomial $x^m$.
All denominator factors are positive for $m,n\ge0$,
so the left operator is invertible coefficientwise.
\end{proof}
Thus the selected array fixes a natural pair of transition operators.
This is a statement about a specified recursion, not a uniqueness
claim for all differential operators that annihilate the same function.

\section{Projection types and the binary--ternary chart}

The word \emph{projection} is used broadly in the atlas, but each edge
records the exact operation.
For $G(x,y)=\sum g_{m,n}x^my^n$ we distinguish
\begin{align}
 S_{\lambda,\mu;u,v}G(z)&=G(\lambda z^u,\mu z^v),
 &&u,v\ge1,\label{eq:specialization}\\
 C_nG(x)&=[y^n]G(x,y),\\
 R_{u,v}G(z)&=\sum_{n\ge0}g_{un,vn}z^n,
 &&u,v\ge1.\label{eq:raydef}
\end{align}
The weights $\lambda,\mu$ may be taken in $\Q$; other constant
fields can be used with the same convention throughout.
Axes are recorded separately, by setting one argument equal to zero.
The rectangular array is read as a triangle by
\begin{equation}\label{eq:triangle}
 T(N,k)=g_{N-k,k},\qquad 0\le k\le N.
\end{equation}
Its bivariate generating function is $G(z,zt)$.
Consequently $G(z,z)$ gives sums of triangular rows, whereas
$R_{1,1}G$ takes the principal diagonal of the rectangular array.

\begin{definition}
A certified atlas entry consists of a normalized parent function,
a specified operation such as \eqref{eq:specialization} or
\eqref{eq:raydef}, indexing conventions, and an identity valid for all
coefficients. An OEIS number is attached when its defining formula or
equation agrees with this identity after the stated indexing change.
\end{definition}

A finite prefix is useful for discovering an entry and checking its
offset. It is not the certificate. Also, a finite collection of
projections need not determine a unique multivariate parent.
Cartography in the present sense is relative to a selected family
of parents and operations.

\subsection{The triangle \texorpdfstring{\OEIS{A104978}}{A104978}}
For the remainder of this section put $H=H_{2,3}$. Then
\[
 [x^my^n]H=\frac{(2m+3n)!}{m!n!(m+2n+1)!},
\]
and the triangle \eqref{eq:triangle} begins
\begin{center}
\begin{tabular}{cl}
\toprule
$N$ & $T(N,0),\ldots,T(N,N)$\\
\midrule
0 & $1$\\
1 & $1,\ 1$\\
2 & $2,\ 5,\ 3$\\
3 & $5,\ 21,\ 28,\ 12$\\
4 & $14,\ 84,\ 180,\ 165,\ 55$\\
5 & $42,\ 330,\ 990,\ 1430,\ 1001,\ 273$\\
\bottomrule
\end{tabular}
\end{center}
This is \OEIS{A104978}, also called the Bi-Tri array in
\cite{WildbergerRubine}. In its triangular coordinates,
$A(z,t)=H(z,zt)$ satisfies
$A=1+zA^2+ztA^3$.

\Cref{tab:OEIS} gives several certified projections. The first few
coefficients identify the indexing convention; the equation or
factorial formula identifies the full series.

\begin{table}[ht]
\centering\small
\setlength{\tabcolsep}{5pt}
\begin{tabular}{lll}
\toprule
Operation & OEIS entry & Initial coefficients\\
\midrule
$H(z,0)$ & \OEIS{A000108} & $1,1,2,5,14,\ldots$\\
$H(0,z)$ & \OEIS{A001764} & $1,1,3,12,55,\ldots$\\
$H(z,z)$ & \OEIS{A027307} & $1,2,10,66,498,\ldots$\\
$H(z,z^2)$ & \OEIS{A001002} & $1,1,3,10,38,\ldots$\\
$H(z^2,z)$ & \OEIS{A104979} & $1,1,4,17,85,\ldots$\\
$H(z,2z)$ & \OEIS{A219536} & $1,3,24,255,3102,\ldots$\\
$K_{\{2,3\}}(z,z)$ & \OEIS{A026000} & $1,5,41,377,3649,\ldots$\\
$R_{1,1}H(z)$ & \OEIS{A383439} & $1,5,180,10010,678300,\ldots$\\
$[y]H(x,y)$ & \OEIS{A002054} & $1,5,21,84,330,\ldots$\\
$[x]H(x,y)$ & \OEIS{A025174}$^{a}$ & $1,5,28,165,1001,\ldots$\\
$z\partial_z\log H(z,z^2)$ & \OEIS{A213684}$^{b}$ &
 $1,5,22,105,511,\ldots$\\
\bottomrule
\end{tabular}
\caption{A binary--ternary OEIS chart.
$^{a}$The initial zero of A025174 is omitted.
$^{b}$The zero constant coefficient is omitted.
The catalogue uses the OEIS conventions checked on 26 November 2026.}
\label{tab:OEIS}
\end{table}

\paragraph{A finite reconstruction and navigation census.}
Restricted to \cref{tab:OEIS}, one normalized parent
$H=1+xH^2+yH^3$ and its derived operator
$K=(1+x\partial_x+2y\partial_y)H$ certify eleven distinct OEIS
identifiers. The eleven addresses consist of two axes, four monomial
specializations of $H$, one specialization of $K$, one positive
coefficient ray, two fixed sections, and one logarithmic-derivative
specialization. The triangle A104978 and the subsequent higher sections
are outside this count. Thus eleven entries can be reached from one
parent description, with their extraction rules and index conventions
retained. The exact count is reproduced in
\texttt{supplementary/navigation\_census.json}.

The mathematical gain is a common reconstruction: further sections
and parameter members can be derived, and properties of the parent or
an intertwiner can be reused across the attached entries. This census
does not measure an encoded-length reduction or an algorithmic speedup.
A description-length comparison would have to charge for the parent,
extraction language, certificates, and addresses, while allowing the
standalone descriptions the same reuse of standard formulas. Runtime
and storage comparisons would additionally depend on the algorithms,
requested coefficients, and caching strategy. These are separate
implementation questions.

For example, the three specializations
$U=H(z,z)$, $V=H(z,z^2)$, $W=H(z^2,z)$ satisfy
\begin{equation}\label{eq:3specializations}
 U=1+zU^2+zU^3,\quad
 V=1+zV^2+z^2V^3,\quad
 W=1+z^2W^2+zW^3.
\end{equation}
Their normalized solutions are unique. Fixed sections
$[x^2]H$ and $[x^3]H$ give \OEIS{A383450} and
\OEIS{A383451}; all higher fixed sections are covered by
\cref{thm:Rodrigues}.

\subsection{A companion on the same cubic field}
For $P(u)=yu^3+xu^2-u+1$ write
\begin{equation}\label{eq:delta}
 \Delta=\operatorname{disc}_u P
 =x^2+4y-4x^3-18xy-27y^2.
\end{equation}
The companion $K=K_{\{2,3\}}$ obeys
\begin{equation}\label{eq:cubicK}
 \Delta K^3-(x^2+3y)K-y=0,
\end{equation}
and generically
\begin{equation}\label{eq:HKinverse}
 H=\frac{Kx+9Ky-x}{2Kx^2+6Ky+3y}.
\end{equation}
Both identities follow by elimination from
$P(H)=0$ and $K^{-1}=1-2xH-3yH^2$.
Equation \eqref{eq:HKinverse} is an identity of fields; its displayed
denominator need not be invertible in every local coordinate chart.
The normalized series remain specified by their construction.
In particular, $H$ and $K$ generate the same degree-three extension.

After $x=y=z$, divide the common factor $z$ in
\eqref{eq:cubicK}; the normalized specialization $k(z)$ satisfies
\[
 4(z^2+11z-1)k(z)^3+(z+3)k(z)+1=0.
\]
This is the algebraic equation recorded for \OEIS{A026000}.
Its interpretation as a section of a Delannoy triangle therefore
meets the mixed-tree chart through a differential companion.

\subsection{Narayana, squared Pascal, and Delannoy nodes}
\label{sec:classical-nodes}

The classical arrays \OEIS{A001263}, \OEIS{A008459}, and
\OEIS{A008288} provide useful neighbouring nodes. We record
their precise gradings and transitions, without claiming these
classical identities as new.

To mark edges by $z$ and leaves by $t$ in unrestricted plane
rooted trees, let
\[
 L=t+\sum_{j\ge1}z^jL^j=t+\frac{zL}{1-zL}.
\]
This is a coefficientwise edge-graded limit of the finite-arity
parents: $L=tT_{\mathcal A}$ with $z_j=z^jt^{j-1}$, followed
by adjoining all positive arities. For a fixed edge degree only
finitely many arities contribute. The identity $1+\sum_j(j-1)m_j=$ number of leaves
explains the exponent of $t$;
the edge grading is essential in the presence of unary vertices.
With the empty coefficient normalized to one, put
\begin{equation}\label{eq:Narayana-leaves}
 N(z,t)=1+L-t
 =1+\sum_{n\ge1}\sum_{k=1}^n
       \frac1n\binom nk\binom n{k-1}z^nt^k.
\end{equation}
The coefficients are \OEIS{A001263}, and
$N=1+zN(N+t-1)$. At $t=1$ this is the normalized Catalan
equation, so the row sums, preceded by the empty term, give
$N(z,1)=C_2(z)$, or \OEIS{A000108}.

The square array of squared binomial coefficients is
\[
 b_{m,n}=\binom{m+n}{m}^2,\qquad
 \mathcal B(X,Y)=\sum_{m,n\ge0}b_{m,n}X^mY^n
 =\frac1{\sqrt{\Delta_N}},
 \qquad \Delta_N=(1-X-Y)^2-4XY.
\]
In triangular coordinates this is \OEIS{A008459}:
$b_{n-k,k}=\binom nk^2$. It is also called the type-B
Narayana array; it is not the entrywise square of A001263.
The exchange-symmetric packaging of the ordinary Narayana array is
\begin{equation}\label{eq:Narayana-symmetric}
 \mathcal S_N(X,Y)=
 \sum_{m,n\ge0}
 \frac{(m+n+1)!(m+n)!}{m!(m+1)!n!(n+1)!}X^mY^n
 =\frac{1-X-Y-\sqrt{\Delta_N}}{2XY}.
\end{equation}
The right side is interpreted as its regular formal branch.
The ordinary triangular function is
$N(z,t)=1+zt\mathcal S_N(z,zt)$.
Thus its apparently asymmetric grading and the symmetric
square grading are linked by an explicit index shift and
monomial substitution.

\begin{proposition}\label[proposition]{prop:Narayana-Pascal-bridge}
With $\theta_X=X\partial_X$, $\theta_Y=Y\partial_Y$,
\begin{equation}\label{eq:Narayana-Pascal-bridge}
 (\theta_X+1)(\theta_Y+1)\mathcal S_N
 =(\theta_X+\theta_Y+1)\mathcal B.
\end{equation}
Equivalently, for $B(z,t)=\mathcal B(z,zt)$,
\[
 \theta_z(\theta_z-\theta_t+1)N=\theta_tB.
\]
\end{proposition}
\begin{proof}
The ratio of the coefficients of $\mathcal S_N$ and
$\mathcal B$ is $(m+n+1)/((m+1)(n+1))$.
This proves \eqref{eq:Narayana-Pascal-bridge}.
In the triangular coordinates, the coefficient identity is
$n(n-k+1)N(n,k)=k\binom nk^2$.
All zero-index cases also satisfy the displayed equations.
\end{proof}
Both parents therefore live on the same quadratic cover,
and their selected square-array branches are invariant under
$X\leftrightarrow Y$. This local statement does not identify
all their possible differential recursions with the higher
Narayana--GWW recursions.

For Delannoy paths with steps $(1,0),(0,1),(1,1)$, the
square array and its rational parent are
\[
 \operatorname{Del}(i,j)=\sum_k2^k\binom ik\binom jk,\qquad
 \mathcal D(x,y)=\frac1{1-x-y-xy}.
\]
The array read by antidiagonals is \OEIS{A008288}.
Consequently
\begin{equation}\label{eq:Pascal-Delannoy-sections}
 B(z,t)=\frac1{\sqrt{1-2(1+t)z+(1-t)^2z^2}},
 \quad
 B(z,1)=\frac1{\sqrt{1-4z}},\quad
 B(z,2)=\frac1{\sqrt{1-6z+z^2}}.
\end{equation}
The last two functions give \OEIS{A000984} and
\OEIS{A001850}, respectively. The latter is also the
principal diagonal $\sum_n\operatorname{Del}(n,n)z^n$ of $\mathcal D$.
There is also a second construction of \OEIS{A000984}.
Indeed, $(n+1)[z^n]C_2(z)=\binom{2n}{n}$, so
$K_{\{2\}}(z)=(1+\theta_z)C_2(z)=B(z,1)$.

The earlier binary--ternary companion meets the same array
along a different ray:
\begin{equation}\label{eq:K23-Delannoy-certificate}
 [z^n]K_{\{2,3\}}(z,z)
 =\sum_{j=0}^n\frac{(2n+j)!}{(n-j)!j!(n+j)!}
 =\operatorname{Del}(2n,n).
\end{equation}
To prove the second equality, count a Delannoy path by its
number $h$ of diagonal steps and substitute $h=n-j$.
This certifies \OEIS{A026000} without relying on a finite
prefix or an ambiguous triangular convention for $\operatorname{Del}$.

The atlas edges in this subsection are therefore: a graded
limit of tree parents, a change from triangular to square
coordinates, a differential intertwiner, weighted row sums,
and two coefficient rays of a rational path parent. Each
operation is recorded separately.

\section{The Geode factorization as an additional branch}

The Geode factorization in \cite{WildbergerRubine,Rubine}
supplies another useful algebraic companion. Its combinatorial
interpretations are already established in~\cite{GesselGeode,GossowGeode}.
For two arities set
\begin{equation}\label{eq:J}
 J_{p,q}=\frac{H_{p,q}-1}{x+y}.
\end{equation}
This quotient is a formal series: the unique solution of
\eqref{eq:mixed} on $y=-x$ is $H=1$.
The following rational expression also proves formal existence.

\begin{proposition}\label[proposition]{prop:Geode}
For $2\le p<q$,
\begin{equation}\label{eq:J-rational}
 J_{p,q}=
 \frac{H_{p,q}^{\,p}}
 {1-yH_{p,q}^{\,p}\displaystyle\sum_{\ell=0}^{q-p-1}H_{p,q}^{\,\ell}}.
\end{equation}
In particular $J_{p,q}$ is algebraic and has nonnegative integer
coefficients.
\end{proposition}
\begin{proof}
Write
\[
 H-1=(x+y)H^p+y(H^q-H^p)
 =(x+y)H^p+yH^p(H-1)\sum_{\ell=0}^{q-p-1}H^\ell.
\]
The denominator in \eqref{eq:J-rational} has constant coefficient
$1$, so it can be inverted formally. Its geometric expansion
and the nonnegative coefficients of $H$ prove positivity.
\end{proof}

This is a different operation from the Euler companion $K$.
For $p=2,q=3$ it reads
\[
 J=\frac{H^2}{1-yH^2}.
\]
Reading $T_J(N,k)=[x^{N-k}y^k]J$ in order of increasing $N$
and then $0\le k\le N$ gives \OEIS{A383453}. Its first rows are
$1$; $2,3$; $5,16,12$; $14,70,110,55$.
On the axes it gives $C_p^p=(C_p-1)/x$ and
$C_q^q=(C_q-1)/y$, hence shifted Fuss--Catalan sequences.
Moreover
\[
 J(z,z)=\frac{H(z,z)-1}{2z}
 =1+5z+33z^2+249z^3+2033z^4+\cdots,
\]
which is \OEIS{A034015} with the displayed indexing.

For adjacent arities a known closed form is
\begin{equation}\label{eq:adjacentJ}
 [x^my^n]J_{p,p+1}
 =
 \frac{(pm+(p+1)(n+1))!}
 {\bigl(p(m+n+1)+1\bigr)(m+n+1)
  \bigl((p-1)m+p(n+1)\bigr)!\,m!\,n!}.
\end{equation}
For the background to this formula see
\cite{WildbergerRubine,Rubine,GesselGeode,GossowGeode}. We give
a direct verification to fix the grading and the boundary terms.

\begin{proof}
Write $c_{m,n}=[x^my^n]H_{p,p+1}$ and let $g_{m,n}$ denote
the right-hand side of \eqref{eq:adjacentJ}. The identity $(x+y)J=H-1$ determines
the coefficients uniquely by
\[
 g_{m,0}=c_{m+1,0},\qquad
 g_{m,n}+g_{m+1,n-1}=c_{m+1,n}\quad(n\ge1).
\]
Indeed the second index decreases at each step. The first equality
follows by cancellation. For $n\ge1$ set $N=m+n+1$,
$A=pN+n+1$ and $B=A-N$. By \eqref{eq:mixed-coeff},
\[
 \frac{g_{m+1,n-1}}{g_{m,n}}=\frac{Bn}{A(m+1)},\qquad
 \frac{c_{m+1,n}}{g_{m,n}}=\frac{(pN+1)N}{A(m+1)}.
\]
Since $A(m+1)+Bn=N(A-n)=(pN+1)N$, the recursion holds.
\end{proof}

For $p=2$ the central entries of the even rows give \OEIS{A383440},
\begin{equation}\label{eq:geode-diagonal}
 j_n=T_J(2n,n)=[x^ny^n]J_{2,3}
 =\frac{(5n+3)!}{(4n+3)(2n+1)(n!)^2(3n+2)!}.
\end{equation}
The first values are $1,16,702,42432,3010700,\ldots$.
Whereas $J(z,z)$ sums an entire row, $j_n$ selects just one entry.
Their analytic classes differ by \cref{cor:geode-rays}.

Thus the same parent supports a forest-power branch, an Euler
differential branch, a logarithmic branch, and a Geode branch.
These branches retain different coefficient information even when
several of them lie in the same algebraic function field.

For clarity, two known interpretations apply directly to the present
specialization. In Gessel's path model, $H_{p,q}$ counts nonnegative
excursions with steps $p-1$, $q-1$, and $-1$, weighted respectively by
$x$, $y$, and $1$. The Geode $J_{p,q}$ counts nonnegative prefixes
with the same steps, allowing an arbitrary final height
\cite{GesselGeode}, Section~3. In Gossow's tree model,
$[x^my^n]J_{p,q}$ counts pairs $(T,v)$: $T$ is an ordered rooted
tree with $m$ vertices of arity $p$ and $n$ of arity $q$, and $v$ is
a leaf visited before every internal vertex in left-to-right
postorder traversal~\cite{GossowGeode}, Theorem~1.
These are full combinatorial interpretations. Independently,
\eqref{eq:J-rational} is a positive symbolic decomposition into an
ordered forest of $p$ trees followed by a sequence of components,
each carrying one factor $y$ and between $p$ and $q-1$ attached trees.
Our use of this node concerns its certified relations to the other
branches. For example, $\Q(x,y,H_{p,q})=\Q(x,y,J_{p,q})$ follows
from \eqref{eq:J}, although the two series encode different objects.

\section{Positive coefficient rays are not Liouvillian}

Substitution and coefficient extraction have different effects on
algebraicity. The distinction can be proved uniformly in the present
family. We first give an elementary asymptotic proof of transcendence,
independent of the stronger differential-Galois obstruction in
\cref{thm:rays-nonliouv}.

\begin{lemma}\label[lemma]{lem:logobstruction}
Suppose a power series $A(z)=\sum_{n\ge0}a_nz^n$ satisfies
\[
 a_n=C R^{-n}n^{-2}(1+O(n^{-1})),\qquad C,R>0.
\]
Then $A$ is transcendental over $\C(z)$.
\end{lemma}
\begin{proof}
For $0<t<1$,
\[
 A'(Rt)=\frac1{Rt}\sum_{n\ge1}na_nR^nt^n
 =\frac C{Rt}\log\frac1{1-t}+O(1).
\]
The error is bounded uniformly as $t\uparrow1$, since it is
dominated by a convergent multiple of $\sum n^{-2}$.
As $(1/t-1)\log(1/(1-t))\to0$,
\[
 A'(z)=\frac CR\log\frac1{1-z/R}+O(1)
 \quad\text{as }z\uparrow R.
\]
The derivative of an algebraic function is algebraic, and a branch
of an algebraic function has a convergent Puiseux expansion at a
finite point~\cite{FlajoletSedgewick}. Such an expansion is either
bounded or has a leading nonzero power-law divergence. It cannot
have the displayed unbounded logarithmic behavior.
\end{proof}

\begin{theorem}\label{thm:rays}
Let $2\le p<q$ and let $u,v$ be positive integers. Set
\[
 \alpha=pu+qv,\qquad \beta=\alpha-u-v.
\]
The coefficient ray
\begin{equation}\label{eq:ray}
 R_{p,q;u,v}(z)=
 \sum_{n\ge0}\frac{(\alpha n)!}
 {(un)!(vn)!(\beta n+1)!}\,z^n
\end{equation}
is hypergeometric, D-finite, and transcendental.
The same transcendence conclusion holds for every positive
integer forest power $H_{p,q}^r$ on the ray $(un,vn)$.
\end{theorem}
\begin{proof}
Equation \eqref{eq:ray} follows from \eqref{eq:mixed-coeff}.
Stirling's formula, including its relative $O(1/n)$ error, gives
\begin{equation}\label{eq:ray-asymptotic}
 [z^n]R_{p,q;u,v}
 =\frac{\sqrt{\alpha}}{2\pi\sqrt{uv}\,\beta^{3/2}}
 \left(\frac{\alpha^\alpha}{u^uv^v\beta^\beta}\right)^n
 n^{-2}(1+O(n^{-1})).
\end{equation}
All parameters are positive. \Cref{lem:logobstruction} proves
transcendence.

The successive coefficient ratio is
\begin{equation}\label{eq:rayratio}
 \frac{a_n}{a_{n-1}}=
 \frac{\prod_{j=1}^{\alpha}(\alpha(n-1)+j)}
 {\prod_{j=1}^{u}(u(n-1)+j)
  \prod_{j=1}^{v}(v(n-1)+j)
  \prod_{j=1}^{\beta}(\beta(n-1)+1+j)}.
\end{equation}
It is rational in $n$, hence gives a polynomial recurrence and a
linear differential equation. This proves the hypergeometric and
D-finite assertions.
For $H^r$, \eqref{eq:forest-coeff} shows that its ray coefficients
are asymptotic to those in \eqref{eq:ray-asymptotic} multiplied by
$r(\alpha/\beta)^{r-1}$. The same obstruction applies.
\end{proof}

In contrast, $H_{p,q}(\lambda z^u,\mu z^v)$ is algebraic:
substitute the monomials in \eqref{eq:mixed}. Thus a common algebraic
parent can have algebraic weighted sums and transcendental coefficient
rays. This is a property of the operation used to read the array.

For the Euler companion the ray coefficients are
$(\beta n+1)a_n$. They behave as a positive constant times
$R^{-n}n^{-1}$, so the companion ray itself has a logarithmic
divergence and is also transcendental.

\subsection{A uniform obstruction to Liouvillian ray functions}
\label{sec:ray-galois}

Transcendence alone does not imply non-Liouvillianity. We now
prove the stronger conclusion for the positive rays in this atlas.
All differential fields in this subsection have base
$\C(z)$, derivation $\partial_z$, and constant field $\C$.
Liouvillian extensions allow algebraic extensions, primitives,
and exponentials of primitives.

We use two standard results in their precise forms. For a generalized
hypergeometric equation with full numerator and denominator lists,
including the denominator parameter $1$ corresponding to $n!$,
disjointness of the parameter sets modulo $\mathbb Z$ gives
irreducible monodromy. The monodromy at $1$ is a nonidentity
pseudo-reflection with special eigenvalue
$\exp(2\pi i(\sum b-\sum a-1))$
\cite{BeukersHeckman}, Propositions 2.10 and 3.2--3.3.
For a Picard--Vessiot group $G$, the existence of one nonzero
Liouvillian solution implies that $G$ has a finite orbit of lines
in its solution space \cite{Singer2009}, Proposition 1.5.9.
This last criterion concerns an individual solution, not merely
solvability of a full fundamental system.

\begin{lemma}\label[lemma]{lem:unipotent-no-liouvillian}
Suppose the differential Galois group of a scalar linear equation
acts irreducibly on its solution space and contains a nonidentity
unipotent element. Then the equation has no nonzero Liouvillian
solution.
\end{lemma}
\begin{proof}
Otherwise the cited finite-orbit criterion gives a finite nonempty
$G$-invariant set of lines. Their span is nonzero and $G$-invariant,
so irreducibility makes it the full solution space.
Choose a basis from these lines. A suitable positive power of
any unipotent element of $G$ fixes every line in the finite set,
and hence is diagonal in this basis. Being also unipotent, this
power is the identity. A unipotent matrix in characteristic zero
has finite order only when it is the identity, a contradiction.
\end{proof}

\begin{theorem}[Non-Liouvillian positive rays]
\label{thm:rays-nonliouv}
For $2\le p<q$ and positive integers $u,v$, every ray
$R_{p,q;u,v}$ in \eqref{eq:ray} is non-Liouvillian over $\C(z)$.
More strongly, its reduced hypergeometric equation is irreducible
and has no nonzero Liouvillian solution.
\end{theorem}
\begin{proof}
Put $\alpha=pu+qv$ and $\beta=\alpha-u-v$ as before.
We give the parameter reduction explicitly.

\emph{Step 1: exact hypergeometric representation.}
Consider multisets
\begin{equation}\label{eq:ray-full-parameters}
 \begin{aligned}
 \mathsf A_0&=\{j/\alpha:1\le j\le\alpha\},\\
 \mathsf B_0&=
 \{j/u:1\le j\le u\}\uplus
 \{j/v:1\le j\le v\}\uplus
 \{j/\beta:2\le j\le\beta+1\}.
 \end{aligned}
\end{equation}
Both have cardinality $\alpha$. Cancel every exactly equal
numerator and denominator parameter with multiplicity, obtaining
$\mathsf A,\mathsf B$ of common cardinality $N$.
The original numerator contains $1$ once; the denominator
contains it three times. Thus $1$ occurs exactly twice in
$\mathsf B$, and does not occur in $\mathsf A$.
Set
\[
 \rho=\frac{\alpha^\alpha}{u^uv^v\beta^\beta}.
\]
The multiplication formula for factorials gives
\begin{equation}\label{eq:ray-Pochhammer}
 R_{p,q;u,v}(z)=
 \sum_{n\ge0}
 \frac{\prod_{a\in\mathsf A}(a)_n}
      {\prod_{b\in\mathsf B}(b)_n}(\rho z)^n.
\end{equation}
Choosing one occurrence of $1$ in $\mathsf B$ as the
implicit $n!$ identifies this as an $ {}_NF_{N-1}$ function.
In particular $N\ge2$.

\emph{Step 2: no remaining integral parameter differences.}
Every $a\in\mathsf A$ lies strictly between $0$ and $1$.
All $b\in\mathsf B$ lie in $(0,1]$, except for the single
parameter $b_*=1+1/\beta$. For $b\le1$, an integral
difference $a-b$ would have to be zero, already excluded by
exact cancellation.
For $b_*$, the only possible integral difference is $-1$,
requiring $a=1/\beta$. But
\[
 \beta-(u+v)=(p-2)u+(q-2)v>0,\qquad
 \beta<\alpha<2\beta.
\]
Thus $\beta$ does not divide $\alpha$, and $1/\beta$
does not belong even to $\mathsf A_0$. Consequently
\begin{equation}\label{eq:ray-parameter-disjointness}
 a-b\notin\mathbb Z\qquad
 (a\in\mathsf A,\ b\in\mathsf B).
\end{equation}
The cited hypergeometric theorem gives irreducible monodromy,
and hence an irreducible differential Galois representation.

\emph{Step 3: a nontrivial unipotent element.}
Before cancellation,
\[
 \sum\mathsf A_0=\frac{\alpha+1}{2},\qquad
 \sum\mathsf B_0=
 \frac{u+1}{2}+\frac{v+1}{2}+\frac{\beta+3}{2}
 =\frac{\alpha+5}{2}.
\]
Exact cancellations preserve the difference, so
$\sum\mathsf B-\sum\mathsf A=2$.
In the rescaled variable $w=\rho z$, monodromy $M_1$
around $w=1$ is therefore a pseudo-reflection with special
eigenvalue $1$. Its nonidentity also follows from irreducibility:
if $M_1=I$, the three-point monodromy relation would make the group
cyclic, which is incompatible with an irreducible complex
representation of dimension $N\ge2$.
Since $\operatorname{rank}(M_1-I)=1$ and
$\det M_1=1$, it follows that
\[
 (M_1-I)^2=0,\qquad M_1\ne I.
\]
It is a nonidentity unipotent element of the differential
Galois group.

\emph{Step 4: exclusion of the selected solution.}
Apply \cref{lem:unipotent-no-liouvillian}.
The series \eqref{eq:ray-Pochhammer} is a nonzero solution,
with constant coefficient one, so it cannot be Liouvillian.
The nonzero constant rescaling $w=\rho z$ does not change
this conclusion over $\C(z)$.
\end{proof}

\subsection{Minimal orders and exact monodromy certificates}

\begin{corollary}\label[corollary]{cor:ray-minimal-order}
The operator
\begin{equation}\label{eq:ray-minimal-operator}
 \mathcal L=
 \prod_{b\in\mathsf B}(\theta+b-1)
 -\rho z\prod_{a\in\mathsf A}(\theta+a)
\end{equation}
is a minimal-order annihilator of $R_{p,q;u,v}$ over
$\C(z)$, of order $N$.
Equivalently, set
\[
 C(T)=\gcd\bigl(T^\alpha-1,\,
                   (T^u-1)(T^v-1)(T^\beta-1)\bigr).
\]
Then
\begin{equation}\label{eq:ray-order-gcd}
 N=\alpha-\deg C,\qquad
 f(T)=\frac{T^\alpha-1}{C(T)},\qquad
 g(T)=\frac{(T^u-1)(T^v-1)(T^\beta-1)}{C(T)}
\end{equation}
give the order and the two characteristic polynomials
in Levelt's companion-matrix description.
\end{corollary}
\begin{proof}
The recurrence of \eqref{eq:ray-Pochhammer} proves
$\mathcal L R=0$. Let $M$ be a monic annihilator of $R$ of minimal order.
Right division of $\mathcal L$ by $M$ gives a remainder
that annihilates $R$ and has order smaller than $M$;
minimality makes this remainder zero. If the order of $M$
were smaller than $N$, its kernel would therefore give a
proper nonzero monodromy-invariant solution subspace,
contradicting irreducibility.
For the polynomial description, exponentiating the raw
parameter lists gives respectively all $\alpha$th roots
of unity, and all $u$th, $v$th, and $\beta$th roots.
The last list has the same roots after replacing $1/\beta$
by $1+1/\beta$.
By \eqref{eq:ray-parameter-disjointness}, every shared
root is precisely an exact cancelled parameter; the
numerator roots are simple. This proves
\eqref{eq:ray-order-gcd}. Levelt's theorem
\cite{BeukersHeckman}, Theorem 3.5 supplies the matrices.
\end{proof}

For the two principal examples the certificates are
\[
 \begin{array}{c|cc}
 (p,q;u,v)&f(T)&g(T)\\ \hline
 (2,3;1,1)&T^4+T^3+T^2+T+1&(T-1)^2(T^2+T+1)\\
 (2,4;1,1)&T^4+T^2+1&(T-1)^2(T^2+1).
 \end{array}
\]
Both order-four operators displayed in the article are
therefore minimal, and their selected solutions are
non-Liouvillian. More generally, for $u=v=1$,
\[
 N=p+q-\gcd(p+q,2).
\]
These certificates do not identify the full differential
Galois group; that stronger classification is unnecessary
for the present obstruction.

\subsection{Forest powers and Euler companions}

The conclusion propagates through several other atlas edges.
We use the elementary fact that, for any nonzero polynomial
$P\in\C[T]$, a germ $F$ is Liouvillian if and only if
$P(\theta)F$ is Liouvillian.
One direction follows by differentiation. For the other,
factor $P$ into linear factors and solve each first-order
inhomogeneous Euler equation by an integrating factor.
Primitives and exponentials of primitives are allowed
in a Liouvillian tower.

\begin{corollary}\label[corollary]{cor:forest-rays-nonliouv}
Under the hypotheses of \cref{thm:rays-nonliouv},
the positive ray of every $H_{p,q}^r$, $r\in\mathbb Z_{>0}$,
is non-Liouvillian. The same holds for the rays of the
Euler companion $K_{\{p,q\}}$ and of $\log H_{p,q}$.
\end{corollary}
\begin{proof}
Write $R_r$ for the ray of $H^r$ and $R=R_1$.
The forest coefficient formula gives the exact identity
\begin{equation}\label{eq:forest-ray-Euler-bridge}
 \left[\prod_{j=2}^{r}(\beta\theta+j)\right]R_r
 =r\left[\prod_{j=1}^{r-1}(\alpha\theta+j)\right]R.
\end{equation}
Empty products have value one. If $R_r$ were Liouvillian,
the preceding Euler-inversion fact would make $R$ Liouvillian,
contradicting \cref{thm:rays-nonliouv}.
For the other two companions, put
$K_R=\sum_n[x^{un}y^{vn}]K_{\{p,q\}}z^n$ and
$L_R=\sum_n[x^{un}y^{vn}]\log H_{p,q}\,z^n$.
Their coefficient formulas give
\begin{equation}\label{eq:companion-ray-Euler-bridges}
 K_R=(\beta\theta+1)R,\qquad
 \alpha\theta L_R=(\beta\theta+1)R-1.
\end{equation}
The constant source in the second identity is essential,
since $L_R(0)=0$ and $R(0)=1$.
Either companion being Liouvillian would again imply
Liouvillianity of $R$.
\end{proof}

The restriction $2\le p<q$, and positivity of both ray
directions, are used in the parameter argument. No claim
is made here for axes, equal arities, shifted rays, or
arbitrary linear combinations of different projections.

For the organising purpose of the article, this gives a
strict separation between operations. Algebraic tree
parents have algebraic fixed sections; their inverse-Euler
companions are constructed inside the Liouvillian class;
but every positive two-direction coefficient ray in the
specified family lies outside that class. Even the
Liouvillian multivariate parent $\log H$ has non-Liouvillian
positive rays. Cartography must therefore attach the
analytic class to the parent together with its extraction
operation, rather than to the parent alone.

\subsection{The principal binary--ternary ray}
For $p=2,q=3,u=v=1$,
\begin{equation}\label{eq:4F3}
 R_{2,3;1,1}(z)=
 {}_4F_3\left(\begin{matrix}\frac15,\frac25,\frac35,\frac45\\
 1,\frac23,\frac43\end{matrix};\frac{3125}{27}z\right).
\end{equation}
The identity follows by comparing successive coefficients and the
constant term. With $\theta=z\partial_z$ it is annihilated by
\begin{equation}\label{eq:rayode}
 \theta^2\left(\theta-\frac13\right)\left(\theta+\frac13\right)
 -\frac{3125}{27}z\prod_{j=1}^{4}\left(\theta+\frac j5\right).
\end{equation}
This order-four operator is minimal by
\cref{cor:ray-minimal-order}; its nonzero solutions are
non-Liouvillian by \cref{thm:rays-nonliouv}.
The coefficients are precisely those of \OEIS{A383439}.

\subsection{Transfer to the Geode for adjacent arities}

\begin{corollary}[Positive Geode rays]\label[corollary]{cor:geode-rays}
Let $p\ge2$ and $u,v\ge1$ be integers. The ray
\[
 D_{p;u,v}(z)=\sum_{n\ge0}[x^{un}y^{vn}]J_{p,p+1}\,z^n
\]
is hypergeometric, D-finite and non-Liouvillian over $\C(z)$.
\end{corollary}
\begin{proof}
Put $s=u+v$, $\alpha=ps+v$, $\beta=\alpha-s$,
$D=D_{p;u,v}$ and $R=R_{p,p+1;u,v}$. Define
\[
 P(t)=\prod_{j=1}^{p+1}(\alpha t+j),\qquad
 Q(t)=(ps t+p+1)(s t+1)\prod_{j=2}^{p}(\beta t+j).
\]
Dividing \eqref{eq:adjacentJ} at $(un,vn)$ by the coefficient in
\eqref{eq:ray} gives $[z^n]D/[z^n]R=P(n)/Q(n)$, including $n=0$.
Thus successive coefficients of $D$ have rational quotient, and
with $\theta=z\partial_z$ we have
\begin{equation}\label{eq:geode-transfer}
 Q(\theta)D=P(\theta)R.
\end{equation}
If $D$ were Liouvillian, then $P(\theta)R$ would be Liouvillian.
Inverting the linear Euler factors successively by quadratures,
as explained before \cref{cor:forest-rays-nonliouv}, would make $R$
Liouvillian, contrary to \cref{thm:rays-nonliouv}.
\end{proof}

In particular, the generating functions $D=D_{2;1,1}$ of
\OEIS{A383440} and $R=R_{2,3;1,1}$ of \OEIS{A383439} satisfy
\begin{equation}\label{eq:geode-binary}
 (4\theta+3)(2\theta+1)(3\theta+2)D
 =(5\theta+1)(5\theta+2)(5\theta+3)R.
\end{equation}
This proves non-Liouvillianity of the Geode diagonal directly from
the tree ray. It gives no minimal-order assertion for $D$.
For the same Geode array the row-sum series \OEIS{A034015} is
algebraic by \eqref{eq:J} and the defining cubic for $H(z,z)$.

\subsection{A recurrence certificate for each ray}
Reduce \eqref{eq:rayratio} to $N(n)/D(n)$ with polynomial
numerator and denominator. Then
\begin{equation}\label{eq:raycertificate}
 D(n)a_n=N(n)a_{n-1}\quad(n\ge1).
\end{equation}
If $D(0)=0$, the associated homogeneous operator is
\[
 D(\theta)-zN(\theta+1).
\]
Otherwise it has the constant source $D(0)a_0$, which must be
retained. Every ray in the finite atlas below has $D(0)=0$ after
the chosen cancellation, a fact checked by the program.
The recurrence, the initial coefficient, and the extraction rule
are stored together as a certificate.

\section{Identical projections of different parents}

\begin{proposition}\label[proposition]{prop:raycoincidences}
The ray coefficients in \eqref{eq:ray} depend only on
$\alpha=pu+qv$ and the unordered pair $\{u,v\}$.
Consequently equality of these data is a sufficient condition
for equality of the complete ray series.
\end{proposition}
\begin{proof}
The displayed data determine $\beta=\alpha-u-v$, and the
denominator in \eqref{eq:ray} is symmetric in $u,v$.
\end{proof}

For principal diagonals, only $p+q$ remains:
\[
 R_{2,5;1,1}=R_{3,4;1,1}.
\]
A different example is
\begin{equation}\label{eq:nontrivialcollision}
 [x^ny^{3n}]H_{2,3}
 =[x^{3n}y^n]H_{2,5}
 =\frac{(11n)!}{n!(3n)!(7n+1)!}.
\end{equation}
The associated sequence begins
$1,165,596904,3548173200,\ldots$.

These projection identities do not identify the two parent functions.
For comparison, the signed specialization remembers a different
combination of the arities:
\begin{equation}\label{eq:signed}
 H_{p,q}(z,-z)=1,\qquad
 K_{\{p,q\}}(z,-z)=\frac1{1+(q-p)z}.
\end{equation}
The first identity follows from formal uniqueness; inserting it
in \eqref{eq:K-rational} proves the second.
It distinguishes $(p,q)=(2,5)$ from $(3,4)$ although their
principal ray series agree. Signed specializations need not
represent counts with positive weights.

\section{Two bounded-arity chains}

Changing a single arity $p$ is one way to form a hierarchy.
Another is to enlarge the set of allowed arities while retaining
a common grading.

\subsection{Edge grading: Motzkin to Catalan}
Let
\begin{equation}\label{eq:Ad}
 A_d(z)=1+\sum_{j=1}^{d}z^jA_d(z)^j,\qquad d\ge1.
\end{equation}
This counts plane rooted trees of outdegree at most $d$, by edges.
The first members are
\[
 A_1(z)=\frac1{1-z},\qquad
 A_2(z)=1+zA_2(z)+z^2A_2(z)^2.
\]
The second is the Motzkin generating function, \OEIS{A001006}.
The next member $A_3$, \OEIS{A036765}, begins
\[
 1,1,2,5,13,36,104,309,939,2905,\ldots.
\]
For each $n\le d$, every tree with $n$ edges already satisfies
the outdegree bound. Hence
\begin{equation}\label{eq:Ad-limit}
 \lim_{d\to\infty}A_d(z)=C_2(z)
\end{equation}
coefficientwise. The limiting equation can also be written
$A_\infty=(1-zA_\infty)^{-1}$.

\subsection{Leaf grading: Catalan to little Schr\"oder}
For $d\ge2$ put
\begin{equation}\label{eq:Bd}
 B_d(z)=1+\sum_{j=2}^{d}z^{j-1}B_d(z)^j.
\end{equation}
Unary vertices are excluded, and the exponent of $z$ is the number
of leaves minus one. We have
\[
 B_2=C_2,\qquad B_3=H_{2,3}(z,z^2).
\]
Thus this chain starts with Catalan numbers and then \OEIS{A001002}.
Its next member has expansion
\[
 B_4=1+z+3z^2+11z^3+44z^4+189z^5+850z^6+\cdots.
\]
The series $f=zB_4$ satisfies $f-f^2-f^3-f^4=z$ and $f(0)=0$.
Thus it is the compositional inverse of $w-w^2-w^3-w^4$,
which gives \OEIS{A063018}. Its leading zero matters. We have
$a(0)=0$ and $a(n)=[z^{n-1}]B_4$ for $n\ge1$.

For fixed $n$, the arity of a vertex in a tree with $n+1$ leaves
is at most $n+1$. Consequently the coefficients stabilize, with
$[z^n]B_d=[z^n]B_\infty$ for $n<d$. Summing the locally finite
graded terms yields
\begin{equation}\label{eq:Blimit}
 B_\infty=1+\frac{zB_\infty^2}{1-zB_\infty},\qquad
 2zB_\infty^2-(1+z)B_\infty+1=0.
\end{equation}
The normalized solution is the little Schr\"oder generating function
\OEIS{A001003}. The large Schr\"oder generating function
\OEIS{A006318} is $2B_\infty-1$.

\begin{proposition}\label[proposition]{prop:boundeddegrees}
For finite $d$, both $A_d$ and $B_d$ have algebraic degree $d$
over $\Q(z)$, in their respective ranges of definition.
Both coefficientwise limits above have degree $2$.
\end{proposition}
\begin{proof}
For $u=zA_d$ equation \eqref{eq:Ad} gives
$z=u/(1+u+\cdots+u^d)$. This coprime rational map has degree $d$.
For $u=zB_d$, equation \eqref{eq:Bd} gives the polynomial map
$z=u-u^2-\cdots-u^d$, again of degree $d$.
The limiting quadratic equations and their nonsquare discriminants
give degree $2$.
\end{proof}
The limits here are coefficientwise. No assertion about convergence
at an arbitrary fixed complex value of $z$ is implicit.

\section{Transferring algebraicity and quadrature results}
\label{sec:transfer}

The published Narayana--GWW results~\cite{VoloshynRecursions}
provide a method of proof as well as examples. Their algebraic
cover makes the reduced functions explicit. The Euler intertwiner
then expresses the self-dual functions by quadratures. Nonexact
differentials on Fermat curves, together with a monodromy argument
excluding cancellation in residue projections, prove transcendence
at every self-dual order $p\ge4$.

For another parent function, the covering curve, the differential,
and the permitted projection have to be determined again. The
following statements make this transfer concrete for $H_{p,q}$.

\subsection{An inverse-Euler family over an algebraic parent}

For $\alpha\in\Q_{>0}$ define the normalized inverse-Euler operation
\begin{equation}\label{eq:Ialpha}
 (\mathcal I_\alpha A)(x,y)
 =\sum_{n\ge0}\frac{\alpha}{n+\alpha}[y^n]A(x,y)y^n.
\end{equation}
It is the unique formal solution $U$ of
\begin{equation}\label{eq:Ialpha-equation}
 (\theta_y+\alpha)U=\alpha A,\qquad U(x,0)=A(x,0).
\end{equation}
Its coefficientwise integral is
\begin{equation}\label{eq:Ialpha-integral}
 U(x,y)=\alpha y^{-\alpha}
       \int_0^y t^{\alpha-1}A(x,t)\,\dd t.
\end{equation}
When $A$ is algebraic, this is a quadrature of an algebraic
function after a finite root covering. Finite compositions of
these operations preserve this finite-quadrature construction.
All quadratures here are in $y$, with $x$ treated as a parameter.

These are defined companion branches of the classical parents.
We do not assert that they satisfy the self-dual Narayana--GWW
partial differential equation. Transferring that particular
symmetry condition would be an additional construction.

\begin{theorem}[An explicit exactness criterion]\label{thm:Euler-criterion}
Put $U_{p,q;\alpha}=\mathcal I_\alpha H_{p,q}$, write
$\alpha=a/b$ in lowest terms with $a,b>0$, and set
\begin{equation}\label{eq:Rmap}
 R_x(u)=\frac{u-1-xu^p}{u^q}.
\end{equation}
Work over the algebraic closure of the parameter field $\C(x)$.
On the smooth projective normalization $C_{p,q;b}$ of
\begin{equation}\label{eq:Kummer}
 v^b=R_x(u)
\end{equation}
the function $U_{p,q;\alpha}$ is algebraic if and only if
\begin{equation}\label{eq:Euler-obstruction}
 \eta_{a,b}=v^a\,\dd u
\end{equation}
is exact. The generic genus of this curve is
\begin{equation}\label{eq:Kummer-genus}
 g=1+\frac{p(b-1)-\gcd(b,q)-\gcd(b,q-p)}2.
\end{equation}
Every $U_{p,q;\alpha}$ is given by the algebraic quadrature
\eqref{eq:Ialpha-integral}, regardless of exactness.
\end{theorem}
\begin{proof}
Use $u=H_{p,q}$ as parameter, so $y=R_x(u)$ and
$y^\alpha=v^a$. The Euler equation gives
\[
 \dd(v^aU)=u\,\dd(v^a),
 \qquad
 \dd\bigl(v^a(u-U)\bigr)=v^a\,\dd u.
\]
If $U$ is algebraic, the expression in parentheses provides an
algebraic primitive on a finite extension of the curve field.
In characteristic zero a normalized field trace descends such a
primitive: if $\dd f=\eta$ in a finite extension $L/K$, then
$\dd(\operatorname{Tr}_{L/K}f/[L:K])=\eta$. Thus $\eta_{a,b}$
is already exact on $C_{p,q;b}$.

Conversely, an exact primitive can be normalized to vanish at
the point $u=C_p(x),v=0$ corresponding to the selected branch
at $y=0$. Formula \eqref{eq:Ialpha-integral}, or the last
differential identity, then gives an algebraic normalized solution.
The primitive is regular there, since locally
$v^a\dd u$ is regular. Formal uniqueness identifies the solution
with \eqref{eq:Ialpha}.

For generic $x$, the numerator of $R_x$ has $p$ distinct nonzero
roots. Its divisor consists of these simple zeros, a pole of
order $q$ at $u=0$, and a zero of order $q-p$ at infinity.
The degree-$b$ Kummer covering is irreducible and
Riemann--Hurwitz gives
\[
 2g-2=-2b+p(b-1)
       +(b-\gcd(b,q))+(b-\gcd(b,q-p)),
\]
which is \eqref{eq:Kummer-genus}.
\end{proof}

\subsection{A complete integer-parameter classification}

\begin{theorem}[Integer inverse-Euler companions]\label{thm:integerEuler}
For $2\le p<q$ and a positive integer $a$:
\begin{enumerate}
\item $U_{p,q;a}$ is algebraic for every $a\ge2$;
\item $U_{p,q;1}$ is algebraic when $q\ge p+2$;
\item $U_{p,p+1;1}$ is transcendental over $\C(x,y)$.
\end{enumerate}
The obstruction in the last case is logarithmic. On the
special axis $x=0$ this residue obstruction disappears. The
transcendence statement is for the two-variable function; it does not
assert transcendence of every specialization in $x$.
\end{theorem}
\begin{proof}
For $b=1$ the covering in \eqref{eq:Kummer} is rational.
The form to integrate is $R_x(u)^a\dd u$, which is a finite
Laurent polynomial times $\dd u$. Its only possible finite pole
is at $u=0$. A rational primitive exists precisely when the
coefficient of $u^{-1}$ vanishes.

The highest power of $u$ in $R_x(u)^a$ is $-a(q-p)$.
For $a\ge2$ it is at most $-2$. The same is true for
$a=1$ and $q\ge p+2$, proving exactness in these cases.
If $q=p+1$ and $a=1$, then
\[
 R_x(u)=u^{1-q}-u^{-q}-xu^{-1},
\]
so the residue is $-x$. It is nonzero for generic $x$, and
\cref{thm:Euler-criterion} proves transcendence.
\end{proof}

More explicitly, if $J_a'(u)=R_x(u)^a$ and
$u_0=C_p(x)$, the normalized solution can be written
\begin{equation}\label{eq:Ua-primitive}
 U_{p,q;a}=H_{p,q}
 -y^{-a}\bigl(J_a(H_{p,q})-J_a(u_0)\bigr).
\end{equation}
In the algebraic cases $J_a$ is rational. In the adjacent case
at $a=1$ it contains the term $-x\log u$. The normalization
in \eqref{eq:Ua-primitive} is essential; it cancels the apparent
pole at $y=0$.

For a general finite-arity parent whose highest arity is $d\ge3$,
the same argument applies to its highest-arity variable. The
residue at $a=1$ is minus the weight of arity $d-1$; for
$a\ge2$ it vanishes. This follows by replacing the numerator
of $R_x$ by $u-1-\sum_{j<d}z_ju^j$.
Thus the criterion is controlled by the actual coefficient
structure of the parent and the inverse operator.

\subsection{A gap-two example: the binary--quaternary parent}
\label{sec:H24}

The first gap-two parent makes the integer-parameter
classification concrete:
\[
 H=H_{2,4}=1+xH^2+yH^4,\qquad
 [x^my^n]H=\frac{(2m+4n)!}{m!n!(m+3n+1)!}.
\]
Its triangular reading $T_{2,4}(N,k)=[x^{N-k}y^k]H$
begins
\[
 \begin{array}{c|l}
 N&T_{2,4}(N,0),\ldots,T_{2,4}(N,N)\\ \hline
 0&1\\
 1&1,\ 1\\
 2&2,\ 6,\ 4\\
 3&5,\ 28,\ 45,\ 22\\
 4&14,\ 120,\ 330,\ 364,\ 140
 \end{array}
\]
Its row sums are \OEIS{A219534}. Indeed $A=H_{2,4}(z,z)$ is
the unique solution of $A=1+z(A^2+A^4)$ with $A(0)=1$.
It has degree four since $z=(A-1)/(A^2+A^4)$ is a reduced
rational map of degree four. This identification concerns the
row sums only.
Its two axes are $C_2$ and $C_4$, with $C_4$ corresponding
to \OEIS{A002293}. The field degree of $H$ is four.

For its normalized integral companion
$(\theta_y+1)U=H$, $U(x,0)=C_2(x)$, put
\[
 R_x(u)=u^{-3}-u^{-4}-xu^{-2},\qquad
 J_x(u)=-\frac1{2u^2}+\frac1{3u^3}+\frac xu.
\]
Since $J_x'=R_x$, the exact solution is
\begin{equation}\label{eq:H24-integral-companion}
 U_{2,4;1}
 =H-\frac{J_x(H)-J_x(C_2(x))}{y}.
\end{equation}
The apparent pole at $y=0$ is removable. This expression
belongs to $\Q(x,y,H,C_2(x))$ and is algebraic.
The displayed field description gives degree at most eight;
we do not infer that its degree equals the degree four of $H$.

For comparison, the same operation on $H_{2,3}$ requires
\[
 \int\frac{u-1-xu^2}{u^3}\,\dd u
 =-\frac1u+\frac1{2u^2}-x\log u.
\]
The nonzero residue $-x$ gives transcendence for generic $x$.
Thus the adjacent and gap-two parents have different outcomes
under the same normalized inverse-Euler operation, exactly
as predicted by \cref{thm:integerEuler}.

The binary--quaternary parent also supplies the explicit ray
\begin{equation}\label{eq:H24-ray}
 R_{2,4;1,1}(z)
 =\sum_{n\ge0}\frac{(6n)!}{n!^2(4n+1)!}z^n
 ={}_4F_3\left(\begin{matrix}
 1/6,1/3,2/3,5/6\\1,3/4,5/4
 \end{matrix};\frac{729}{4}z\right).
\end{equation}
It begins $1,6,330,28560,3028410,\ldots$.
The factorial formula is the coefficient certificate;
comparison of successive ratios proves the hypergeometric
identity. Its transcendence follows from \cref{thm:rays}.
With $\theta=z\partial_z$, an explicit annihilator is
\[
 \theta^2(\theta-1/4)(\theta+1/4)
 -\frac{729}{4}z(\theta+1/6)(\theta+1/3)
                    (\theta+2/3)(\theta+5/6).
\]
This order-four operator is minimal by
\cref{cor:ray-minimal-order}. This single parent therefore has algebraic axes, an
algebraic integral companion, and a transcendental positive
coefficient ray. The algebraic class belongs to a specified
parent together with its extraction or transition operation.

\subsection{An elliptic obstruction for the binary--ternary parent}

The integer cases only require residues on a rational curve.
A rational noninteger inverse immediately brings the
positive-genus mechanism of \cite{VoloshynRecursions} into
the classical atlas.

\begin{theorem}[Elliptic inverse-Euler companion]\label{thm:ellipticEuler}
Let $H=H_{2,3}$ and define $U$ by
\begin{equation}\label{eq:halfEuler}
 (2\theta_y+1)U=H,\qquad U(x,0)=C_2(x).
\end{equation}
Then $U$ is transcendental over $\C(x,y)$, while being given
by a single quadrature of an algebraic function.
\end{theorem}
\begin{proof}
Here $\alpha=1/2$ and the covering of
\cref{thm:Euler-criterion} is
\[
 v^2=\frac{u-1-xu^2}{u^3}.
\]
For generic $x$ its four branch points over the $u$ sphere
are $0$, infinity, and the two distinct roots of
$u-1-xu^2$. Thus it is a smooth genus-one curve.
Set $w=uv$, obtaining the model
\begin{equation}\label{eq:elliptic-model}
 w^2=1-xu-u^{-1}.
\end{equation}
The obstruction is $\eta=v\dd u=(w/u)\dd u$.

Let $P_0,P_\infty$ be the points above $u=0,\infty$.
The form $\eta$ has double poles only at these two points,
and is regular elsewhere. At either point the local
parameter can be chosen with $u=t^2$ or $u=t^{-2}$,
respectively. In either case the curve equation gives
$w=c t^{-1}(1+O(t^2))$, with a nonzero constant $c$,
and the full unit factor is a power series in $t^2$.
Thus $\eta=\pm2c t^{-2}(1+O(t^2))\,\dd t$ has a
double pole but no $t^{-1}\dd t$ term and hence no residue.
A meromorphic primitive would therefore have at most
simple poles at $D=P_0+P_\infty$.

Riemann--Roch gives $\dim L(D)=2$. Since $w$ has a simple
pole at both points, $L(D)=\langle1,w\rangle$.
Any primitive would have the form $A+Bw$, with constants
on the fixed curve. However
\begin{equation}\label{eq:elliptic-differentials}
 \dd w=\frac{-x+u^{-2}}{2w}\,\dd u,\qquad
 \eta=\frac{u^{-1}-x-u^{-2}}{w}\,\dd u.
\end{equation}
No constant multiple of $\dd w$ has the nonzero
$u^{-1}$ coefficient in the numerator of $\eta$.
Hence $\eta$ is not exact.
The normalized-trace argument excludes algebraic primitives
on further finite coverings, and
\cref{thm:Euler-criterion} proves the assertion.
\end{proof}

For the same algebraic parent $H_{2,3}$ this gives:
\begin{center}
\begin{tabular}{ccc}
\toprule
$\alpha$ & Companion & Type\\
\midrule
$1$ & $(\theta_y+1)U=H$ & transcendental, logarithmic\\
$2,3,\ldots$ & $(\theta_y+\alpha)U=\alpha H$ & algebraic\\
$1/2$ & $(2\theta_y+1)U=H$ & transcendental, elliptic quadrature\\
\bottomrule
\end{tabular}
\end{center}
Here algebraicity and transcendence are over $\C(x,y)$; the
quadratures treat $x$ as a constant parameter.
The companion coefficients are rational weights
$\alpha c_{m,n}^{p,q}/(n+\alpha)$; they are not automatically
integer counting sequences.

\subsection{A reusable no-cancellation lemma}

Residue projections may express an obstruction as a sum over
several conjugate branches. Nonexactness of one term alone
does not exclude cancellation in that sum.
The following abstract form isolates the argument used in
\cite{VoloshynRecursions}.

\begin{lemma}[No cancellation under full symmetric monodromy]
\label[lemma]{lem:no-cancellation}
Let a finite normal function-field extension carry
differentials $\eta_1,\ldots,\eta_N$ permuted by the full
group $S_N$. Suppose that $\sum_i\eta_i$ is exact and
$\eta_1$ is not exact. Then for every nonempty proper
subset $I$ the form $\sum_{i\in I}\eta_i$ has no algebraic
primitive on any further finite extension.
\end{lemma}
\begin{proof}
A hypothetical algebraic primitive descends by normalized
trace, making the selected sum exact in the normal field.
Compare it with its image under a transposition exchanging
one index in $I$ with an index outside $I$.
Their difference makes one pairwise difference exact.
The full symmetric action makes every pairwise difference
exact. Together with the exact total sum, this forces
each $\eta_i$ to be exact, a contradiction.
\end{proof}

The lemma is an elementary transfer step. The substantial
family-specific input is full $S_N$ monodromy, established for the
application in~\cite{VoloshynRecursions}; it is not proved anew by
the lemma. Its monodromy and trace hypotheses must be established
for each new projected family.
The elliptic example above needs no projection sum, so
nonexactness can be tested directly on its single covering.

\section{Exchange symmetry and the choice of an intertwiner}
\label{sec:exchange}

Quadrature construction and exchange symmetry impose different
conditions. In the published Narayana--GWW construction
\cite{VoloshynRecursions}, a particular inverse Euler operation
balances the two denominator parameter lists of a Horn companion.
An arbitrary inverse operation does not have this property.
We make the distinction precise in the coordinates of the current
atlas. Exchange invariance of a selected function is also distinct
from invariance of its differential equations: a symmetric equation
can have nonsymmetric solutions.

\subsection{An exact compatibility condition}

Write $(\sigma A)(x,y)=A(y,x)$. Let $D_y$ be an invertible
diagonal operator on formal power series, acting on $y^n$ by a
nonzero scalar $d_n$, and put $D_x=\sigma D_y\sigma$.
Polynomial Euler operators $P(\theta_y)$ with $P(n)\ne0$ for
$n\ge0$ are examples. For $U=D_y^{-1}A$, one has
\begin{equation}\label{eq:exchange-criterion}
 \sigma U=U
 \quad\Longleftrightarrow\quad
 D_xA=D_y\sigma A.
\end{equation}
Indeed, $\sigma U=D_x^{-1}\sigma A$; multiply the desired
equality by the commuting invertible operators $D_xD_y$.
This criterion tests the algebraic parent before taking a
quadrature. If $A$ itself is symmetric, it becomes
$(D_x-D_y)A=0$, which is a substantial additional condition.

\begin{proposition}[A coefficient criterion]\label[proposition]{prop:exchange-coeff}
Let $A=\sum a_{m,n}x^my^n$, with all $a_{m,n}\ne0$.
A nonzero weight sequence $w_n$, normalized by $w_0=1$, makes
$\sum a_{m,n}w_nx^my^n$ symmetric if and only if
\begin{equation}\label{eq:exchange-obstruction}
 a_{m,n}a_{n,0}a_{0,m}
 =a_{n,m}a_{m,0}a_{0,n}
 \qquad(m,n\ge0).
\end{equation}
If it exists, the weight is unique and is
$w_n=a_{n,0}/a_{0,n}$.
\end{proposition}
\begin{proof}
Comparison with the two axes forces the displayed weight.
Substituting it in
$a_{m,n}w_n=a_{n,m}w_m$ gives
\eqref{eq:exchange-obstruction}, which is also sufficient.
\end{proof}

\subsection{An obstruction for distinct mixed arities}

\begin{theorem}[No scalar exchange by a one-index normalization]
\label{thm:no-exchange}
For $2\le p<q$, no nonzero coefficient weights depending only
on $n$ make $H_{p,q}(x,y)$ symmetric under $x\leftrightarrow y$.
The statement still holds after independent nonzero constant
rescalings of $x,y$, or after independent nonzero diagonal
normalizations in both indices.
\end{theorem}
\begin{proof}
The relevant coefficients of \eqref{eq:mixed-coeff} are
\[
 \begin{gathered}
 c_{1,0}=c_{0,1}=1,\quad c_{2,0}=p,\quad c_{0,2}=q,\\
 c_{1,2}=\frac{(p+2q)(p+2q-1)}2,\quad
 c_{2,1}=\frac{(2p+q)(2p+q-1)}2.
 \end{gathered}
\]
The case $(m,n)=(1,2)$ of \eqref{eq:exchange-obstruction}
would require $p c_{1,2}=q c_{2,1}$. Instead,
\begin{equation}\label{eq:arity-exchange-witness}
 p c_{1,2}-q c_{2,1}
 =\frac{(p-q)(p^2+pq+q^2-p-q)}2\ne0.
\end{equation}
Constant argument rescalings multiply both sides of
\eqref{eq:exchange-obstruction} by the same nonzero factor.
For weights $r_m s_n$, divide the symmetry equation by
$r_mr_n$ to reduce it to weights $w_n=s_n/r_n$ in one index.
\end{proof}

For $H_{2,3}$, the axis conditions already force $w_1=1$ and
$w_2=2/3$, but the two mixed coefficients would be
$28(2/3)=56/3$ and $21$. Their inequality is a finite witness
to the obstruction, not a numerical guess.

In particular none of the inverse-Euler companions of
\cref{sec:transfer} is an exchange-invariant scalar function
in these same coordinates. This theorem does not rule out
a different birational transformation of arguments, a
covering with a gauge factor, a different projection, or a
system of functions transforming as a representation.
Nor does it claim that no symmetric annihilating operator
can have the given function as a nonsymmetric solution.

\subsection{The differential system does transfer}

Put $E=p\theta_x+q\theta_y$ and
$V=(p-1)\theta_x+(q-1)\theta_y$. Define Euler polynomials
\[
 L_x=\theta_x\prod_{\ell=0}^{p-2}(V+1-\ell),\quad
 M_x=\prod_{\ell=1}^{p}(E+\ell),\qquad
 L_y=\theta_y\prod_{\ell=0}^{q-2}(V+1-\ell),\quad
 M_y=\prod_{\ell=1}^{q}(E+\ell).
\]
The parent obeys $L_xH=xM_xH$ and $L_yH=yM_yH$.
For $U=U_{p,q;\alpha}$ the exact transferred system is
\begin{align}
 L_xU&=xM_xU,\label{eq:transferred-X}\\
 (\theta_y+\alpha)L_yU
 &=y(\theta_y+\alpha)M_yU.\label{eq:transferred-Y}
\end{align}
To prove this, insert $H=(\theta_y+\alpha)U/\alpha$
in the parent equations. In the first equation the
invertible Euler factor commutes with every operator
and with $x$, so it cancels on formal power series.
For the second equation use the identity
$\theta_y y=y(\theta_y+1)$; the Euler factor cannot be
cancelled across $y$.

Thus these companions have explicit finite differential
recursions. What fails is the automatic exchange symmetry
of the selected scalar solution, not the existence of a
differential system. The displayed operators are annihilators;
their minimality is not claimed.

\subsection{A symmetry of the elliptic covering}

The elliptic obstruction already has a nontrivial covering symmetry.
On the curve \eqref{eq:elliptic-model}, consider
\begin{equation}\label{eq:elliptic-involutions}
 \iota(u,w)=\left(\frac1{xu},w\right),\qquad
 \jmath(u,w)=(u,-w).
\end{equation}
For generic $x$ these are distinct commuting involutions and generate
a subgroup isomorphic to $C_2\times C_2$. Both reverse the
obstruction differential:
\[
 \iota^*\eta=-\eta,\qquad \jmath^*\eta=-\eta,
 \qquad \eta=w\,\frac{\dd u}{u}.
\]
The first identity follows from
$\dd\log(1/(xu))=-\dd\log u$, with $x$ fixed.
It does not make $\eta$ exact: \cref{thm:ellipticEuler}
proves that it has no meromorphic primitive.

This covering symmetry does not descend to a single rational
transformation of the original arguments with $x$ fixed.
Indeed, $y=w^2/u^2$ transforms under $\iota$ into
\begin{equation}\label{eq:elliptic-base-change}
 y'=x^2u^4y
 =\frac{x^2}{y}\bigl((x^2+y)u^2-(x+y)u+x\bigr).
\end{equation}
The cubic equation for $u=H_{2,3}$ is irreducible over
$\C(x,y)$, so the last expression is not in $\C(x,y)$.
It defines a transformation on the algebraic covering.
The involution $\jmath$ acts trivially on $(x,y,u)$ and
changes the sign of the chosen square root of $y$.
Transforming a normalized primitive additionally involves
its integration constant and, under continuation, its periods.
Thus the covering action, an action on arguments, and an action
on the chosen quadrature branch are separate data.

\subsection{Why the published balancing mechanism works}

For a nonzero Horn coefficient array of the form
\begin{equation}\label{eq:separable-Horn}
 a_{m,n}=\frac{A_{m+n}}{B_m C_n},\qquad
 A_0=B_0=C_0=1,
\end{equation}
the unique exchange-balancing weight is
$w_n=C_n/B_n$, giving
$s_{m,n}=A_{m+n}/(B_mB_n)$.
If $B_n/C_n=P(n)$ is a polynomial nonzero on
$\mathbb Z_{\ge0}$, then $A=P(\theta_y)S$ is a
finite differential intertwiner. If $P$ factors into
linear factors with rational shifts and no nonnegative
integer zeros, its inverse is a finite composition of
normalized Euler quadratures.
For negative shifts these may require subtraction of a
finite initial Taylor polynomial; an integral starting
at zero without subtraction is asserted only for positive
shifts, as in the examples above.

This is the structure of the published relation
\begin{equation}\label{eq:published-balancing}
 \Phi_{p-1}(X,Y)=D_p(\theta_Y)\mathcal S_p(X,Y),
 \qquad
 D_p(\theta)=\prod_{j=2}^{p-2}\frac{(p-1)\theta+j}{j}.
\end{equation}
Its inverse is prescribed by the requirement of balancing
the coefficient array. The parameter choice is therefore
not arbitrary once the parent and the scalar exchange
condition are fixed. The proof of transcendence still
requires the geometric obstruction; balancing alone
does not supply it.

For the atlas this gives a concrete next task: screen
candidate parents and projections using
\eqref{eq:exchange-obstruction}; determine the balancing
operator when it exists; then test the corresponding
quadrature differential for exactness. The failure of the
direct mixed-arity normalization explains why alternative
projections and coordinate choices are mathematically
necessary in this construction.

\section{A reciprocal-root hierarchy attached to adjacent arities}
\label{sec:reciprocal}

The obstruction in \cref{thm:no-exchange} concerns one-index
normalizations in the original coordinates. We now change both
the grading and the selected root sector. This gives an
exchange-compatible construction on the same algebraic covering.
The symmetry discussed here is a specified $C_2$ action; a larger
projective group is not assumed.

\subsection{Repacking the classical parent}

Fix $p\ge2$. In this section $\nu=p-1$ is an auxiliary
recurrence parameter; the second allowed arity is $p+1$.
Make the monomial substitution
\begin{equation}\label{eq:adjacent-pullback}
 x=a^{p-1},\qquad y=-a^pb,\qquad t=aH_{p,p+1}(x,y).
\end{equation}
The defining equation becomes
\begin{equation}\label{eq:reciprocal-polynomial}
 P_p(t;a,b)=bt^{p+1}-t^p+t-a=0.
\end{equation}
It has the exact reciprocity
\[
 t^{p+1}P_p(1/t;b,a)=-P_p(t;a,b).
\]
Besides the small root
$t_0=aH_{p,p+1}(a^{p-1},-a^pb)$ and a root at infinity,
there are $p-1$ formal roots near the roots of unity
$\zeta^{p-1}=1$.

\begin{theorem}[A normalized reciprocal branch]
\label{thm:reciprocal-branch}
There is a unique formal root $T_p(a,b)$ of
\eqref{eq:reciprocal-polynomial} with $T_p(0,0)=1$.
It satisfies
\begin{equation}\label{eq:reciprocal-normalized}
 T_p(b,a)=T_p(a,b)^{-1}.
\end{equation}
Consequently
\[
 \Lambda_p=\log T_p,\qquad
 \mathcal U_p(a,b)=\frac{\Lambda_p(a,b)}{b-a}
\]
are formal power series; $\Lambda_p$ is antisymmetric
and $\mathcal U_p$ is symmetric under $a\leftrightarrow b$.
\end{theorem}
\begin{proof}
At $(t,a,b)=(1,0,0)$ the derivative of $P_p$ in $t$
is $1-p\ne0$. Formal implicit inversion gives existence
and uniqueness. Reciprocity makes $1/T_p(a,b)$ the
normalized root at $(b,a)$, proving
\eqref{eq:reciprocal-normalized}.
For $a=b$, $t=1$ is the selected root, so
$\Lambda_p(a,a)=0$. Thus $b-a$ divides $\Lambda_p$
in $\Q[[a,b]]$, proving regularity and symmetry of $\mathcal U_p$.
\end{proof}

For $\zeta^{p-1}=1$ the other central sectors are
\[
 T_{p,\zeta}(a,b)=
 \zeta T_p(a/\zeta,b\zeta).
\]
Exchange and root inversion send the sector $\zeta$ to
$\zeta^{-1}$. The $+1$ sector is fixed; the $-1$ sector
is also fixed when present, and the remaining sectors pair.
This is a natural branching of the reciprocal-root construction.

The connection with the original tree root is explicit.
Vieta's formula and reciprocity of the small and infinite
roots give
\begin{equation}\label{eq:central-product}
 \prod_{\zeta^{p-1}=1}\frac{T_{p,\zeta}(a,b)}{\zeta}
 =
 \frac{H_{p,p+1}(b^{p-1},-b^pa)}
      {H_{p,p+1}(a^{p-1},-a^pb)}.
\end{equation}
Indeed, the infinite root is
$1/(bH_{p,p+1}(b^{p-1},-b^pa))$, the product of all
$p+1$ roots is $(-1)^pa/b$, and the product of the
$p-1$ roots of unity is $(-1)^p$.
For $p=2$ there is a single central sector, so
\begin{equation}\label{eq:cubic-central-quotient}
 T_2(a,b)=
 \frac{H_{2,3}(b,-b^2a)}{H_{2,3}(a,-a^2b)}.
\end{equation}
Thus the cubic example is a repacking of the actual
binary--ternary generating function. The new branches need not
have positive integer coefficients in both variables; no new
counting interpretation is assumed.

\subsection{A canonical half-Euler bridge}

Use $s=a+b$, $d=b-a$, and $z=d^2$.
The symmetry makes $\mathcal U_p$ a formal function
$\widehat{\mathcal U}_p(s,z)$. Define
\begin{equation}\label{eq:reciprocal-K}
 \mathcal K_p(s,d)=\partial_d\log T_p((s-d)/2,(s+d)/2)
          =\widehat{\mathcal K}_p(s,d^2).
\end{equation}
It is algebraic, being a derivative of the logarithm
of an algebraic function.

\begin{theorem}[A symmetry-compatible Euler bridge]
\label{thm:reciprocal-Euler}
For every $p\ge2$,
\begin{equation}\label{eq:canonical-half-Euler}
 (2\theta_z+1)\widehat{\mathcal U}_p=\widehat{\mathcal K}_p,
 \qquad
 \widehat{\mathcal U}_p(s,0)=\widehat{\mathcal K}_p(s,0)
 =\frac{2}{2(p-1)-(p+1)s}.
\end{equation}
In particular
\begin{equation}\label{eq:canonical-integral}
 \widehat{\mathcal U}_p(s,z)=
 \frac1{2\sqrt z}\int_0^z
       t^{-1/2}\widehat{\mathcal K}_p(s,t)\,\dd t.
\end{equation}
Both functions are symmetric in the original arguments $a,b$.
\end{theorem}
\begin{proof}
The identity $\Lambda_p=d\mathcal U_p$ gives
$\partial_d\Lambda_p=(1+\theta_d)\mathcal U_p$.
On even formal series $\theta_d=2\theta_z$.
Implicit differentiation at $d=0$, $T_p=1$ gives
the stated rational seed. The normalized inverse
Euler formula proves \eqref{eq:canonical-integral}.
\end{proof}

Here the shift $1/2$ arises from quotienting the specified
involution $d\mapsto-d$ by $z=d^2$. It is fixed by
this construction rather than introduced as a free parameter.

\subsection{Explicit algebraic equations of degrees three and higher}

Introduce the Cayley coordinate and two binomial polynomials
\[
 v=\frac{T_p-1}{T_p+1},\quad W=v^2,\qquad
 E_n(W)=\sum_k\binom n{2k}W^k,\quad
 O_n(W)=\sum_k\binom n{2k+1}W^k.
\]
Let
\begin{equation}\label{eq:reciprocal-B}
 B_p(s,W)=2(1-W)O_{p-1}(W)-sO_{p+1}(W),
 \qquad R_p=B_p/E_{p+1}.
\end{equation}
Substitution in \eqref{eq:reciprocal-polynomial} gives
$d=vR_p(s,v^2)$. Thus the algebraic quotient satisfies
\begin{equation}\label{eq:reciprocal-W}
 zE_{p+1}(W)^2=W B_p(s,W)^2,\qquad W(s,0)=0.
\end{equation}
Moreover
\begin{align}
 \widehat{\mathcal U}_p
 &=\frac{2E_{p+1}(W)}{B_p(s,W)}
       \frac{\operatorname{arctanh}\sqrt W}{\sqrt W},
 \label{eq:reciprocal-Uexplicit}\\
 \widehat{\mathcal K}_p
 &=\frac{2}{(1-W)(R_p+2W\partial_WR_p)}.
 \label{eq:reciprocal-Kexplicit}
\end{align}
The quotients at $W=0$ are understood by their formal limits.

\begin{proposition}\label[proposition]{prop:reciprocal-degree}
The selected function $W$ has exact algebraic degree $p+1$
over $\C(s,z)$. Its covering is rational, with parameter $W$
and map $z=W B_p^2/E_{p+1}^2$.
The degree of $\widehat{\mathcal K}_p$ is at most $p+1$.
\end{proposition}
\begin{proof}
The polynomials $E_n$ and $O_n$ are coprime: a common
root would make both $(1+v)^n$ and $(1-v)^n$ zero.
Also $E_n(0)=1$. Since the coefficient of $s$ in
$B_p$ is $-O_{p+1}$, $E_{p+1}$ and $WB_p$
are coprime for generic $s$. For even $p$, the numerator
$WB_p^2$ has degree $p+1$ and the denominator has
degree $p$. For odd $p$ these degrees are reversed.
The rational map therefore has degree $p+1$, proving
the exact field degree and irreducibility of
\eqref{eq:reciprocal-W}. Formula
\eqref{eq:reciprocal-Kexplicit} proves the last assertion.
\end{proof}

The first three equations are
\begin{align}
 z(1+3W)^2
 &=W\bigl((2-3s)-(2+s)W\bigr)^2,\qquad &&p=2,
 \label{eq:reciprocal-cubic}\\
 z(1+6W+W^2)^2
 &=16W\bigl((1-s)-(1+s)W\bigr)^2,\qquad &&p=3,
 \label{eq:reciprocal-quartic}\\
 z(1+10W+5W^2)^2
 &=W\bigl((6-5s)-(4+10s)W-(2+s)W^2\bigr)^2,
 &&p=4.
 \label{eq:reciprocal-quintic}
\end{align}
The degree statement is generic. Special parameter values
can make numerator and denominator share factors.

\subsection{Transcendence and a linear differential recurrence}

\begin{theorem}\label{thm:reciprocal-transcendence}
Every $\widehat{\mathcal U}_p$, $p\ge2$, is transcendental
and is a single quadrature of its algebraic companion
$\widehat{\mathcal K}_p$.
\end{theorem}
\begin{proof}
For fixed $s$ the parameter $t=T_p$ gives
\[
 d=\frac{2(t^p-t)-s(t^{p+1}-1)}{t^{p+1}+1}.
\]
Hence $\C(s,d)(T_p)=\C(s,t)$, a rational function field.
If $\log t$ were algebraic over it, normalized trace
would give a rational primitive of $\dd t/t$.
Its nonzero residues at $0$ and infinity exclude this.
Since $\log T_p=d\widehat{\mathcal U}_p(s,d^2)$, algebraicity
of $\widehat{\mathcal U}_p$ would imply algebraicity of $\log t$.
The quadrature assertion is
\eqref{eq:canonical-integral}.
\end{proof}

This logarithmic hierarchy is different from the published
Narayana--GWW hierarchy. Its algebraic quotient degrees are
$3,4,5,\ldots$, and its quadrature branch is transcendental
already at its first member. Exchange symmetry and the
existence of an Euler bridge alone do not impose the
published threshold $p=4$.

There is also an explicit symmetry-compatible linear
recurrence. For $m+n>0$,
\begin{equation}\label{eq:reciprocal-logcoeff}
 \ell_{m,n}^{(p)}=[a^mb^n]\Lambda_p
 =\frac{(-1)^m}{\nu(m+n)}
   \binom{m+n}{m}
   \binom{(pn-m)/\nu-1}{m+n-1},
 \qquad \nu=p-1.
\end{equation}
Here the second binomial is the generalized polynomial
binomial coefficient, so the formula includes zero and
negative parameters. Its constant coefficient is zero.
For completeness, the local residue formula is
\[
 [a^mb^n]\Lambda_p=
 \frac{(-1)^n}{m+n}\binom{m+n}{m}
 \operatorname*{Res}_{t=1}
 \frac{t^{pn-m-1}\,\dd t}{(1-t^\nu)^{m+n}}.
\]
Changing variable to $t^\nu$ evaluates this residue and
proves \eqref{eq:reciprocal-logcoeff}.

Define the order-$p$ operator
\begin{equation}\label{eq:reciprocal-Hornop}
 \mathcal H_a=
 \nu^\nu\fall{(\theta_a)}\nu(p\theta_b-\theta_a)
 -(-1)^\nu a^\nu
       \prod_{j=0}^{p-1}(\theta_b-p\theta_a-\nu j),
 \qquad \mathcal H_b=\sigma\mathcal H_a\sigma.
\end{equation}
The factorial in the first term is a falling factorial.
Then the exact inhomogeneous system is
\begin{equation}\label{eq:reciprocal-Hornsystem}
 \mathcal H_a\Lambda_p=\nu^\nu \nu!\,a^\nu,\qquad
 \mathcal H_b\Lambda_p=-\nu^\nu \nu!\,b^\nu.
\end{equation}
It follows by substituting \eqref{eq:reciprocal-logcoeff}
and taking a $\nu$-step coefficient ratio.
All coefficients cancel except $(m,n)=(\nu,0)$ in the
first equation, where $\ell_{\nu,0}=-1/\nu$ gives the
displayed source. Exchange gives the second equation.
Replacing $\Lambda_p$ by $(b-a)\mathcal U_p$ gives a linear
system for the symmetric function itself.

The pair of operators is exchanged by the specified involution.
This establishes an explicit linear differential recurrence
compatible with exchange symmetry. It does not identify
the system with a separated equation of the particular form
$A(a,\partial_a)U=A(b,\partial_b)U$, nor establish minimality.

\subsection{A first certificate for the sequence atlas}

At $p=2$, $s=0$, set $X=z/4$. Then
\[
 W=X\frac{(1+3W)^2}{(1-W)^2},\qquad
 W=X+8X^2+88X^3+1128X^4+15800X^5+\cdots.
\]
The algebraic companion has expansion
\[
 \widehat{\mathcal K}_2(0,4X)
 =1+13X+201X^2+3333X^3+57361X^4+\cdots,
\]
with the exact coefficient certificates
\[
 [X^n]W=\frac1n[w^{n-1}]
       \frac{(1+3w)^{2n}}{(1-w)^{2n}}\quad(n\ge1),
 \qquad
 [X^n]\widehat{\mathcal K}_2(0,4X)
 =[w^n]\frac{(1+3w)^{2n+1}}{(1-w)^{2n+2}}.
\]
The corresponding transcendental series has the same
coefficients divided by $2n+1$.
OEIS identifiers for these two sequences have not been
established in the present search. Exact formulas, indexing,
and the extraction operations are retained for later matching;
the lack of an identifier is not a claim of novelty or absence
from the database.

\section{A cyclic-symmetry transfer principle}
\label{sec:cyclic-transfer}

The preceding examples suggest a conditional theorem rather than
a classification of all generating functions. Its ingredients are
a specified finite cyclic action, a normalized primitive, and an
algebraic differential. The identities below combine standard
facts about characters, Euler operators, and algebraic primitives;
no priority claim for these general facts is intended.

\subsection{Which changes preserve algebraicity}

A finite algebraic extension of the argument field cannot make
a transcendental element algebraic: algebraicity in the extension
would imply algebraicity over the original field by transitivity.
Consequently a dominant generically finite algebraic change of
arguments preserves algebraicity in both directions, as do
invertible affine gauges $f\mapsto gf+h$ with algebraic $g\ne0,h$.
This observation applies to changes of coordinates and finite
coverings. It does not apply to specialization to a subvariety,
coefficient extraction, or inverse differential operations.
Those operations can change the algebraic class, as the atlas
already demonstrates.

\subsection{The transfer theorem}

Let $m\ge1$ and let $k$ be a characteristic-zero parameter field, containing a
primitive $m$th root of unity $\zeta$. Parameters are held fixed
under differentiation. Work over its algebraic closure when
discussing exact meromorphic differentials.

\begin{theorem}[Cyclic character and normalized quadrature]
\label{thm:cyclic-transfer}
Let $B(d)\in k[[d]]$ be a nonzero algebraic series with
$\operatorname{ord}_0B=r-1$, where $r\ge1$, and suppose
\begin{equation}\label{eq:cyclic-B-character}
 B(\zeta d)=\zeta^{r-1}B(d).
\end{equation}
Define $A(d)=\int_0^d B(t)\,\dd t$ coefficientwise and
$z=d^m$. Then there are unique formal series $U(z)$ and
an algebraic series $\Phi(z)$ such that
\begin{equation}\label{eq:cyclic-descent}
 A(d)=d^rU(d^m),\qquad
 B(d)=r d^{r-1}\Phi(d^m).
\end{equation}
They satisfy
\begin{equation}\label{eq:cyclic-Euler}
 (m\theta_z+r)U=r\Phi,\qquad U(0)=\Phi(0),
\end{equation}
and therefore
\begin{equation}\label{eq:cyclic-integral}
 U(z)=\frac rm z^{-r/m}\int_0^z
              t^{r/m-1}\Phi(t)\,\dd t.
\end{equation}
Let $C$ be the smooth projective curve with function field
$\overline{k}(d,B)$. Then $U$ is algebraic if and only if
the differential $\eta=B(d)\,\dd d$ is exact on $C$.
If it is not exact, no additional finite algebraic covering
can provide an algebraic primitive.
\end{theorem}
\begin{proof}
The character identity forces the exponents of $B$ to be
$r-1+mn$, $n\ge0$. Integration gives exponents $r+mn$
for $A$, proving the two descents. The series
$B/(r d^{r-1})$ is algebraic over $k(d)$ and hence over
$k(z)$, proving algebraicity of $\Phi$.
Differentiating $A=d^rU(d^m)$ proves
\eqref{eq:cyclic-Euler}; formal inversion gives
\eqref{eq:cyclic-integral}.

The pullback of $\eta$ under $d\mapsto\zeta d$ is
$\zeta^r\eta$. The normalization $A(0)=0$ thus implies
$A(\zeta d)=\zeta^rA(d)$, so the descended $U$ is invariant.

If $U$ is algebraic, then $A=d^rU$ is an algebraic primitive
in a finite extension of $\overline{k}(C)$. Normalized trace
descends it to a meromorphic primitive on $C$.
Conversely, any meromorphic primitive of $\eta$ is regular
at the selected point above $d=0$ and can be normalized to
vanish there. Formal uniqueness then identifies it with $A$.
Dividing by $d^r$ proves algebraicity of $U$.
\end{proof}

The character determines $r$ only modulo $m$.
The actual vanishing order of the normalized primitive
fixes the positive lift $r$, and therefore the Euler shift
$r/m$. A different choice of cyclic subgroup can give a
different quotient coordinate and shift for the same function.
Thus symmetry alone does not specify the full construction.

\subsection{Three outcomes for the same half-Euler bridge}

Take $m=2$, $r=1$, so every case below has the same specified
reflection, the same operator $(2\theta_z+1)$, and the same
normalization $U(0)=\Phi(0)=1$.

First, let
\[
 \Phi_{\mathrm{alg}}(z)=\frac{1+z}{(1-z)^2}.
\]
Then
\[
 B(d)=\frac{1+d^2}{(1-d^2)^2}
 =\partial_d\frac{d}{1-d^2},
 \qquad U_{\mathrm{alg}}(z)=\frac1{1-z}.
\]
The rational differential is exact.

Second, change only the numerator of the rational companion:
\[
 \Phi_{\log}(z)=\frac1{(1-z)^2},\qquad
 U_{\log}(z)=\frac1{2(1-z)}
       +\frac{\operatorname{arctanh}\sqrt z}{2\sqrt z}.
\]
Now $B(d)\,\dd d=\dd d/(1-d^2)^2$ has residues
$-1/4$ at $d=1$ and $1/4$ at $d=-1$. It is not exact,
and $U_{\log}$ is transcendental.
The two rational companions have the same pole location
and order as functions of $z$, but different exactness.

Third, take
\[
 \Phi_{\mathrm{ell}}(z)=\frac1{\sqrt{1-z^2}},\qquad
 U_{\mathrm{ell}}(z)=\frac1{\sqrt z}
       \int_0^{\sqrt z}\frac{\dd t}{\sqrt{1-t^4}}.
\]
On the smooth genus-one curve $w^2=1-d^4$,
the form $\dd d/w$ is a nonzero holomorphic differential.
It has no meromorphic primitive: such a primitive could have
no poles and would therefore be constant on the compact curve.
Thus $U_{\mathrm{ell}}$ is transcendental even though all residues
vanish.
Its coefficient form is
\[
 U_{\mathrm{ell}}(z)=
 \sum_{n\ge0}\frac{\binom{2n}{n}}{4^n(4n+1)}z^{2n}.
\]
The larger action $d\mapsto i d$ also exists here.
In the quotient coordinate $w_0=d^4$ the same function
satisfies $(4\theta_{w_0}+1)V=(1-w_0)^{-1/2}$.
This illustrates the dependence on the chosen cyclic quotient.

All three examples share the same cyclic quotient and Euler bridge,
but exactness is tested on the respective smooth algebraic curve
carrying the differential. The first two curves are $\mathbb P^1_d$;
the third is $w^2=1-d^4$. Thus the examples distinguish rational
exactness, a residue obstruction, and a residue-free positive-genus
obstruction.
A finite argument symmetry and an Euler bridge do not by
themselves decide between them.

\subsection{A complete residue-tuning example}

\begin{corollary}\label[corollary]{cor:residue-tuning}
Let $\alpha=r/m>0$ be rational and let $c\in\C$.
For the normalized equation
\begin{equation}\label{eq:residue-tuning}
 (\theta_z+\alpha)U_{\alpha,c}
 =\alpha\frac{1+cz}{(1-z)^2},\qquad U_{\alpha,c}(0)=1,
\end{equation}
the solution is algebraic if and only if
\begin{equation}\label{eq:residue-tuning-condition}
 \alpha(1+c)=1.
\end{equation}
In that case $U_{\alpha,c}=1/(1-z)$. Otherwise the
solution is transcendental with a logarithmic obstruction.
\end{corollary}
\begin{proof}
On $z=d^m$ the differential in
\cref{thm:cyclic-transfer} is the rational form
$r d^{r-1}(1+cd^m)(1-d^m)^{-2}\,\dd d$.
At $d=1$, equivalently $z=1$ on the selected local
branch, its residue is
\[
 \operatorname*{Res}_{z=1}
 \alpha z^{\alpha-1}\frac{1+cz}{(1-z)^2}\,\dd z
 =\alpha\bigl(\alpha(1+c)-1\bigr).
\]
More generally, at a root $d=\zeta^k$ of $d^m=1$ the residue
is $\zeta^{kr}\alpha\bigl(\alpha(1+c)-1\bigr)$, by the
character of the differential. In particular, for $\alpha=1/2$
the residues at $d=1$ and $d=-1$ are $(c-1)/4$ and $(1-c)/4$;
they vanish simultaneously when $c=1$.
If the displayed residue is nonzero, the transfer theorem proves
transcendence. If it vanishes, direct substitution shows
that $1/(1-z)$ solves \eqref{eq:residue-tuning};
formal uniqueness proves the assertion.
\end{proof}

The dependence on the residue is also explicit:
\[
 U_{\alpha,c}=
 \frac{\alpha(1+c)}{1-z}
 +\bigl(1-\alpha(1+c)\bigr)
       \sum_{n\ge0}\frac{\alpha}{n+\alpha}z^n.
\]
For positive rational $\alpha$ the last series always
has a nonzero residue obstruction on the root covering.
The algebraic case is exactly the cancellation of its
coefficient. This supplies a concrete parameter criterion
within a fixed family, without claiming a universal
criterion from symmetry or operator order alone.

\subsection{Consequences for hierarchy building}

The reciprocal-root family of \cref{sec:reciprocal} has
$m=2,r=1$, with normalized primitive $A=\log T_p$ and
$B=\partial_d\log T_p$. The theorem recovers its canonical
half-Euler bridge, while the residues of $\dd t/t$
give its logarithmic obstruction.

\begin{remark}[Relation to the published hierarchy]
The Narayana--GWW factors established in~\cite{VoloshynRecursions}
have shifts $j/(p-1)$. On the covering $Y=d^{p-1}$ they fit the
same cyclic formula with $m=p-1,r=j$.
This explains the form of an individual inverse factor.
Which characters $j$ occur, and how many factors are
needed, are still determined by the Horn parameter
balancing in the original problem. This is an application of the
transfer language to that published construction, not a derivation of
its factorization from cyclic symmetry alone.
\end{remark}

There is also a simple persistence principle. Suppose a
normalized scalar chain satisfies $F_{j-1}=D_jF_j$,
where each $D_j$ is a finite differential operator with
algebraic coefficients. If some $F_j$ is transcendental,
then every later $F_{j+1},F_{j+2},\ldots$ is transcendental:
otherwise applying the intervening differential operators
would make $F_j$ algebraic. This uses closure of algebraic
functions under differentiation. It applies within the
specified scalar chain; sums of branches or projections
can cancel obstructions and require a separate argument.

The resulting research procedure is conditional but concrete:
identify an independently meaningful symmetry and its action
on a differential; fix the primitive by its normalization;
read off the cyclic character and vanishing order; and test
exactness on the actual algebraic curve.
Adjoining a root solely to manufacture a chosen Euler shift
does not establish that the group is a natural symmetry of
the original generating-function problem.

\section{Symmetry data and the meaning of equivalence}

The atlas has several different notions of equivalence:
equality of one projected sequence; rational equivalence of
algebraic function fields; a transformation of arguments preserving
an equation; and preservation of a chosen normalized branch.
These notions should be stored separately.

A quadratic example makes the distinction explicit.
Write
\begin{equation}\label{eq:quadratic-projective}
 BF^2-LF+C=0,\qquad [B:L:C]\in\mathbb P^2.
\end{equation}
The value transformations $F\mapsto1-F$ and $F\mapsto1/F$
induce the projective coefficient transformations
\begin{equation}\label{eq:S3}
 [B:L:C]\mapsto[B:2B-L:B-L+C],\qquad
 [B:L:C]\mapsto[C:L:B].
\end{equation}
They generate the group $S_3$ permuting the marked values
$0,1,\infty$ of $F$. Each is an involution and their product
has order three. Both preserve the discriminant conic
$L^2-4BC=0$.

For the quadratic unary--binary member the affine chart is
$[B:L:C]=[b:1-a:1]$. The induced transformations may leave this
chart or move the normalized power-series branch. Therefore
\eqref{eq:S3} describes an action on the marked family of equations,
not automatically a symmetry group of the original germ.
The permutation of the two roots above fixed arguments is another
operation altogether. Similarly, the cubic degree of $H_{2,3}$
does not by itself assign an $S_3$ action to its argument plane.

For reference, the cubic ramification locus \eqref{eq:delta}
admits the parameterization
\begin{equation}\label{eq:critical}
 x=\frac{2u-3}{u^2},\qquad y=\frac{2-u}{u^3},
\end{equation}
obtained from $P(u)=P'(u)=0$.
At $(x,y)=(1/3,-1/27)$,
$P(u)=-(u-3)^3/27$, giving a triple root outside the
positive-weight region. At a simple double root the local generic
ramification is square-root, whereas a generic perturbation of this
triple root has cube-root behavior.
Equation degree, local ramification, and an argument symmetry group
are thus distinct pieces of data.

\subsection{Symmetry records and orbits of projections}

A symmetry record consists of the group, its argument maps, the
required transformation of the dependent value, its action on the
selected local branches, and the defining operator ideal. The
$C_2$ reciprocal action of \cref{sec:reciprocal}, the cyclic character
of \cref{thm:cyclic-transfer}, and the marked-quadratic $S_3$ above
are different records. The lifted tetrahedral $S_4$ in the published
GWW problem acts on a four-root configuration and must not be
silently substituted for an action on one normalized argument germ.
Monodromy is recorded separately.

The relation to linear representations can be stated explicitly.
Suppose $G$ acts birationally on arguments $z=(x,y)$ and that a
$G$-stable domain, or a suitable covering, and coherent branches
have been chosen. Nonzero multipliers satisfying
\[
 j_e(z)=1,\qquad j_{gh}(z)=j_g(z)j_h(g^{-1}z)
\]
define linear operators on the chosen function space by
\[
 (T_gf)(z)=j_g(z)f(g^{-1}z),\qquad T_gT_h=T_{gh}.
\]
The argument maps may be nonlinear while each $T_g$ is linear in
$f$. For algebraic multivalued multipliers, such a group action
requires compatible choices on a covering or a group lift; a
projective action must not be silently treated as an ordinary one.
Covariance of a linear differential system transports its local
solution spaces. An action on one fixed local space additionally
requires compatible continuation identifications.

For a fixed function, the space
$V_F=\operatorname{span}_{\C}\{T_gF:g\in G\}$ is stable whenever
the action is defined. If $G$ is finite, its dimension is at most
$|G|$; an invariant scalar function spans only the trivial
one-dimensional representation. Thus an infinite collection of
generating functions need not produce an infinite-dimensional
representation, and inequivalent analytic functions can give the
same abstract representation. A distinguished germ, its grading,
and its extraction rules retain additional information. Transformations
of the dependent value such as $F\mapsto1/F$ are not linear
operators on this function space and require a separate realization.
The atlas therefore records concrete functional realizations and
their compatibility data, rather than claiming a classification of
abstract group representations.

If a specified extraction $\Pi$ satisfies a verified intertwining
relation $\Pi U_g=V_g\Pi$, it transports that symmetry to the
projected objects. More generally, a finite family of admissible
extractions permuted by the group should be stored as an orbit:
the vector of their generating functions can retain a symmetry
that no individual scalar projection retains. All relevant
extractions and branch continuations must be defined in the chosen
charts; an arbitrary projective substitution need not preserve
formal series at the origin or nonnegative coefficient gradings.
This provides an organizing rule for the atlas, not a claim that
all its projections already have such an equivariant description.

The intended subsequent symmetry problem is to find rational or
projective argument transformations, together with any required
transformation of the dependent value, that preserve the chosen
relations and track their branches. The present coefficient atlas
provides test cases for that problem.

\section{Two intersecting array hierarchies}
\label{sec:intersecting}

The atlas can contain several hierarchies through the same node. A
particularly useful example is the power-sum factorial family recorded
by Peter Bala in the 19 September 2021 formulas of \OEIS{A111910}.
Its parameter is not the differential order of the published
Narayana--GWW hierarchy, nor an entrywise exponent.

\subsection{Power-sum factorials: Pascal, Narayana, GWW, and Narayana squares}

For an integer $d\ge0$ put
\begin{equation}\label{eq:power-factorial}
 s_d(j)=\sum_{\ell=1}^j\ell^d,\qquad
 a_d(0)=1,\qquad a_d(n)=\prod_{j=1}^n s_d(j),\qquad
 T_d(n,k)=\frac{a_d(n)}{a_d(k)a_d(n-k)}.
\end{equation}
Write $F_d(X,Y)=\sum_{m,n\ge0}T_d(m+n,m)X^mY^n$.
The elementary power-sum formulas give
\[
 a_0(n)=n!,\quad a_1(n)=\frac{n!(n+1)!}{2^n},\quad
 a_2(n)=\frac{(n+1)!(2n+1)!}{12^n},\quad
 a_3(n)=a_1(n)^2.
\]
Factors $c^n$ in $a_d(n)$ cancel from $T_d$. Consequently
\begin{equation}\label{eq:four-power-nodes}
\begin{array}{c|l|l}
 d& T_d(n,k)&\text{OEIS node}\\\hline
 0&\binom nk&\text{A007318: Pascal}\\
 1&N(n+1,k+1)&\text{A001263: Narayana, shifted rows}\\
 2&\displaystyle\frac{(n+1)!(2n+1)!}
 {(k+1)!(2k+1)!(n-k+1)!(2n-2k+1)!}
 &\text{A111910: the GWW square array}\\
 3&N(n+1,k+1)^2&\text{A174158: Narayana squares}.
\end{array}
\end{equation}
Here $N(n,k)=n^{-1}\binom nk\binom n{k-1}$. The $d=2$
function is the square-array packaging of the self-dual GWW sector
in~\cite{VoloshynRecursions}. Identification with another Horn
companion requires its specified grading or intertwiner; these
objects are not equated merely because they have the same parameter.

The family continues algebraically as a definition of rational
coefficient arrays. It need not continue as integer triangles:
\begin{equation}\label{eq:power-integrality-failure}
 T_4(4,2)=\frac{(1+2^4+3^4)(1+2^4+3^4+4^4)}{1+2^4}
 =\frac{34692}{17}.
\end{equation}
Thus later members do not automatically define integer OEIS entries
in this normalization. Parameter adjacency in this family is a
relation between definitions, not an asserted differential transition
from $F_d$ to $F_{d+1}$.

\subsection{A common projective covariance criterion}

Let $P$ be a nonzero polynomial with $P(0)=0$, $P(j)\ne0$ for
positive integers $j$, and
\begin{equation}\label{eq:reflection-P}
 P(-1-t)=\epsilon P(t),\qquad\epsilon\in\{1,-1\}.
\end{equation}
Put $a_P(n)=\prod_{j=1}^nP(j)$ and
$F_P=\sum_{m,n\ge0}a_P(m+n)X^mY^n/(a_P(m)a_P(n))$.
With $\Theta=\theta_X+\theta_Y$, define
\[
 L_X=P(\theta_X)-XP(\Theta+1),\qquad
 L_Y=P(\theta_Y)-YP(\Theta+1).
\]
\begin{proposition}[Projective covariance of the system]\label[proposition]{prop:power-S3}
The equations $L_XF=L_YF=0$, normalized by $F(0,0)=1$,
determine $F_P$ uniquely as a formal series. On their spaces of
local solutions the operators
\begin{equation}\label{eq:power-SR}
 (\mathsf SF)(X,Y)=F(Y,X),\qquad
 (\mathsf R_\epsilon F)(X,Y)=X^{-2}F(1/X,\epsilon Y/X)
\end{equation}
realize the relations
$\mathsf S^2=\mathsf R_\epsilon^2=(\mathsf S\mathsf R_\epsilon)^3=1$.
They give a specified projective $S_3$ covariance of the system.
They need not preserve its distinguished formal branch.
\end{proposition}
\begin{proof}
The coefficient ratio in the $X$ direction is
$P(m+n+1)/P(m+1)$, proving the equations and uniqueness.
Exchange interchanges $L_X,L_Y$. Direct conjugation using
\eqref{eq:reflection-P} gives the operator identities
\[
 L_X\mathsf R_\epsilon=-\epsilon\mathsf R_\epsilon X^{-1}L_X,
 \qquad
 L_Y\mathsf R_\epsilon=\mathsf R_\epsilon
       (L_Y-YX^{-1}L_X).
\]
The changes of arguments are transpositions of three projective
coordinates, after an appropriate sign choice for the chart.
Their relations, including the weight $X^{-2}$, can also be checked
by composition. This proves preservation of the operator ideal,
not equality of a selected branch with each of its transforms.
\end{proof}

For $d\ge1$, the polynomial continuation of $s_d(t)$ obeys
\[
 s_d(-1-t)=(-1)^{d+1}s_d(t).
\]
Indeed both sides, with the indicated sign, have difference $t^d$
under $t\mapsto t-1$ and vanish at zero; use $s_d(-1)=0$.
Thus \cref{prop:power-S3} applies to all $F_d$ with $d\ge1$,
with $\epsilon=(-1)^{d+1}$. This is an exhibited covariance,
not a maximality theorem for all birational transformations.

A different family is obtained by coefficientwise powers of the
ordinary Narayana parent:
\begin{equation}\label{eq:Hadamard-N-family}
 Q_r(X,Y)=\sum_{m,n\ge0}
 \left[\frac{(m+n+1)!(m+n)!}
 {m!(m+1)!n!(n+1)!}\right]^r X^mY^n,\qquad r\ge1.
\end{equation}
Here $P(t)=t^r(t+1)^r$ and $\epsilon=1$. Hence every member
has the same displayed $S_3$ covariance of its normalized Horn
system, whose two written operators have order $2r$; no assertion
of their minimality is intended. The two families have the certified intersections
\begin{equation}\label{eq:hierarchy-intersections}
 F_1=Q_1=\mathcal S_N,\qquad F_3=Q_2.
\end{equation}
Between these nodes the power-sum family passes through the GWW
member $F_2$; the Hadamard-power family does not. Both constructions
are distinct from increasing the differential order in the published
Narayana--GWW hierarchies.

\subsection{A nonalgebraic intersection node}

The Hadamard square $Q_2=\mathcal S_N\odot\mathcal S_N$
is D-finite but not algebraic. The following obstruction also
identifies a non-Liouvillian projected node. Define
\[
 G(z)=Q_2(z,z)=\sum_{n\ge0}a_nz^n,\qquad
 A(z)=\sum_{n\ge0}f_nz^n,\qquad
 f_n=\sum_{k=0}^n\binom nk^4.
\]
Thus $a_n$ is the sum of row $n+1$ of \OEIS{A174158},
namely term $n+1$ of \OEIS{A319743}, while $f_n$ is
\OEIS{A005260}.
\begin{proposition}[A certified non-Liouvillian projection]\label[proposition]{prop:N-square-obstruction}
The coefficient and differential bridges are
\begin{align}\label{eq:N-square-row-bridge}
 5(n+1)(n+2)^3a_n
 &=2(4n+3)(4n+5)f_n+(n+1)(3n+5)f_{n+1},\\\label{eq:N-square-op-bridge}
 5z(\theta+1)(\theta+2)^3G
 &=\bigl[(3+32z)\theta^2+(2+64z)\theta+30z\bigr]A,
 \qquad\theta=z\partial_z.
\end{align}
The series $G$ is not Liouvillian over $\C(z)$. Consequently
$Q_2$ is not algebraic over $\C(X,Y)$.
\end{proposition}
\begin{proof}
The all-$n$ summation certificate for
\eqref{eq:N-square-row-bridge} is included in the supplementary
note and \texttt{narayana\_squares/verify.py}; it is a rational
telescoping identity plus an antisymmetric summand, not a fit to
initial data. Summing proves \eqref{eq:N-square-op-bridge}.
The fourth-Franel recurrence~\cite{BelbachirOtmani} gives
\[
 [\theta^3-2z(2\theta+1)(3\theta^2+3\theta+1)
 -4z^2(\theta+1)(4\theta+3)(4\theta+5)]A=0.
\]
Its monic normalization is the symmetric square of
\[
 u''+\frac{128z^2+18z-1}{z(4z+1)(16z-1)}u'
       +\frac{15z+1}{z(4z+1)(16z-1)}u=0.
\]
The finite local exponents are $(0,0)$ at zero and $(0,1/2)$
at $-1/4$ and $1/16$; the exponents at infinity are $3/8,5/8$.
An invariant monodromy line would give a rational logarithmic
derivative with nonnegative finite residues but negative sum
$-3/8$ or $-5/8$, which is impossible. The Wronskian has a
simple pole at zero, forcing a logarithmic solution and a nontrivial
unipotent monodromy. Its determinant character is finite, since the
Wronskian is algebraic. Irreducibility excludes the triangular
case, while the nonidentity unipotent monodromy excludes both
finite and imprimitive groups: neither a finite group nor the
normalizer of a torus contains such an element. The classification
of second-order differential Galois groups~\cite{Singer2009}
therefore gives connected group $\mathrm{SL}_2$.
Its symmetric square is irreducible and non-Liouvillian: the
representation on $\mathrm{Sym}^2(\C^2)$ is irreducible and has
no finite orbit of lines, so the scalar criterion used in
\cref{lem:unipotent-no-liouvillian} excludes every nonzero
Liouvillian solution.
The normalized function $A$ is the square of the analytic solution
$u(0)=1$ and is not Liouvillian.

Let $w$ be the right side of \eqref{eq:N-square-op-bridge}.
Reduction of $w,w',w''$ in the basis $A,A',A''$ has determinant
\[
 \frac{160z(z-1)(11z^3-217z^2+67z-1)}{(4z+1)^2(16z-1)^2}\ne0.
\]
Therefore $A$ is a rational differential combination of $w$;
Liouvillianity of $G$ would imply that of $A$, a contradiction.
An algebraic relation for $Q_2$ could be divided by the maximal
common factor $Y-X$ in its coefficients and then specialized to
$Y=X=z$, contradicting transcendence of $G$.
\end{proof}

The supplement gives an exact algebraic-period representation and
the complete normalized Horn system of $Q_2$, as well as a
non-Liouvillian obstruction for its integrable two-variable
connection. That last statement uses both partial derivations;
it is not a classification with one argument held constant. The
axes of $Q_2$ are rational. Likewise, a quadrature in one argument
of an algebraic function, with the other treated as a parameter,
must not be confused with a period viewed as a function of that
parameter. We make no claim here about full generic Galois groups
or minimal orders for all higher $Q_r$ or $F_d$.

Coefficientwise squaring supplies an additional atlas edge, rather
than an operation preserving algebraicity. Even in one variable,
\[
 (1-4z)^{-1/2}\mathbin{\odot}(1-4z)^{-1/2}
 ={}_2F_1(1/2,1/2;1;16z)
\]
is non-Liouvillian, although its inputs are algebraic. Univariate
rational series are closed under Hadamard squaring, and the
Hadamard product of a univariate rational and algebraic series is
algebraic; D-finiteness is preserved in any finite number of
variables~\cite{ChyzakMishnaSalvy}. The rational assertions are
univariate. Ordinary multiplication, in contrast, preserves both
algebraicity and Liouvillianity. The two intersecting hierarchies
therefore give a controlled example in which projective covariance
persists while the analytic class changes.

\subsection{Squared Narayana: factorial normalization and a confluent boundary}
\label{sec:N-square-confluence}

The same node gives an explicit differential row construction and a
controlled test of coefficient normalization. Put
$c_{m,n}=N(m+n+1,m+1)^2$ and
$q_n(X)=\sum_{m\ge0}c_{m,n}X^m$, so that
$Q_2=\sum_{n\ge0}q_n(X)Y^n$. The coefficient ratio gives
\begin{equation}\label{eq:N-square-q-rec}
 q_{n+1}=\frac{(\theta_X+n+1)^2(\theta_X+n+2)^2}
 {(n+1)^2(n+2)^2}\,q_n,\qquad q_0=(1-X)^{-1}.
\end{equation}
These are fixed-index sections of the square array, not the finite
rows of the conventional triangle. Dividing coefficients by the factorial
of this index defines the mixed ordinary/exponential function
\begin{equation}\label{eq:N-square-E}
 \mathcal E_N(X,Y)=\sum_{m,n\ge0}c_{m,n}X^m\frac{Y^n}{n!}.
\end{equation}
It is jointly D-finite by Hadamard closure. With
$\Theta=\theta_X+\theta_Y$, its uniquely normalized Horn system is
\begin{align}\label{eq:N-square-E-X}
 \theta_X^2(\theta_X+1)^2\mathcal E_N
 &=X(\Theta+1)^2(\Theta+2)^2\mathcal E_N,\\\label{eq:N-square-E-Y}
 \theta_Y^3(\theta_Y+1)^2\mathcal E_N
 &=Y(\Theta+1)^2(\Theta+2)^2\mathcal E_N,
 \qquad \mathcal E_N(0,0)=1.
\end{align}
Again the coefficient ratios prove existence and uniqueness. Its axes
are $(1-X)^{-1}$ and $e^Y$. Consequently $\mathcal E_N$ is not
algebraic: specialization at $X=0$ of an algebraic power series would
be algebraic. More generally, division by $(n!)^r$ for any positive
integer $r$ gives the entire nonpolynomial axis
$\sum_{n\ge0}Y^n/(n!)^r$, and so cannot algebraize this array.
This index normalization differs from normalization by the conventional
row number $m+n+1$.

\begin{proposition}[A locally uniform confluent boundary]\label[proposition]{prop:N-square-confluence}
As $\varepsilon\to0^+$,
\begin{equation}\label{eq:N-square-confluent-limit}
 \varepsilon\mathcal E_N(1-\varepsilon,\varepsilon^4t)
 \longrightarrow
 \mathcal J_N(t):={}_3F_3\!\left(
 \begin{matrix}1/4,1/2,3/4\\1,2,2\end{matrix};256t\right)
\end{equation}
coefficientwise and locally uniformly for $t\in\C$.
The limiting function is not Liouvillian over $\C(t)$.
\end{proposition}
\begin{proof}
For fixed $n$,
\[
 c_{m,n}=\frac{(m+1)_n^2(m+2)_n^2}{[n!(n+1)!]^2}
\]
is a polynomial of degree $4n$ in $m$, with leading coefficient
$[n!(n+1)!]^{-2}$. The elementary moment limit
\[
 \varepsilon^{j+1}\sum_{m\ge0}m^j(1-\varepsilon)^m\longrightarrow j!
\]
follows by expansion in falling factorials. It gives
\[
 \frac{\varepsilon^{4n+1}q_n(1-\varepsilon)}{n!}
 \longrightarrow d_n:=\frac{(4n)!}{(n!)^3((n+1)!)^2}.
\]
For $0<\varepsilon<1$, use
$c_{m,n}\le(m+n+1)^{4n}/[n!(n+1)!]^2$ and
$\sum_{m\ge0}m^j(1-\varepsilon)^m\le j!\varepsilon^{-j-1}$.
The binomial expansion then gives
\[
 0\le\frac{\varepsilon^{4n+1}q_n(1-\varepsilon)}{n!}
 \le d_n\sum_{k=0}^{4n}\frac{((n+1)\varepsilon)^k}{k!}
 \le d_ne^{(n+1)\varepsilon}.
\]
Since $d_{n+1}/d_n\sim256/n$, this is a summable majorant on
each compact $t$-set, uniformly for
$0<\varepsilon\le\varepsilon_0<1$. The factorial multiplication
formula identifies $\sum d_nt^n$ with the displayed ${}_3F_3$.

For $\theta=t\partial_t$, its equation is
\begin{equation}\label{eq:N-square-J-ODE}
 \left[\theta^2(\theta+1)^2
 -256t(\theta+1/4)(\theta+1/2)(\theta+3/4)\right]\mathcal J_N=0.
\end{equation}
The numerator parameters have no integral differences with the full
denominator list $1,1,2,2$. The confluent hypergeometric
irreducibility criterion of Katz, recalled in~\cite{SabbahYu},
therefore makes this operator irreducible over $\C(t)$.
The regular-singular exponents at zero are $0,0,-1,-1$.
Local monodromy is unipotent and nonidentity: a meromorphic
solution could have at most a simple pole, but the coefficient
equation at $t^0$ forces its $t^{-1}$ coefficient to vanish;
all nonnegative coefficients are then determined by the constant.
Thus only one of the four independent solutions is meromorphic.
The non-Liouvillian conclusion follows from
\cref{lem:unipotent-no-liouvillian}.
\end{proof}

The scale $Y=\varepsilon^4t$ is forced by the pole order $4n+1$
of $q_n$ at $X=1$. This supplies a certified confluent edge in the
atlas, from a mixed ordinary/exponential normalization to a
non-Liouvillian univariate boundary. It does not yet prove
non-Liouvillianity of $\mathcal E_N$: transfer across this singular
limit requires a separate differential-module argument. In particular,
the Liouvillian axis $e^Y$ is not a classification of the full function.
The supplementary normalization certificate also gives the conventional
row-polynomial recurrence and proposed additions to \OEIS{A174158}.

\section{An icosahedral specialization of the tree parent}

A finite projective group can enter the atlas through an explicit
specialization, rather than through a proposed analogy between
groups. The following example is obtained from the classical Klein
covering~\cite{Nash}. We work over $\C(z)$ when discussing
geometric monodromy and radical expressions.
The object first constructed here is a univariate reference function.
It has not been identified with an OEIS sequence or with a triangle
having $A_5$ argument covariance.

Put $a(v)=1+10v+5v^2$ and define the formal branch
\begin{equation}\label{eq:ico-tree}
 V=z\,a(V)^3,\qquad V(0)=0.
\end{equation}
Its first coefficients are
\[
 V=z+30z^2+1215z^3+56650z^4+2867025z^5
       +153102000z^6+\cdots.
\]
The implicit-function theorem gives a unique formal series in
$z\mathbb Z[[z]]$. Its integrality and positivity also follow
directly from the tree interpretation below.

\begin{proposition}[A degree-six icosahedral tree function]\label[proposition]{prop:ico-tree}
The branch $V$ has algebraic degree exactly six. The normal
closure of $\C(z,V)/\C(z)$ has Galois group $A_5$, acting
transitively on the six branches. In particular $V$ is algebraic
and Liouvillian but cannot be expressed by radicals over $\C(z)$.
The degree-six covering itself has trivial deck group.
\end{proposition}
\begin{proof}
The rational map
\begin{equation}\label{eq:ico-map}
 z=R(v)=\frac{v}{(1+10v+5v^2)^3}
\end{equation}
has coprime numerator and denominator and degree six. This proves
the field-degree assertion. Its derivative is
\[
 R'(v)=\frac{1-20v-25v^2}{(1+10v+5v^2)^4}.
\]
The two distinct finite critical points have the same value
$25/1728$: the polynomial $1728v-25a(v)^3$ is divisible by
$25v^2+20v-1$. The complete ramification data are
\begin{equation}\label{eq:ico-passport}
 \begin{array}{c|c}
 \text{branch value}&\text{ramification indices}\\ \hline
 0&5,1\\
 25/1728&2,2,1,1\\
 \infty&3,3
 \end{array}
\end{equation}
Indeed, $v=\infty$ is a zero of order five of $R$, whereas
$v=0$ is a simple zero; the two roots of $a$ are poles of order
three. The two remaining critical points are simple. These
indices exhaust the total ramification $2\cdot6-2=10$.

The branch generators therefore have orders $5,2,3$, with
product one. Their group is a nontrivial quotient of the spherical
triangle group of signature $(2,3,5)$, namely $A_5$.
Simplicity of $A_5$ makes this quotient $A_5$ itself.
This is the geometric monodromy and the Galois group of the normal
closure. Its nonsolvability excludes a radical expression for
$V$, while algebraicity already implies Liouvillianity.

A deck transformation must fix $0$ and $\infty$ separately:
they are distinguished by their different ramification indices
in the fibre over zero. It is therefore $v\mapsto cv$.
Since $R(v)=v+O(v^2)$, the identity $R(cv)=R(v)$ forces $c=1$.
\end{proof}

The polynomial discriminant supplies a further exact certificate:
\begin{equation}\label{eq:ico-discriminant}
 \operatorname{disc}_v\bigl(z\,a(v)^3-v\bigr)
 =5^{13}z^4(1728z-25)^2.
\end{equation}
The group assertion in \cref{prop:ico-tree} is over $\C(z)$;
it does not identify the arithmetic Galois group over $\Q(z)$.

\subsection{A certified edge to the prescribed-arity atlas}

Expanding the vertex polynomial gives
\begin{equation}\label{eq:ico-weights}
 a(v)^3=1+30v+315v^2+1300v^3+1575v^4+750v^5+125v^6.
\end{equation}
Let these coefficients be $w_0,\ldots,w_6$. Equation
\eqref{eq:ico-tree} counts plane rooted trees by vertices, with
$w_j$ colours for a vertex of outdegree $j$. If $T=V/z$, then
\begin{equation}\label{eq:ico-atlas-edge}
 T=1+\sum_{j=1}^6 w_jz^jT^j
 =T_{\{1,\ldots,6\}}(w_1z,w_2z^2,\ldots,w_6z^6).
\end{equation}
This is an explicit weighted section of the parent in
\eqref{eq:universal-intro}. The equation, rather than a numerical
match, certifies the edge connecting the icosahedral node to the
existing tree atlas. Lagrange inversion yields, for $n\ge1$,
\begin{equation}\label{eq:ico-coeff}
 [z^n]V=\frac1n\sum_{j=0}^{\lfloor(n-1)/2\rfloor}
 \frac{(3n)!\,5^j10^{n-1-2j}}
 {j!(n-1-2j)!(2n+1+j)!}.
\end{equation}
The same map gives the explicit nonlinear differential equation
\begin{equation}\label{eq:ico-nonlinear}
 z(1-20V-25V^2)V'=V(1+10V+5V^2).
\end{equation}
This does not assert an identification with a separated self-dual
differential recursion.

There is also an infinite forest-power family. For every positive
integer $r$,
\begin{equation}\label{eq:ico-forest}
 [z^n]T^r=\frac{r}{n+r}
       [v^n](1+10v+5v^2)^{3(n+r)},\qquad n\ge0.
\end{equation}
Every $T^r$ has the same degree-six function field and hence the
same geometric normal closure. To see this, put
$K=\C(z,v^r)\subseteq\C(v)$. The extension $\C(v)/K$ is
Galois, since it splits $X^r-v^r$ and contains all roots of unity.
Its automorphisms fix $z$, so are deck transformations of
\eqref{eq:ico-map}; these have just been proved trivial.
Consequently $K=\C(v)$, and replacing $v^r$ by $T^r=v^r/z^r$
does not change the field. This is a hierarchy of ordinary forest
powers, distinct from a hierarchy defined by increasing
differential order.

\subsection{The natural triangle behind the section}

There is a more economical parent than the six-arity coloured
description. Let
\begin{equation}\label{eq:ico-triangle-parent}
 H=H_{3,6}=1+xH^3+yH^6,\qquad F=H^3.
\end{equation}
Then, exactly,
\begin{equation}\label{eq:ico-triangle-section}
 F=(1+xF+yF^2)^3,\qquad V(z)=zF(10z,5z^2).
\end{equation}
Thus $V$ is a weighted section of a genuine mixed-arity forest
array already covered by \cref{prop:coeff}. Its triangular reading is
\begin{equation}\label{eq:ico-triangle-coeff}
 A(n,k)=[x^{n-k}y^k]F
 =\frac{3(3n+3k+2)!}{(n-k)!k!(2n+3k+3)!},\quad 0\le k\le n.
\end{equation}
The first rows are
\[
 \begin{array}{c|rrrrr}
 n&k=0&k=1&k=2&k=3&k=4\\ \hline
 0&1\\1&3&3\\2&12&33&21\\
 3&55&273&408&190\\4&273&2040&5130&5313&1950
 \end{array}
\]
All entries are nonnegative integers because $F$ counts ordered
forests of three trees with allowed arities $3$ and $6$.
Equation \eqref{eq:ico-triangle-section} reads this array along
weighted lines $m+2k=N$, not along ordinary row sums. In particular,
\[
 [z^{N+1}]V=\sum_{k=0}^{\lfloor N/2\rfloor}
 10^{N-2k}5^k[x^{N-2k}y^k]F.
\]
No OEIS identifier has been established for this particular
triangular reading either.

The specialization of the group is substantial. Introduce a mark $u$:
\[
 V_u=zF(10z,5uz^2)=z(1+10V_u+5uV_u^2)^3.
\]
For generic fixed complex $u$, its geometric monodromy is $S_6$.
Indeed the map $v/(1+10v+5uv^2)^3$ has a five-cycle above zero,
two simple critical points with distinct critical values, and
two poles of order three. The five-cycle makes any transitive
degree-six monodromy group primitive: a nontrivial block system
would have blocks of size two or three and cannot accommodate
that cycle. A simple critical value supplies a transposition;
a primitive permutation group containing a transposition is $S_6$.
For completeness, after the factor $-5^{13}u^{10}z^4$ is removed
from the polynomial discriminant, the remaining quadratic in $z$
has discriminant
\[
 116640000(u-1)^2(u+4)^3.
\]
The two simple critical values coalesce at $u=1$, giving the
$A_5$ passport in \eqref{eq:ico-passport}. The group of that
section must therefore not be assigned to the full triangle.
The displayed generic argument excludes degenerate parameters;
it is not a classification of all exceptional $u$.

\subsection{Where the projective action lives}

The connection with Klein's invariant can be checked without
solving the sextic. In the standard parameter $t$, set
\[
 f(t)=t(t^{10}+11t^5-1),\qquad
 H(t)=-(t^{20}+1)+228(t^{15}-t^5)-494t^{10}.
\]
The degree-sixty quotient of the icosahedral Mobius action is
$I=H^3/(1728f^5)$~\cite{Nash}. Write $w=t^5$ and put
\[
 A(w)=1+228w+494w^2-228w^3+w^4,\qquad
 B(w)=1-11w-w^2.
\]
The exact rational identities
\begin{equation}\label{eq:ico-klein-bridge}
 q=\frac1{1728I}=\frac{wB(w)^5}{A(w)^3},\qquad
 U=\frac{w}{B(w)},\qquad
 q=\frac{U}{(1+250U+3125U^2)^3}
\end{equation}
give \eqref{eq:ico-map} after $V=25U$, $z=25q$.
Thus the full $A_5$ acts by Mobius transformations of $t$ and
leaves $z(t)$ invariant. Passing through the degree-ten map
$t\mapsto V$ gives the degree-six, non-Galois covering above.
The same $A_5$ now acts on its six inverse branches; it is not
a group of deck transformations in the single coordinate $V$.
In particular it does not preserve the chosen Taylor branch
as a scalar function. No $A_5$ action on the two independent
arguments of the earlier tree parents is asserted.

The invariant coefficients themselves are recorded in
\OEIS{A128808} (degree twenty) and \OEIS{A128809} (degree thirty).
These finite lists should not be confused with the coefficients
of the inverse branch $V$.

This example separates three useful atlas labels: algebraic
degree six, nonsolvable finite monodromy, and a positive
combinatorial realization. Their coexistence gives a concrete
comparison point for the Narayana--GWW constructions, without
claiming an operator equivalence between them. An OEIS identifier
for the coefficient sequence of $V$ has not been established;
this is not evidence of its absence or novelty.

\section{Concrete argument actions beyond a projective line}

The icosahedral section does not exhaust the question of argument
symmetries. Three complementary examples distinguish invariance of
a generating function, covariance of a differential system, and
invariance of a functional-equation kernel. We use $D_{2m}$ for
the dihedral group of order $2m$.

\subsection{Lattice arguments and dihedral actions}

For a Laurent step polynomial $P(x,y)$, unrestricted walks have
the rational generating function
\[
 W(x,y;t)=\frac1{1-tP(x,y)}.
\]
It belongs to $\Q[x^{\pm1},y^{\pm1}][[t]]$; the two endpoint
arguments need not have nonnegative exponents. For square-lattice
steps take $P=x+x^{-1}+y+y^{-1}$. The substitutions
\[
 r(x,y)=(y^{-1},x),\qquad s(x,y)=(y,x)
\]
preserve both $P$ and $W$ and generate $D_8$.
The constant terms at even lengths give the certified OEIS edge
\[
 [x^0y^0t^{2n}]W=\binom{2n}{n}^2.
\]
This is \OEIS{A002894}. Equivalently, the return series graded by
half-length is the Hadamard square of \OEIS{A000984},
\[
 \sum_{n\ge0}\binom{2n}{n}^{\!2}z^n
 =B(z,1)\odot B(z,1)
 ={}_2F_1\left(\tfrac12,\tfrac12;1;16z\right).
\]
Adding the two triangular-lattice directions gives
\[
 P=x+x^{-1}+y+y^{-1}+x/y+y/x.
\]
Now $r(x,y)=(x/y,x)$ and $s(x,y)=(y,x)$ generate $D_{12}$,
again preserving $W$ itself. Its return coefficients are
\OEIS{A002898}, beginning $1,0,6,12,90,360,2040,\ldots$.
These are actual monomial argument actions. Their constant-term
projections need not be rational or algebraic merely because the
parent is rational and the group is finite.

For quarter-plane walks, a different group is extracted from the
kernel. The canonical two-involution groups in the classical
small-step classification have orders $4,6,8$ or are infinite
dihedral~\cite{BousquetMelouMishna}. They preserve the kernel;
boundary terms generally prevent invariance of the counting
series itself. For example Gessel's polynomial
$P=x+x^{-1}+xy+(xy)^{-1}$ is preserved by
\[
 (x,y)\mapsto(x,(x^2y)^{-1}),\qquad
 (x,y)\mapsto((xy)^{-1},y).
\]
Their group is $D_8$, and the quarter-plane counting function is
algebraic~\cite{BostanKurkovaRaschel}. The square-lattice $D_8$
above is an enlarged symmetry group of its Laurent polynomial,
not the canonical two-involution group of order four for that
quarter-plane model. These two group records must stay separate.

\subsection{A birational action of the symmetric group on five letters}

Five labelled points on $\mathbb P^1$, modulo simultaneous
Mobius transformations, have two independent coordinates.
Normalize three points to $(0,1,\infty)$ and write the remaining
two as $(x,y)$. Relabelling the five points and renormalizing
gives a faithful birational $S_5$ action. Adjacent transpositions
can be represented by
\begin{equation}\label{eq:M05-generators}
 \begin{aligned}
 s_1(x,y)&=(1-x,1-y),\\
 s_2(x,y)&=\left(\frac{x}{x-1},\frac{y}{y-1}\right),\\
 s_3(x,y)&=\left(1-x,\frac{(1-x)y}{y-x}\right),\\
 s_4(x,y)&=(y,x).
 \end{aligned}
\end{equation}
They satisfy the Coxeter relations for $S_5$. In particular they
give an $A_5$ subgroup acting on two arguments, without claiming
that these are Mobius transformations of either argument separately.

This geometry occurs in the transformation theory of Appell's
$F_1$, not merely in an artificial invariant function.
Horikawa's permutation theorem for Lauricella $F_D$ specializes
to $S_5$ transformations in two variables~\cite{Horikawa}.
In general the transformations permute exponent parameters and
carry gauge factors; they relate local solution spaces rather
than preserve a chosen Taylor germ.

There is a fixed-parameter example. Taking all five exponent
parameters $\alpha_j=3/5$ in that theorem gives the system of
\begin{equation}\label{eq:symmetric-Appell}
 F_1(3/5;2/5,2/5;6/5;x,y)
 =\sum_{m,n\ge0}
 \frac{(3/5)_{m+n}(2/5)_m(2/5)_n}
 {(6/5)_{m+n}m!n!}x^my^n.
\end{equation}
The permuted parameters coincide, so the differential system is
$S_5$-covariant after algebraic gauge factors, and hence also
$A_5$-covariant. This is an argument action distinct from its
monodromy. The complete orbit-coordinate analysis and a symmetry-preserving
parameter family are developed in \cref{sec:appell-quotient} and \cref{sec:appell-family}.
The full system covariance remains distinct from invariance of the
selected germ under its exhibited subgroup.

\subsection{Infinite modular covariance}

The theta series $\Theta(\tau)=\sum_{n\in\mathbb Z}
e^{\pi i n^2\tau}$, $\operatorname{Im}\tau>0$, has coefficient
sequence \OEIS{A000122} in $q=e^{\pi i\tau}$. It satisfies
\[
 \Theta(\tau+2)=\Theta(\tau),\qquad
 \Theta(-1/\tau)=(-i\tau)^{1/2}\Theta(\tau).
\]
These are covariance relations for the infinite theta subgroup
generated by $\tau\mapsto\tau+2$ and $\tau\mapsto-1/\tau$,
with the usual multiplier, not rational substitutions in
$q$~\cite{DLMF}. Thus the finite projective groups on a line
do not delimit possible discrete argument groups. Which such
actions lead to useful integer triangles and compatible
differential hierarchies remains a separate construction problem.

\section{An Appell function in rational orbit coordinates}\label{sec:appell-quotient}

\subsection{The fixed germ and its argument action}
Set
\[
 F(x,y)=F_1(3/5;2/5,2/5;6/5;x,y),\qquad F(0,0)=1.
\]
Write $\Omega=(1-x)(1-y)$. Classical transformations of Appell's
function~\cite{DLMF} give
\begin{align}
 F(x,y)&=F(y,x),\\
 F(x,y)&=(1-x)^{-3/5}
 F\left(\frac{x}{x-1},\frac{y-x}{1-x}\right),\\
 F(x,y)&=\Omega^{-2/5}
 F\left(\frac{x}{x-1},\frac{y}{y-1}\right).
\end{align}
All roots are the analytic germs equal to one at the origin.
Let $s,t,h$ denote the respective substitutions. They satisfy
\[
 s^2=t^2=h^2=1,\quad (st)^3=1,\quad sh=hs,\quad th=ht.
\]
Their group is $S_3\times C_2$ of order twelve. The computations
verify these identities exactly and exhibit an orbit of twelve
points, ruling out a smaller quotient. This is a subgroup
preserving the selected Taylor germ up to its specified gauge.
It is not asserted to be maximal.

\begin{proposition}[Removing the multipliers]
The analytic germ $\Psi=\Omega^{1/5}F$ is invariant under this group.
\end{proposition}
\begin{proof}
The factors transform as
\[
 \Omega\circ s=\Omega,\quad \Omega\circ t=\frac{\Omega}{(1-x)^3},\quad
 \Omega\circ h=\Omega^{-1}.
\]
Combining these identities with the three Appell transformations
proves the assertion, with the fixed local root conventions.
\end{proof}
These identities give an honest weighted-composition action on
analytic germs at the origin. After the displayed gauge the
distinguished germ is an invariant vector. This local statement
is separate from full $S_5$ covariance of the differential
system and from its monodromy~\cite{Horikawa}.

\subsection{The rational quotient and its ramification}
Put
\[
 e_1=3-x-y,\quad e_2=3-2x-2y+xy,\quad e_3=\Omega,
\]
\begin{equation}\label{aq:eq:invariants}
 I=\frac{e_1e_2}{e_3},\qquad
 J=\frac{e_1^3}{e_3}+\frac{e_2^3}{e_3^2}.
\end{equation}
These generate the invariant rational function field. Indeed,
for the projective triple $(1,1-x,1-y)$ the $S_3$ action
permutes entries up to a common scale. Its invariant field is
$\mathbb C(I,A)$, where $A=e_1^3/e_3$. The remaining involution
inverts that triple, fixes $I$, and sends $A$ to $I^3/A$.
Its fixed field is therefore $\mathbb C(I,J)$ with
$J=A+I^3/A$.

The local coordinates used for the differential calculation are
\begin{equation}\label{aq:eq:local}
 u=I-9,\qquad v=I^2+18I-4J-27.
\end{equation}
They satisfy
\begin{equation}\label{aq:eq:discriminant}
 v=\frac{x^2y^2(x-y)^2}{\Omega^2}.
\end{equation}
The origin maps to $(I,J)=(9,54)$, or $(u,v)=(0,0)$.
Although the original map is ramified there, $u,v$ are regular
analytic coordinates on its local quotient.

Here is a local justification of that last assertion. Take the
three analytic logarithms of $(1,1-x,1-y)$ and subtract their
mean. Permutations then act linearly on the centered logarithms,
while inversion negates them. This linear action on a plane is
the dihedral reflection group of order twelve, with basic
invariant degrees two and six. The leading terms of $u,v$ are
\[
 u=2(x^2-xy+y^2)+O(\|(x,y)\|^3),\qquad
 v=x^2y^2(x-y)^2+O(\|(x,y)\|^7).
\]
These are independent basic invariants of that linear action;
hence $u,v$ are analytic coordinates on the quotient. Consequently
there is a holomorphic germ $G$, not just a generic meromorphic
function, such that
\begin{equation}\label{aq:eq:descent}
 F(x,y)=\Omega^{-1/5}G\bigl(u(x,y),v(x,y)\bigr).
\end{equation}
In the notation of the original invariant presentation,
$\Psi=\Phi(I,J)$ and
\[
 G(u,v)=\Phi\left(u+9,
 \frac{(u+9)^2+18(u+9)-27-v}{4}\right).
\]

\subsection{The complete descended differential system}
Start with the two standard Appell equations~\cite{DLMF},
\begin{align}
 x(1-x)F_{xx}+y(1-x)F_{xy}
 +(6/5-2x)F_x-(2/5)yF_y-(6/25)F&=0,\\
 y(1-y)F_{yy}+x(1-y)F_{xy}
 +(6/5-2y)F_y-(2/5)xF_x-(6/25)F&=0,
\end{align}
and the mixed relation of the full rank-three system,
\[
 (x-y)F_{xy}=\frac25(F_x-F_y).
\]
The latter also follows directly from the defining series.

Define the polynomial
\begin{equation}\label{aq:eq:P}
 P=u^4+8u^3-2u^2v-72uv+v^2-432v.
\end{equation}
\begin{theorem}[Explicit orbit-coordinate equations]
On the open set $vP\ne0$, the gauged Appell system is equivalent
to the following three equations:
\begin{equation}\label{aq:eq:uu}
 \begin{aligned}
 25P\,G_{uu}={}&-2(u^2+3v)G
 -20(2u^3+11u^2-21v)G_u\\
 &+80v(3u-v)G_v.
 \end{aligned}
\end{equation}
\begin{equation}\label{aq:eq:uv}
 \begin{aligned}
 25P\,G_{uv}={}&4(u+9)G
 +5(7u^2+160u-3v+792)G_u\\
 &-10(u^3+8u^2-5uv-48v)G_v.
 \end{aligned}
\end{equation}
\begin{equation}\label{aq:eq:vv}
 \begin{aligned}
 50vP\,G_{vv}={}&-(3u^2+24u+v)G\\
 &-10(3u^3+57u^2-uv+264u-7v)G_u\\
 &-5(9u^4+72u^3-14u^2v-688uv\\
 &\hspace{2em}+13v^2-4464v)G_v.
 \end{aligned}
\end{equation}
The polynomial equations also hold for the distinguished
holomorphic germ at $(0,0)$.
\end{theorem}
\begin{proof}
In $F=\Omega^{-1/5}\Psi$, logarithmic differentiation contributes
$1/(5(1-x))$ and $1/(5(1-y))$ to $F_x,F_y$ respectively.
Apply the chain rule to $\Psi=\Phi(I,J)$, and use the three
starting equations to solve for
$\Phi_{II},\Phi_{IJ},\Phi_{JJ}$ in terms of
$\Phi,\Phi_I,\Phi_J$. All nine resulting rational coefficients
descend to $\mathbb C(I,J)$; the exact expressions are supplied
in the code and JSON data. The polynomial change
\eqref{aq:eq:local} gives \eqref{aq:eq:uu}--\eqref{aq:eq:vv}.

Equivalence holds wherever the original coordinates and the
quotient connection are regular. Polynomial continuation proves
the identities for the holomorphic germ across its branch point.
Independent checks establish that both first-order connection
matrices have identically zero curvature. Thus the displayed
system has rank three at a regular point, with jet basis
$(G,G_u,G_v)$.
\end{proof}
The two divisor equations are
\[
 v=I^2+18I-4J-27,\qquad P=16(J^2-4I^3).
\]
They describe poles of this quotient connection; no assertion
that every pole is singular for the selected branch is intended.

\subsection{How the Taylor branch is selected}
The point $(0,0)$ lies on both displayed divisors. It is not an
ordinary initial point for the solved Hessian equations.
Nevertheless holomorphy together with $G(0,0)=1$ selects exactly
one germ. To prove uniqueness, pull any such solution back by
\eqref{aq:eq:descent}. It becomes an analytic Appell solution at
$(x,y)=(0,0)$ with constant coefficient one. Its coefficients
are fixed recursively by
\[
 f_{m,n}=\frac{(3/5)_{m+n}(2/5)_m(2/5)_n}
 {(6/5)_{m+n}m!n!}.
\]
Existence follows from that same Appell germ and the analytic
quotient argument above.

The equations force, rather than freely prescribe,
\[
 G_u(0,0)=-\frac1{110},\qquad
 G_v(0,0)=\frac1{13640}.
\]
The first follows by evaluating \eqref{aq:eq:uv} at zero. Taking
the coefficient of $v$ in \eqref{aq:eq:vv} gives the second.
An independently reconstructed Taylor expansion is
\begin{align*}
 G(u,v)={}&1-\frac{u}{110}+\frac{u^2}{2200}
 -\frac{u^3}{31000}+\frac{v}{13640}\\
 &+\frac{17u^4}{6355000}-\frac{3uv}{254200}
 +\text{terms of higher weighted degree},
\end{align*}
with weights $\operatorname{wt}(u)=2$ and
$\operatorname{wt}(v)=6$ inherited from the original variables.
These are leading-order filtration weights, not an assertion
that $u,v$ are homogeneous functions of $x,y$.
In the original invariant coordinates,
\[
 \Phi(9,54)=1,\qquad
 \Phi_I(9,54)=-\frac1{155},\qquad
 \Phi_J(9,54)=-\frac1{3410}.
\]

A useful independent boundary check is available. Restrict
\eqref{aq:eq:uu} to $v=0$ and cancel $u^2$ to obtain
\[
 25u(u+8)g''+20(2u+11)g'+2g=0.
\]
The analytic solution normalized by $g(0)=1$ is
\begin{equation}\label{aq:eq:boundary}
 G(u,0)={}_2F_1(1/5,2/5;11/10;-u/8).
\end{equation}
This boundary is the image of coordinate collision lines; it
is not evidence that the complete two-variable function reduces
to one variable.

\subsection{Closed coefficients and two exact projections}
The quotient function admits a complete Horn-type expansion,
not merely an initial Taylor jet.
\begin{theorem}[Explicit coefficient formula]\label{aq:thm:closed}
In a neighbourhood of $(0,0)$,
\begin{equation}\label{aq:eq:closed}
 G(u,v)=\sum_{m,n\ge0}
 \frac{(1/5)_{m+2n}(2/5)_{m+2n}}
 {(11/10)_{m+3n}m!n!}
 \left(-\frac u8\right)^m\left(\frac v{256}\right)^n.
\end{equation}
\end{theorem}
\begin{proof}
Set $a=1/5$, $b=2/5$, $c=11/10$, and write
$G=\sum c_{m,n}u^mv^n$. With $\theta_u=u\partial_u$ and
$\theta_v=v\partial_v$, direct substitution of the three
solved Hessian equations proves the additional identity
\begin{equation}\label{aq:eq:Horn-first}
 \left[\theta_u(\theta_u+3\theta_v+c-1)
 +\frac u8(\theta_u+2\theta_v+a)(\theta_u+2\theta_v+b)\right]G=0.
\end{equation}
Consequently
\[
 \frac{c_{m+1,n}}{c_{m,n}}
 =-\frac{(m+2n+a)(m+2n+b)}
 {8(m+1)(m+3n+c)}.
\]
Let $d_n=c_{0,n}$. Restricting \eqref{aq:eq:vv} to $u=0$,
then dividing the polynomial identity by $v$, gives
\[
 50v(v-432)G_{vv}(0,v)
 =-G(0,v)+70G_u(0,v)-(65v-22320)G_v(0,v).
\]
The first coefficient recurrence eliminates $G_u(0,v)$
coefficientwise, and yields
\[
 \frac{d_{n+1}}{d_n}
 =\frac{(5n+1)(5n+3)(10n+1)}
 {120(n+1)(30n+11)(30n+31)}.
\]
Together with $d_0=1$, these two recurrences determine every
coefficient. Their solution is \eqref{aq:eq:closed}; none of the
denominators vanish for nonnegative indices. Existence of the
holomorphic quotient germ proves convergence locally.
\end{proof}
The second shift ratio is
\[
 \frac{c_{m,n+1}}{c_{m,n}}=
 \frac{(m+2n+a)(m+2n+a+1)(m+2n+b)(m+2n+b+1)}
 {256(n+1)(m+3n+c)(m+3n+c+1)(m+3n+c+2)}.
\]
It supplies a fourth-order Euler annihilator. No minimality
or rank assertion is made for the two Horn annihilators alone;
the complete rank-three system was established above.
The two axes now have the exact representations
\begin{align}
 G(u,0)&={}_2F_1(1/5,2/5;11/10;-u/8),\\
 G(0,v)&={}_3F_2(1/10,1/5,3/5;11/30,31/30;v/432).
\end{align}
The second identity follows from the multiplication formula
for rising factorials. After $u=-8X$, $v=256Y$, the coefficient
array is positive and rational. Positivity does not imply
integrality under a fixed rescaling, as the next section shows.

\subsection{Transcendence, Liouvillianity and denominator growth}
\begin{proposition}[A non-Liouvillian Gauss boundary]
The nonzero analytic function $G(u,0)$ is not Liouvillian over
$\mathbb C(u)$. Its differential Galois group has identity
component $SL_2(\mathbb C)$.
\end{proposition}
\begin{proof}
For the displayed Gauss function the exponent differences,
in absolute value, are $1/10$, $1/2$, $1/5$. Its projective
local monodromies therefore have exact orders $10$, $2$, $5$.
The equation is irreducible: none of $a,b,c-a,c-b$ is an integer.
Its projective group cannot be finite primitive, since the
finite primitive subgroups of $PGL_2$ are $A_4,S_4,A_5$ and none
contains an element of order ten. Nor can it be contained in
a torus normalizer: the order-ten and order-five generators
must lie in its torus, so their product relation forces the
third generator into that torus too. The representation would
then be reducible.

The classification of algebraic subgroups of $PGL_2$ now gives
full projective Zariski closure $PGL_2$. Rational local exponents
make the determinant monodromy finite, hence the connected
linear differential Galois group is $SL_2$. The finite-orbit
criterion for a nonzero Liouvillian solution excludes every
nonzero solution of this irreducible equation~\cite{Singer2009}.
\end{proof}
In particular $G$ is not algebraic: algebraic formal power
series remain algebraic after the specialization $v=0$.
This boundary obstruction alone is not being used as a proof
about arbitrary fixed-parameter ordinary differential problems.

There is also an independent arithmetic obstruction.
\begin{proposition}[Failure of global boundedness]\label{aq:prop:denom}
There are no nonzero rational constants $A,B,C$ for which
$C\,G(AU,BV)$ has integer coefficients. In particular, the
positive rational array above is not made into an integer
triangle by a single rational rescaling of its arguments and value.
\end{proposition}
\begin{proof}
Take a prime $p\equiv1\pmod {10}$ and $m=(p-1)/10$. The
coefficient $c_{m,0}$ has $p$-adic valuation exactly $-1$.
Indeed, in $(11/10)_m$ the last numerator factor is
$10m+1=p$, while all preceding factors are smaller than $p$.
The numerator factors of $(1/5)_m(2/5)_m$, and those of $m!$,
are also smaller than $p$; the remaining powers of $2$ and $5$
do not affect its valuation. There are infinitely many such
primes. Choosing one outside the finite prime support of $A,C$
leaves this denominator uncancelled in $CA^m c_{m,0}$.
This proves the assertion. Eisenstein's denominator theorem
also gives a second proof of nonalgebraicity of the axis.
\end{proof}
Index-dependent normalizations can of course define other
arrays. They change the generating function and require new
certificates; they are not covered by this obstruction.

\subsection{The classical Deligne--Mostow identification}
The full monodromy has a particularly informative classical
interpretation. Euler's representation is
\begin{equation}\label{aq:eq:Euler-period}
 F(x,y)=\frac{\Gamma(6/5)}{\Gamma(3/5)^2}
 \int_0^1
 \frac{dt}{[t(1-t)(1-xt)(1-yt)]^{2/5}}.
\end{equation}
The four finite punctures are $0,1,1/x,1/y$. At infinity, use
$t=1/s$: the differential is a nonzero constant times
$s^{-2/5}(1+O(s))\,ds$. Thus all five projective weights are
\[
 \boldsymbol\mu=(2/5,2/5,2/5,2/5,2/5),\qquad
 \sum\mu_i=2.
\]
The Deligne--Mostow integrality condition is immediate:
\[
 (1-\mu_i-\mu_j)^{-1}=5\quad(i\ne j).
\]
Here the base is the moduli space $M_{0,5}$ of \emph{labelled}
punctures, represented by $(0,1,1/x,1/y,\infty)$ modulo $PGL_2$.
We use the image of its fundamental group, without taking an
additional $S_5$ quotient. This is precisely the space $Q$ and
monodromy of paragraphs 3.7--3.10 of~\cite{DeligneMostow}.
Their Theorem 3.11, restated as Theorem 11.4, gives the lattice
in $PU(1,2)\simeq PU(2,1)$; their Lemma 11.5 gives its real
Zariski density directly. Thus no additional density theorem
is required here.
No subset of these weights sums to one, so the lattice is
cocompact; see the compactness criterion in~\cite{Deraux}.
This is the five-equal-weight case explicitly identified
in~\cite{Roulleau}, Theorem 5.

Complexifying the projective Zariski closure gives $PGL_3(\mathbb C)$.
For an explicit determinant check, write the rank-three connection
for $\mathbf f=(F,F_x,F_y)^T$ as
$\partial_x\mathbf f=A_x\mathbf f$,
$\partial_y\mathbf f=A_y\mathbf f$, and put
$P_{\mathrm{sing}}=xy(1-x)(1-y)(x-y)$. The Appell equations give
\[
 \operatorname{tr}A_x=-\frac45\partial_x\log P_{\mathrm{sing}},\qquad
 \operatorname{tr}A_y=-\frac45\partial_y\log P_{\mathrm{sing}}.
\]
Hence the determinant $W$ of a fundamental matrix satisfies
$W^5P_{\mathrm{sing}}^4\in\mathbb C^\times$. The determinant character
of the differential Galois group has finite image. Since monodromy
is a subgroup of that group and has full projective Zariski closure,
the identity component of the differential Galois group is exactly
$SL_3(\mathbb C)$. In particular the rank-three representation is
irreducible.

The quotient coordinates $(u,v)$ define a finite extension of rational
function fields, and the gauge $\Omega^{1/5}$ is algebraic. On a common
open set, after also removing the gauge branching, these operations
are finite unramified covers and change monodromy to a subgroup of
finite index. Such a subgroup has the same connected Zariski closure;
equivalently, finite algebraic base extension and an algebraic gauge
preserve the identity component of the Picard--Vessiot group, up to
conjugacy. Thus the rank-three descended connection for $G$ also has
identity component $SL_3(\mathbb C)$. Equality of the two discrete
monodromy groups is not asserted. The separate $S_5$ argument action
must not be identified with this labelled period monodromy.

\begin{theorem}[Integrable two-variable non-Liouvillianity]
Neither $F$ over $\mathbb C(x,y)$ nor $G$ over $\mathbb C(u,v)$
is Liouvillian for the respective pairs of commuting derivations.
\end{theorem}
\begin{proof}
All fields in the tower have common constant field $\mathbb C$.
A partial Liouvillian tower allows algebraic extensions, primitives
whose two partial derivatives belong to the preceding field, and
exponentials whose two logarithmic partial derivatives belong there.
Each stage is a differential field, so if it contains $F$, it also
contains $F_x,F_y$. Thus Liouvillianity of the scalar $F$ implies
Liouvillianity of the nonzero horizontal vector $\mathbf f$; a full
fundamental matrix is not being assumed Liouvillian.

We spell out the reduction used for this individual solution.
For $K=\mathbb C(x,y)$, adjoin generic differential indeterminates
$t_1,t_2$ and their ordinary derivatives, and set
$\partial_*=t_1\partial_x+t_2\partial_y$ on $K$.
Use the same generic-variable extension $L_*$ of a partial
Picard--Vessiot field $L$. Kolchin's reduction~\cite{Kolchin1952}
gives the ordinary system
\[
 \partial_*\mathbf f=(t_1A_x+t_2A_y)\mathbf f
\]
over $K_*$, with the same constant field and differential Galois group.
The constant-field assertion can also be seen from the highest generic
jet occurring in a rational element: its coefficient in a putative
constant's derivative forces independence of that jet. Repeating this
and comparing coefficients of $t_1,t_2$ gives the original common
constants.
The algebraic verification is the restriction argument in
\cite{Crespo}, Remark 3.1 and Proposition 3.7: an ordinary
automorphism sends a fundamental matrix $Y$ to $YC$, with
$C\in GL_3(\mathbb C)$, hence preserves $L$. Comparing coefficients
of the algebraically independent $t_i$ in
$\sigma\partial_*a=\partial_*\sigma a$, $a\in L$, shows that its
restriction commutes with both partial derivations. Conversely every
partial automorphism extends by fixing the generic indeterminates.
This calculation applies over the algebraically closed constants
$\mathbb C$; the formally real solvability theorem in that paper is
not being invoked.

Every step of a partial Liouvillian tower becomes an ordinary
Liouvillian step: for a primitive $b$,
$\partial_*b=t_1\partial_xb+t_2\partial_yb$ lies in the preceding
extended field, and the same calculation applies to logarithmic
derivatives. Algebraic steps remain algebraic. This is the proof
of~\cite{Crespo}, Lemma 3.13; no ordering assumption enters this
implication.

For clarity, the selected scalar $F$ is cyclic for the reduced
rank-three system. The rows expressing $F,\partial_*F,\partial_*^2F$
in the basis $(F,F_x,F_y)$ are
\[
 (1,0,0),\quad(0,t_1,t_2),\quad
 (0,\partial_*t_1,\partial_*t_2)
       +(0,t_1,t_2)(t_1A_x+t_2A_y).
\]
Their determinant has coefficient $t_1$ at $\partial_*t_2$, so is
nonzero. This cyclic change gives an ordinary scalar equation of
order three with the same irreducible Galois representation.
Singer's finite-orbit-of-lines criterion~\cite{Singer2009},
Proposition 1.5.9, now applies to its nonzero solution $F$.
Since $SL_3(\mathbb C)$ has no finite orbit of lines in its standard
representation, $F$ cannot lie in such a tower. Finally, if $G$
were partial Liouvillian, finite algebraic pullback to $(x,y)$ and
the algebraic gauge would make $F$ partial Liouvillian, giving the
same contradiction.
\end{proof}
This is not a classification over
$\overline{\mathbb C(y)}(x)$ with only $\partial_x$ acting.
Also, \eqref{aq:eq:Euler-period} is an algebraic integral in the
auxiliary variable $t$; it is not a Liouvillian primitive in
the generating-function arguments $x,y$. There is no conflict
between that integral representation and the theorem.

Three different symmetry records must therefore be kept:
\begin{itemize}
\item $S_5$: finite argument covariance of the full Appell system,
with algebraic multipliers and the appropriate continuation data;
\item $S_3\times C_2$: the exhibited order-twelve covariance of
the fixed Taylor germ, made invariant by the gauge;
\item the infinite Deligne--Mostow period monodromy in $PU(2,1)$.
\end{itemize}
The infinite monodromy is a classical identification, not a new
lattice construction. The explicit quotient equations and
closed-series coordinates organize this known analytic object
as a reference node for the proposed atlas.

\subsection{Reproducibility and place in the atlas}
From \texttt{supplementary/appell\_quotient/}, run \texttt{derive.py}, \texttt{descend.py},
\texttt{initial\_series.py}, and \texttt{verify.py} in that order.
Python and SymPy are required. The calculation checks all nine
rational pullback identities and all nine curvature entries
exactly. It independently reconstructs the weighted Taylor jet
through degree eighteen on nineteen rational lines, and verifies
the polynomial equations on that jet through weighted degree
sixteen. Nineteen distinct slopes determine every homogeneous
coefficient of degree at most eighteen, so this also certifies the
bivariate jet. These finite jet checks supplement the symbolic
change-of-variable proof; they do not replace it.

The result makes a precise bridge between an argument group,
its quotient invariants, and differential selection of a generating
function. The arbitrary invariant function allowed by functional
covariance becomes a specific holomorphic solution of an explicit
rank-three system. It is a worked reference node for the proposed
cartography, not a classification of all equivariant generating
functions. The closed coefficient formulas and the partial-differential
non-Liouvillian result are part of this completed case study.
An extension to full $S_5$ orbit coordinates is not
claimed here. Classical transformation theory and Carlson's
symmetric-average formulation~\cite{Carlson} are relevant prior
work. Novelty of this particular quotient presentation remains
unassessed.

\section{Symmetry-preserving Appell parameter chains}\label{sec:appell-family}

\subsection{The family and the common quotient}
For real $\rho>0$, define
\[
 F_\rho(x,y)=F_1(3\rho/2;\rho,\rho;3\rho;x,y),\qquad
 \Psi_\rho=\Omega^{\rho/2}F_\rho,\qquad \Omega=(1-x)(1-y).
\]
All functions and powers initially denote their analytic germs at zero, with constant value one. Classical Appell transformations~\cite{DLMF} show that $\Psi_\rho$ is invariant under
\[
 s(x,y)=(y,x),\quad
 t(x,y)=\left(\frac{x}{x-1},\frac{y-x}{1-x}\right),\quad
 h(x,y)=\left(\frac{x}{x-1},\frac{y}{y-1}\right).
\]
These substitutions generate $S_3\times C_2$. The multiplier check uses
\[
 \Omega\circ s=\Omega,\qquad \Omega\circ t=\frac{\Omega}{(1-x)^3},\qquad \Omega\circ h=\Omega^{-1}.
\]
For rational $\rho$ the gauge is algebraic. Put
\[
 e_1=3-x-y,\quad e_2=3-2x-2y+xy,\quad
 I=\frac{e_1e_2}{\Omega},\quad J=\frac{e_1^3}{\Omega}+\frac{e_2^3}{\Omega^2},
\]
\[
 u=I-9,\qquad v=I^2+18I-4J-27
   =\frac{x^2y^2(x-y)^2}{\Omega^2}.
\]
The local quotient argument of \cref{sec:appell-quotient} applies independently of $\rho$: centered logarithms of $(1,1-x,1-y)$ linearize the action to the dihedral reflection group of order twelve, and $u,v$ have basic leading degrees two and six. Thus there is a holomorphic germ
\[
 \Psi_\rho(x,y)=G_\rho(u,v),\qquad G_\rho(0,0)=1.
\]

\subsection{Closed coefficients for the entire family}
Write
\[
 a=\rho/2,\qquad b=\rho,\qquad c=(3\rho+1)/2.
\]
\begin{theorem}[Orbit-coordinate series]
For every real $\rho>0$, the normalized quotient germ is
\begin{equation}\label{af:eq:series}
 G_\rho(u,v)=\sum_{m,n\ge0}
 \frac{(a)_{m+2n}(b)_{m+2n}}{(c)_{m+3n}\,m!\,n!}
 \left(-\frac{u}{8}\right)^m\left(\frac{v}{256}\right)^n.
\end{equation}
\end{theorem}
\begin{proof}
Apply the chain rule to $F_\rho=\Omega^{-\rho/2}G_\rho$ and the rank-three Appell equations. Solving for the three quotient Hessians gives rational expressions in $\rho,u,v$; the exact expressions and their pullback certificates are supplied in the accompanying scripts. They imply
\begin{align}
 0={}&u(1+u/8)G_{uu}+v(3+u/2)G_{uv}+(v^2/2)G_{vv}\\
 &+\bigl[c+(1+a+b)u/8\bigr]G_u
   +(2+a+b)vG_v/4+abG/8.
\end{align}
If $G=\sum d_{mn}u^mv^n$, this identity yields
\[
 \frac{d_{m+1,n}}{d_{mn}}
 =-\frac{(a+m+2n)(b+m+2n)}{8(m+1)(c+m+3n)}.
\]
For $f(v)=G(0,v)$ and $g(v)=G_u(0,v)$, the $vv$ equation gives
\[
 8v(v-432)f''+2[(3\rho+4)v-864\rho-1440]f'
 +\rho^2 f+(12\rho-16)g=0.
\]
Combined with the preceding coefficient identity, this gives
\[
 \frac{d_{0,n+1}}{d_{0n}}
 =\frac{(a+2n)_2(b+2n)_2}{256(n+1)(c+3n)_3}.
\]
The two recurrences and $d_{00}=1$ give (\ref{af:eq:series}). All denominators are nonzero for $\rho>0$. Existence of the holomorphic quotient germ supplies local convergence. These are exact symbolic identities; finite Taylor checks are supplementary only.
\end{proof}
In particular,
\[
 G_\rho=1-\frac{\rho^2}{8(3\rho+1)}u
 +\frac{\rho^2(\rho+2)}{384(3\rho+1)}u^2
 +\frac{\rho^2(\rho+2)}{384(3\rho+1)(3\rho+5)}v+\cdots.
\]
The boundary projection is
\[
 G_\rho(u,0)={}_2F_1\left(\rho/2,\rho;(3\rho+1)/2;-u/8\right).
\]
The other axis is
\[
 G_\rho(0,v)={}_4F_3\left(
 \begin{matrix}\rho/4,(\rho+2)/4,\rho/2,(\rho+1)/2\\
 (3\rho+1)/6,(3\rho+3)/6,(3\rho+5)/6
 \end{matrix};\frac{v}{432}\right).
\]
Here the numerator parameter $(\rho+1)/2$ cancels the middle denominator parameter. Thus this axis is actually a ${}_3F_2$ for all $\rho>0$, not only at $\rho=2/5$.

\subsection{A cubic recursion on the quotient}
Let $\theta_u=u\partial_u$, $\theta_v=v\partial_v$, and set
\[
 A=\theta_u+2\theta_v,\qquad B=\theta_u+3\theta_v.
\]
\begin{theorem}[Parameter step]
The following identity holds for $\rho>0$:
\begin{equation}\label{af:eq:shift}
 \frac{(B+c)_3}{(c)_3}G_{\rho+2}
 =\frac{(A+a)(A+b)_2}{a\,b(b+1)}G_\rho.
\end{equation}
Both sides involve differential operators of order three. Holomorphy and the power-series interpretation of the inverse on the left uniquely determine $G_{\rho+2}$ from $G_\rho$.
\end{theorem}
\begin{proof}
On $u^mv^n$, the operators $A$ and $B$ have eigenvalues $m+2n$ and $m+3n$. Under $\rho\mapsto\rho+2$, the three series parameters change by $(a,b,c)\mapsto(a+1,b+2,c+3)$. The ratio of the corresponding coefficients in (\ref{af:eq:series}) is
\[
 \frac{(c)_3}{a\,b(b+1)}
 \frac{(a+m+2n)(b+m+2n)_2}{(c+m+3n)_3},
\]
which proves the identity coefficientwise. The eigenvalues of $(B+c)_3$ never vanish for $\rho>0$ and $m,n\ge0$.
\end{proof}
For the original starting parameter $\rho=2/5$, the next member is
\[
 F_{12/5}=F_1(18/5;12/5,12/5;36/5),\qquad
 G_{12/5}=1-\frac{18}{205}u+\frac{33}{50020}v+\cdots.
\]
The first step can also be written without normalized operator factors:
\[
 (B+11/10)_3G_{12/5}
 =\frac{1023}{16}(A+1/5)(A+2/5)(A+7/5)G_{2/5}.
\]
The recursion is a relation between distinguished solutions, not a claim that these operators intertwine all solutions of both complete rank-three systems. It does not assert minimal operator order or self-duality under $u\leftrightarrow v$. It is an infinite parameter chain of fixed differential order.

\subsection{Different analytic classes with the same argument symmetry}
Euler's representation~\cite{DLMF} reads
\begin{equation}\label{af:eq:euler}
 F_\rho=\frac{\Gamma(3\rho)}{\Gamma(3\rho/2)^2}
 \int_0^1\frac{[t(1-t)]^{3\rho/2-1}}{[(1-xt)(1-yt)]^\rho}\,dt.
\end{equation}
The following statements concern the selected germs, not algebraicity of every solution of a reducible system.

\begin{proposition}[Odd positive integers]
For $\rho=1,3,5,\ldots$, both $F_\rho$ and $G_\rho$ are algebraic.
\end{proposition}
\begin{proof}
Write $\rho=2j+1$. The integrand in (\ref{af:eq:euler}) is
\[
 R(t)\frac{dt}{\sqrt{t(1-t)}},\qquad
 R(t)=\frac{[t(1-t)]^{3j+1}}{[(1-xt)(1-yt)]^{2j+1}},
\]
with rational $R$. Substitute $t=(1-\cos\phi)/2$. The integral on $[0,\pi]$ is half the integral on $[0,2\pi]$, since the integrand depends only on $\cos\phi$. With $z=e^{i\phi}$, it is a contour integral of a rational function of $z,x,y$. The residue theorem makes it $\pi$ times an algebraic function of $x,y$, with the pole selection fixed near zero. The gamma prefactor is a rational multiple of $1/\pi$. Consequently $F_\rho$ is algebraic. The gauge is algebraic, and algebraicity descends through the finite rational quotient, proving the assertion for $G_\rho$.
\end{proof}
For example, with $r=\sqrt{1-x}$ and $s=\sqrt{1-y}$,
\[
 F_1(3/2;1,1;3;x,y)=\frac{8}{(r+s)(1+r)(1+s)}.
\]
The local square roots equal one at zero. This identity is also checked directly against the Appell equations and normalization.

\begin{proposition}[Even positive integers]
For $\rho=2,4,6,\ldots$, both germs are Liouvillian and transcendental. In fact, $F_\rho$ is a rational function of $x,y$ plus $\log(1-x)$ and $\log(1-y)$ with coefficients in $\Q(x,y)$.
\end{proposition}
\begin{proof}
For $\rho=2j$, the integrand in (\ref{af:eq:euler}) is rational in $t,x,y$. Its only finite moving poles are $1/x$ and $1/y$. Partial fractions and integration give the asserted form, and the gamma prefactor is rational. Nonalgebraicity already follows at $y=0$: the rational integrand is
\[
 \frac{t^{3j-1}(1-t)^{3j-1}}{(1-xt)^{2j}}\,dt.
\]
Its residue at $t=1/x$ is a nonzero rational function of $x$, proportional to the $(2j-1)$st derivative of the nonconstant polynomial $t^{3j-1}(1-t)^{3j-1}$ evaluated at $1/x$. Its integral therefore contains a nonzero rational multiple of $\log(1-x)$. Repeated continuation about $x=1$ gives infinitely many branches, excluding algebraicity. If the bivariate germ were algebraic, its holomorphic specialization at $y=0$ would be algebraic as well. The rational gauge and finite quotient preserve these conclusions.
\end{proof}

\subsection{The chain through the original non-Liouvillian member}
For $\rho_j=2/5+2j$, the Euler integrand differs from the original one by the rational factor
\[
 Q(t)^j,\qquad
 Q(t)=\frac{[t(1-t)]^3}{[(1-xt)(1-yt)]^2}.
\]
Thus the rank-one local coefficient system on the five-punctured sphere is unchanged: its weights are
\[
 (1-3\rho_j/2,1-3\rho_j/2,\rho_j,\rho_j,\rho_j)
 =(2/5-3j,2/5-3j,2/5+2j,2/5+2j,2/5+2j).
\]
All weights have the same residues modulo integers as at $j=0$. Equivalently, these are nonresonant integer parameter shifts of the same period system; the classical transformation and contiguity framework is discussed in~\cite{Horikawa}. The change identifies their twisted cohomology local systems. Their rank-three monodromy representation is therefore the same up to equivalence. Since that representation is irreducible and the normalized period is nonzero, every shifted period generates the same representation under continuation.

There is an elementary independent boundary check of transcendence. For these parameters the Gauss boundary has exponent differences, modulo signs and integers, $1/10,1/2,1/5$. Its irreducibility conditions remain satisfied under every shift. The same local-projective-order argument as for $j=0$ therefore gives connected group $\mathrm{SL}_2$ on that axis. In particular all two-variable members are nonalgebraic. The stronger two-derivation non-Liouvillian statement uses the full period representation, as follows.

The original equal-weight system has connected differential Galois group containing $\mathrm{SL}_3$, by its classical Deligne--Mostow identification, as detailed in \cref{sec:appell-quotient}~\cite{DeligneMostow}. Consequently every $F_{\rho_j}$, and every $G_{\rho_j}$, is non-Liouvillian in the integrable sense with both argument derivations. Here the gauge changes only by the rational factor $\Omega^j$. This conclusion uses period-system equivalence, not just the scalar recursion (\ref{af:eq:shift}), and it makes no claim about ordinary equations obtained by fixing one argument.

\subsection{Interpretation for the generating-function atlas}
There are at least three infinite chains with the same exhibited argument group: $\rho=1+2j$ is algebraic, $\rho=2+2j$ is logarithmic Liouvillian but transcendental, and $\rho=2/5+2j$ is non-Liouvillian. All use the same orbit coordinates and the same cubic parameter-step formula. Thus the argument group is a useful organizing datum but does not classify analytic type.

The full equal-weight $S_5$ system covariance is a separate datum: equality of the five displayed weights occurs only at $\rho=2/5$ within this real family. Integer-shift equivalence of period representations must not be confused with equality of raw parameter tuples or invariance of one Taylor branch under every system transformation.

The construction supplies explicit neighbouring nodes and directed chains for the atlas. A hierarchy with increasing differential order and an imposed self-dual recursion remains a distinct problem. We do not infer such a hierarchy from parameter shifts alone. The code records general-parameter rational identities, coefficient recurrences, and independent finite-jet checks; these supplement the proofs above rather than replace their analytic scope.

\section{Icosahedral argument invariance and a degree-twenty diagonal}\label{sec:icosahedral-diagonal}

\subsection{An invariant rational function with a projective argument action}
Let $\varphi=(1+\sqrt5)/2$, and orient an icosahedron with vertex set
\[
 \mathcal V=\{(0,\pm1,\pm\varphi),(\pm1,\pm\varphi,0),(\pm\varphi,0,\pm1)\}.
\]
All signs in each pair are independent. The sixty rotations $R=(r_{ij})$
act faithfully on the affine chart $[X:Y:Z]=[x:y:1]$ by
\[
 g_R(x,y)=\left(
 \frac{r_{11}x+r_{12}y+r_{13}}{r_{31}x+r_{32}y+r_{33}},
 \frac{r_{21}x+r_{22}y+r_{23}}{r_{31}x+r_{32}y+r_{33}}\right).
\]
This is an $A_5$ action on arguments, not a monodromy assertion.
Set $Q_2=X^2+Y^2+Z^2$ and
\begin{align*}
 P_6={}&X^6+Y^6+Z^6\\
 &+\frac34(5-\sqrt5)(X^4Y^2+Y^4Z^2+Z^4X^2)\\
 &+\frac34(5+\sqrt5)(X^2Y^4+Y^2Z^4+Z^2X^4).
\end{align*}
The exact identity
\[
 P_6=\frac{\sum_{\mathbf v\in\mathcal V}(\mathbf v\cdot\mathbf X)^6}
 {4(1+\varphi^6)}
\]
proves invariance of $P_6$; $Q_2$ is invariant because the rotations are
orthogonal. Hence
\begin{equation}\label{eq:ico-invariant-parent}
 \mathcal F(x,y)=\frac{Q_2(x,y,1)^3}{2Q_2(x,y,1)^3-P_6(x,y,1)}
\end{equation}
satisfies $\mathcal F\circ g_R=\mathcal F$ as an identity of rational
functions. The common homogeneous degree six cancels the chart multiplier.
Its denominator at zero is one, so it has an ordinary two-variable Taylor
series with constant coefficient one. The group need not fix this center;
the invariant identity relates the corresponding charts and continuations.
No assertion that $A_5$ is the full birational stabilizer is intended.

On the line $x=y$, the specialization $x^2=2z$ gives
\[
 \mathcal F(\sqrt{2z},\sqrt{2z})=
 \frac{(1+4z)^3}{1+9z+66z^2+52z^3}
 =1+3z-45z^2+219z^3+843z^4+\cdots.
\]
This line specialization differs from the coefficient diagonal below.
No OEIS identifier has been established for either sequence.

\subsection{OEIS neighbours from graded invariant spaces}
There are already classical OEIS nodes associated with this invariant
structure. They count dimensions of graded spaces, rather than the Taylor
coefficients of the invariant function \eqref{eq:ico-invariant-parent}.
For \OEIS{A325488}, \OEIS{A008651}, and \OEIS{A008672}, respectively,
\begin{align*}
 H_{I_h}(t)
 &=\frac1{(1-t^6)(1-t^{10})},\\
 H_I(t)
 &=\frac{1+t^{15}}{(1-t^6)(1-t^{10})},\\
 M_{I_h}(t)
 &=\frac1{(1-t^2)(1-t^6)(1-t^{10})}.
\end{align*}
The first two describe invariant harmonic spaces for the full icosahedral
and rotational groups, respectively; the third is the full polynomial
invariant Hilbert series for the group including central inversion.
The degree-two, six and ten generators explain the last denominator.
These are certified neighbouring invariant-theory nodes, not established
specializations of our particular $\mathcal F$. The numerical search did
not establish an OEIS identifier for its line section or coefficient
diagonal; no absence or novelty conclusion follows from that search.

\subsection{The rational parent and the selected diagonal}
Put $r=\sqrt5$, $a=3(5-r)/4$, $b=3(5+r)/4$, and define
\[
 Q=1+2u+2v,
\]
\[
 P=1+8u^3+8v^3+a(8u^2v+4v^2+2u)+b(8uv^2+2v+4u^2).
\]
Our rational parent in the scaled square coordinates is
\[
 R(u,v)=\frac{Q^3}{H(u,v)},\qquad H=2Q^3-P.
\]
Explicitly,
\begin{align}
 H={}&1+\frac{9+3r}{2}u+\frac{9-3r}{2}v
 +(9-3r)u^2+48uv+(9+3r)v^2\\
 &+8u^3+(18+6r)u^2v+(18-6r)uv^2+8v^3.
\end{align}
For the invariant parent in \cref{eq:ico-invariant-parent}, $R(u,v)=\mathcal F(\sqrt{2u},\sqrt{2v})$. This is a change to squared coefficient coordinates, not a claim that the original projective action becomes birational in $u,v$.

The studied series is
\begin{equation}\label{id:eq:D}
 D(z)=\sum_{n\ge0}[u^nv^n]R(u,v)z^n
     =\sum_{n\ge0}4^n[x^{2n}y^{2n}]\mathcal F(x,y)z^n.
\end{equation}
Its initial coefficients are
\[
 1,-60,2124,188136,-30217332,1053711288,
 159953465016,-23103121766832,\ldots.
\]
All coefficients are integers. Indeed, the coefficients of $R$ lie in the ring of integers $\mathbb Z[(1+\sqrt5)/2]$: both numerator and denominator do, and $H(0,0)=1$. Conjugation $r\mapsto-r$ interchanges $u,v$, so it fixes every diagonal coefficient. A rational algebraic integer is an integer. No nonnegative counting interpretation is asserted.

The parent was constructed from degree-two and degree-six icosahedral invariants. The projective $A_5$ action and classical degree-two, six and ten invariant structure are described in~\cite{Calvo}. That argument symmetry is separate from the diagonal monodromy computed below.

\subsection{Exact residues and algebraicity}
Write
\[
 h(t,z)=t^3H(t,z/t),\qquad n(t,z)=(2t^2+t+2z)^3.
\]
The sextic is
\begin{align}
 h={}&8t^6+(9-3r)t^5+
 \left((18+6r)z+\frac{9+3r}{2}\right)t^4\\
 &+(48z+1)t^3+
 \left((18-6r)z^2+\frac{9-3r}{2}z\right)t^2\\
 &+(9+3r)z^2t+8z^3.
\end{align}
For generic small nonzero $z$, let $t_1,t_2,t_3$ be the three roots tending to zero. They have size $O(z)$; the other three approach the nonzero roots of $H(t,0)$. Define all six residues by
\[
 s_i(z)=\frac{n(t_i,z)}{t_i h_t(t_i,z)},\qquad 1\le i\le6.
\]
\begin{proposition}[A specified algebraic branch]
The diagonal is exactly
\begin{equation}\label{id:eq:residues}
 D(z)=1+s_1(z)+s_2(z)+s_3(z),\qquad
 \sum_{i=1}^6s_i=0.
\end{equation}
\end{proposition}
\begin{proof}
Constant-term extraction gives
\[
 D(z)=\frac1{2\pi i}\int_{|t|=\epsilon}
           \frac{n(t,z)}{t h(t,z)}\,dt
\]
for small $z$ and a fixed sufficiently small $\epsilon$. Inside the contour are $t=0$ and precisely the three small roots. The residue at zero is one, since $n(0,z)=h(0,z)=8z^3$. At infinity the residue is minus one, since numerator and denominator sextics have equal leading coefficient. The residue theorem proves both identities.
\end{proof}
Thus algebraicity follows immediately, as in the classical bivariate rational diagonal theorem~\cite{Hautus}. An elliptic kernel curve does not turn this particular rational contour integral into a transcendental elliptic period: it is a finite sum of algebraic residues.

\subsection{The sextic covering has full symmetric monodromy}
\begin{theorem}[Kernel monodromy]
The covering defined by $h(t,z)=0$ has geometric monodromy $S_6$ over $\mathbb C(z)$.
\end{theorem}
\begin{proof}
Consider the projective cubic obtained by homogenizing $H(u,v)=0$. It is smooth. An exact certificate is supplied by reduction modulo $1009$, using $\sqrt5=244$: the three homogeneous partial derivatives have a zero-dimensional homogeneous ideal, so their only affine common zero is the origin. Hence the reduction is projectively smooth, which certifies characteristic-zero smoothness. A smooth plane cubic is geometrically irreducible, giving a connected covering.

On this cubic the function $z=uv$ has degree six. The leading homogeneous cubic has three distinct roots, none on $u=0$ or $v=0$, because its one-variable discriminant is $-919296$. At each of the three points at infinity, $uv$ has a pole of order two. The fiber over zero consists of six distinct points on the two axes: the axis cubic discriminant is $-14364$, and $H(0,0)=1$. There is no ramification over zero.

The sextic discriminant is a nonzero constant times $z^6B(z)$, where
\begin{align}
 B(z)={}&296772173824z^9+837257527296z^8
 -568041652224z^7\\
 &-3730496876544z^6-1222472936448z^5
 -128532904704z^4\\
 &-7254291264z^3-247501008z^2-2283876z-17689.
\end{align}
The exact identities $\gcd(B,B')=1$ and $B(0)\ne0$ show that each of the nine finite nonzero branch points has one simple ramification, hence a transposition as local monodromy. The factor $z^6$ comes from the collision in the eliminated $t$ coordinate, not ramification of the normalized curve over zero.

All finite branch loops are therefore transpositions. Their product determines the loop at infinity, so they generate the entire connected monodromy group. A transitive permutation group generated by transpositions is the full symmetric group. This proves $S_6$. The ramification count $9+3=12$ also agrees with Riemann--Hurwitz for the genus-one curve and a degree-six map.
\end{proof}

\subsection{A compact equation of exact degree twenty}
\begin{theorem}[Degree and geometric Galois closure]
The series $D$ has degree exactly twenty over both $\mathbb C(z)$ and $\mathbb Q(z)$. Its geometric normal closure has group $S_6$, acting on the twenty three-element subsets of six labels. In particular $D$ is algebraic and Liouvillian, but is not expressible by radicals over $\mathbb C(z)$ or $\mathbb Q(z)$.
\end{theorem}
\begin{proof}
The possible continuations of (\ref{id:eq:residues}) are
\[
 1+\sum_{i\in S}s_i,\qquad S\subset\{1,\ldots,6\},\quad |S|=3.
\]
They are all distinct. Here is an exact good-reduction certificate, not a floating-point comparison. At $p=1009$, $\sqrt5=244$, and $z=115$, the six distinct roots of $h$ are
\[
 42,124,174,195,456,739,
\]
and their respective residues are
\[
 891,630,170,387,376,573\pmod {1009}.
\]
The twenty triple sums are pairwise distinct modulo $1009$; the script records and checks each one. Consequently no equality between two triple sums can hold identically in characteristic zero. Full $S_6$ monodromy now gives orbit size $\binom63=20$ and stabilizer $S_3\times S_3$. The action on three-subsets is faithful, so its geometric normal closure has group $S_6$.

For rational descent, conjugating $\sqrt5$ interchanges $u,v$. In residue coordinates this is $t\mapsto z/t$, which negates residues and permutes the six roots. Write $\sigma$ for this constant-field conjugation and $\tau$ for the induced permutation of root labels, so that $\sigma(s_i)=-s_{\tau(i)}$. Since $\sum_i s_i=0$,
\[
 \sigma\left(\sum_{i\in S}s_i\right)
 =-\sum_{i\in\tau(S)}s_i
 =\sum_{i\in(\tau(S))^c}s_i.
\]
The map $S\mapsto(\tau(S))^c$ permutes the twenty three-element subsets. Thus the monic polynomial
\begin{equation}\label{id:eq:poly}
 \mathcal P(z,Y)=\prod_{|S|=3}\left(Y-1-\sum_{i\in S}s_i(z)\right)
\end{equation}
belongs to $\mathbb Q(z)[Y]$. It has degree twenty and annihilates $D$. This proves the rational field-degree assertion too. Its geometric Galois group is nonsolvable, excluding radicals; all algebraic functions remain Liouvillian by definition.
\end{proof}
Equation (\ref{id:eq:poly}) has an explicit determinant presentation without listing a large expanded polynomial. Let $C$ be the matrix of multiplication by $t$ on the basis $1,t,\ldots,t^5$ of $\mathbb Q(\sqrt5,z)[t]/(h)$. Put
\[
 M=(2C^2+C+2zI)^3\,[C h_t(C,z)]^{-1}.
\]
Its eigenvalues are $s_1,\ldots,s_6$. Let $M^{[3]}$ be the additive third compound: on $\bigwedge^3K^6$ it acts by applying $M$ to each of the three factors and summing. Then the concrete algebraic equation is
\[
 \boxed{\det\bigl((Y-1)I_{20}-M^{[3]}\bigr)=0.}
\]
This specifies every coefficient using only the displayed sextic and rational matrix operations. An expanded polynomial is not claimed to be included. The branch is fixed unambiguously by the three-small-root prescription, with $D(0)=1$ and $D'(0)=-60$.

\subsection{Minimal differential orders and the atlas}
\begin{proposition}
The minimal homogeneous linear differential equation over $\mathbb C(z)$ has order five for $D-1$, and order six for $D$. The monic minimal operators descend to $\mathbb Q(z)$.
\end{proposition}
\begin{proof}
The equivariant map $\mathbb C^6\to\langle s_1,\ldots,s_6\rangle$ sends the coordinate vectors to the residues. Their sum is zero and they are not all zero. The standard five-dimensional representation of $S_6$ is irreducible, so this is the only constant linear relation. The triple sums span that standard representation. They contain no invariant constant function. Adding the constant one therefore increases the span of all continuations from five to six.

For an algebraic function, the dimension of the constant-linear span of its continuations equals its minimal homogeneous differential order: a basis constructs the operator by its Wronskian, and continuation invariance makes the coefficients rational. The normalized minimal operators are unique. Since $D$ has rational Taylor coefficients, constant-field conjugation fixes these operators, proving descent to $\mathbb Q(z)$. We establish their orders here; their expanded coefficients have not been computed.
\end{proof}

This example separates three records: the $A_5$ symmetry of the parent's arguments, the $S_6$ monodromy of the sextic coefficient-extraction covering, and the degree-twenty algebraic function selected by the diagonal contour. It also distinguishes algebraicity, Liouvillianity, and solvability by radicals. The first two hold here; the third fails. No identification of this signed coefficient sequence with an OEIS entry is asserted, and no novelty claim is made for the general residue method or finite-group invariant theory.

The scripts certify the exact discriminant, smooth reduction, distinct residue sums, and forty-five integer coefficients. A high-precision evaluation of the three-small-root formula independently agrees with the coefficient series. The finite numerical check supplements the exact proofs; it does not certify the degree or monodromy by itself.

\section{A reproducible finite atlas}

\subsection{What the register counts}
The register in \texttt{supplementary/oeis/} records 50 relations
for 37 distinct OEIS identifiers. A row specifies a parent or family,
an operation, an indexing convention and the mathematical certificate.
An identifier may occur several times. Of the 37 identifiers, 27 occur
once, nine occur twice and one occurs five times. Thus ten entries
have more than one recorded construction. This count is relative to
the chosen register. It neither counts independent proofs nor measures
the size of a minimal generating set.

For example, \OEIS{A000108} occurs as the one-arity function $C_2$,
the axis $H_{2,q}(z,0)$, the initial member $B_2$, the coefficientwise
limit of $A_d$ and the row-sum series $N(z,1)$. Conversely, a single
array can lead to different analytic classes. From \OEIS{A383453}
one reaches \OEIS{A034015} by row summation and \OEIS{A383440} by
diagonal extraction. Only the latter requires the obstruction
transferred in \eqref{eq:geode-binary}.

The register separates the formula proving a relation from finite
coefficient checks, source indexing and bibliographic cross-references.
A cross-reference alone certifies no extraction. The accompanying
tables record 15 applications of results and 14 intersections or
transfers between families. The verifier reconstructs 1,176 coefficients
across the 37 identifiers, counting each recorded prefix once, and
compares all 50 constructions with their prefix fingerprints.
The supplement documents the sources, lengths and offsets, including
the separate secondary check for \OEIS{A063018}.
The eleven-entry count in \cref{tab:OEIS} is a restricted example
within this register. Entries mentioned solely for context are excluded.

\subsection{Computations and reproducibility}

The supplementary code implements exact arithmetic and stores the
operation that produced each sequence. The current finite scope is:
\begin{itemize}
\item the one-arity families and companions for $p=2,\ldots,6$;
\item the six pairs $\{p,q\}\subset\{2,3,4,5\}$, their $H,K,J$
triangles through total internal degree $12$, and their principal
rays through index $12$;
\item the primitive positive directions $(u,v)$ with
$1\le u,v\le3$, giving seven directions for each pair and
$42$ ray series in total;
\item the two chains $A_d,B_d$ for $d=2,\ldots,6$ through $z^{12}$,
and a three-arity section with arities $\{2,3,4\}$;
\item exact power-sum factorial and Hadamard-power checks, including
the shared polynomial reflection identities and the squared-Narayana
certificates;
\item the degree-six icosahedral tree section, its first forty
coefficients, six forest powers, and exact covering certificates.
The completed argument-action case studies add the Appell quotient
system and its parameter chains, plus the degree-twenty integer diagonal
of the rational icosahedral invariant. Their exact certificates are in
the subdirectories \texttt{appell\_quotient}, \texttt{appell\_family}
and \texttt{icosahedral\_diagonal} of the supplement.
The argument-action supplement also checks the mixed-arity forest
triangle, its weighted projection, and the displayed finite-group
relations.
\end{itemize}

The coefficient construction is checked against independent
iteration of the defining implicit equations. Powers and logarithms
are checked by formal multiplication and binomial or logarithmic
expansion. The differential identities are checked coefficientwise,
and the cubic elimination identities symbolically.
These finite checks control the implementation; the proofs above
establish the corresponding infinite identities.

The ray invariant in \cref{prop:raycoincidences} yields
ten groups containing more than one ray in this finite domain.
The complete groups, not merely their initial values, are recorded
in \texttt{slices\_data.json}. This is a list of sufficient certified
coincidences; no completeness claim for all possible ray identities
is made.

The main reproducibility commands, run from the supplementary
directory, are
\begin{quote}\small\ttfamily
python atlas.py --output atlas\_data.json\\
python mixed.py --output mixed\_data.json\\
python slices.py --output slices\_data.json\\
python reciprocal\_hierarchy.py\\
python cyclic\_transfer.py\\
python classical\_nodes.py\\
python ray\_galois.py\\
python array\_hierarchies.py\\
python icosahedral\_tree.py\\
python argument\_groups.py\\
python narayana\_squares/verify.py\\
python oeis/verify.py
\end{quote}
Python and SymPy are required; the scripts themselves perform no
network requests. OEIS identifications are curated from exact
defining formulas or equations. For the noncentral positive rays,
separate OEIS entries were not established in this search.
This is not evidence that the sequences are absent from the database.

\section{Conclusions and further directions for OEIS cartography}

The results establish a working form of cartography for specified
families: exact coefficient identities supply the edges, while selected
germs and extraction rules fix what the nodes mean. In the mixed-arity
sector, a single algebraic parent leads both to algebraic fixed sections
and to uniformly non-Liouvillian positive coefficient rays. Inverse-Euler
operations supply a different mechanism, governed by exactness on an
algebraic covering. The Appell and icosahedral examples show why argument
symmetry must be recorded alongside, rather than substituted for,
monodromy and analytic class. The Geode provides a concrete transfer.
Its known path and tree interpretations identify the array, while
\eqref{eq:geode-transfer} carries a differential obstruction from
the mixed tree family to an infinite family of Geode projections.

The map records not only which functions are related, but which specified
operations preserve algebraicity, produce quadratures, or lead to
non-Liouvillian projections in the proved families. These relations
allow mathematical information to be transferred between connected
nodes instead of established independently for every sequence.
OEIS-identified nodes anchor the map in the source corpus; certified
projections without established identifiers extend it, and analytic
reference nodes test the transformation mechanisms. These roles are
distinct and do not constitute equal amounts of completed OEIS coverage.

This gives partial classifications inside declared families and under
declared operations. It does not yet give a universal equivalence relation
on generating functions or a classification of representations of all
argument groups. The functional action on a space of solutions is useful
structure, but the chosen germ and its coefficient grading contain
information that an abstract representation can forget.

The finite atlas suggests a tractable research programme.
First, extend the parent class while keeping its combinatorial
meaning: allow more arities, marked leaves or vertices, and
additional forest parameters. Second, expand the collection of
projection operations while preserving indexing and exact
certificates. Third, compare the resulting differential operators
and function fields to distinguish identities of projections
from equivalences of parent functions.

Four focused questions follow.
\begin{enumerate}
\item Within a declared finite corpus, which entries have shared
parents, and which factorial-ratio ray coincidences admit a complete
classification with exact indexing certificates?
\item Beyond the proved non-Liouvillian positive rays, what are the
full monodromy and differential Galois groups, and how do shifted
rays and cancellations change the analytic class?
\item Which rational inverse-Euler parameters give exact
differentials on the Kummer coverings, beyond the classified integer
parameters and the first elliptic obstruction?
\item Which argument actions and compatible differential systems
extend the reciprocal-root families, preserve distinguished branches,
or relate their projections to other known hierarchies?
\end{enumerate}

A focused next objective is to fix a compatible parameter family
$\{F_\lambda\}_{\lambda\in\Lambda}$, including its normalization, and
determine the loci
\[
 \mathcal A=\{\lambda:F_\lambda\text{ is algebraic}\},\qquad
 \mathcal L=\{\lambda:F_\lambda\text{ is Liouvillian}\},
 \qquad \mathcal A\subseteq\mathcal L,
\]
over the declared base field and with the declared derivations. One
should then describe how certified parameter shifts and extraction
operations act on these loci. This is the parameter-classification form of the analytic task,
not a third independent requirement on the atlas. The article already
provides three levels of progress. For the fixed half-Euler family
\[
 (2\theta_z+1)U_c=\frac{1+cz}{(1-z)^2},\qquad U_c(0)=1,
\]
\cref{cor:residue-tuning} gives all algebraic parameters ($c=1$)
and all Liouvillian parameters (every $c\in\C$). Integer
inverse-Euler companions admit a complete classification in their
specified sector, whereas rational parameters are governed by an
exactness criterion on an algebraic curve. Those quadratures use
one derivation with the other parameters held constant. The three
Appell chains give partial information in a more complicated family,
with Liouvillianity there stated for both commuting derivations;
they do not classify its full parameter space.
Neither finite rank nor holomorphy alone implies that such loci are
finite, discrete, or arithmetic lattices. In this precise sense a search
for distinguished parameter values is a useful guiding analogy with
arithmetic classification, rather than a general Diophantine theorem.

The symmetry records suggest a further, separate characterization
problem: for a specified functional covariance system, determine
compatible differential operators and the initial data that select
a distinguished generating function. A differential recursion is
an additional coefficient constraint, not merely an assumption of
smoothness. General solutions of the functional system may retain
arbitrary functions of quotient invariants. Existence, uniqueness,
and the operator freedom should be studied after the system and
regularity class have been fixed.

Another extension is to add tetrahedral and octahedral algebraic
hypergeometric examples, using their known coverings as controlled
reference nodes~\cite{Vidunas}. The icosahedral tree section in
\cref{prop:ico-tree} already supplies one explicit polyhedral
node and an edge to the parent atlas. The finite groups
$C_n,D_n,A_4,S_4,A_5$ describe finite Mobius actions on a projective
line; they are not a classification of all two-variable birational
actions. For each candidate one must distinguish argument covariance,
monodromy, and preservation of a normalized branch, and find an
explicit link to the existing atlas before drawing an edge.
The rational invariant in \cref{sec:icosahedral-diagonal} supplies a
separate explicit two-argument $A_5$ action. It is not identified with the
mixed-arity tree lift of the degree-six section. Finding compatible
self-dual differential operators and combinatorial links between these
parents remains a further task.

\subsection{Exactly solved statistical models as reference nodes}
Exactly solved statistical models provide natural reference nodes of the
same garden. The object attached to a node must be a specified function:
a finite-volume partition function, a transfer eigenvalue, a thermodynamic
pressure, or a chosen observable. The volume limit, physical branch,
variables, and expansion point are part of its record. Analytic type is
assigned to that function in those variables, not to an entire model.
The following examples indicate placements for a later physical atlas;
no new solutions or complete hierarchy identifications are claimed here.
\begin{enumerate}
\item \emph{One-dimensional Ising chain.} In Boltzmann variables
$a=e^K$, $b=e^h$, the transfer matrix is
\[
 T=\begin{pmatrix}ab&a^{-1}\\a^{-1}&a/b\end{pmatrix}.
\]
Its leading eigenvalue is algebraic, while the dimensionless bulk pressure
is $\log\lambda_+$. Thus an elementary algebraic node and a logarithmic
Liouvillian node belong to the same physical construction. Finite-chain
partition functions follow from powers of $T$.
\item \emph{Square-lattice Ising model at zero field.} Onsager's bulk
free energy and the elliptic-integral expressions for its thermal
observables place these functions near the period and integral sector
of the atlas~\cite{Onsager1944}. In contrast, the spontaneous magnetization
on the isotropic low-temperature branch is algebraic in
$u=\sinh(2K)$:
\[
 M(u)=(1-u^{-4})^{1/8},\qquad u>1,
\]
as in Yang's exact result~\cite{Yang1952}. These are distinct nodes.
Kramers--Wannier duality supplies another argument-transformation record;
its covariance and branch action must be specified for each observable.
The zero-field thermodynamic solution does not assign the same status
to every correlation or response function.
\item \emph{Close-packed dimers.} For a finite planar graph, the weighted
partition function has a Pfaffian representation. The square-lattice
solution and its thermodynamic limit give a route from finite combinatorial
partition polynomials to bulk free-energy functions~\cite{Kasteleyn1961}.
These are determinant/Pfaffian reference nodes, with boundary conditions
and limits retained explicitly.
\item \emph{Hard hexagons.} Baxter's exact triangular-lattice exclusion
gas and the Rogers--Ramanujan-type product identities provide reference
nodes in the $q$-series and infinite-product sector~\cite{Baxter1980,Andrews1981}.
The activity and product parameter are different coordinates; the chosen
phase and parametrization must be recorded before assigning analytic type.
\end{enumerate}
The GWW hierarchy already supplies a matrix-model connection to the
present constructions. Jansen and Kolesnikov~\cite{JansenKolesnikov}
likewise relate logarithmic Catalan functions to a one-dimensional rod
gas. Together these examples suggest cross-connections between physical
observables, combinatorial parents, and special functions. Exact
solvability alone does not prescribe a common argument group or a common
analytic class. A systematic identification of their projections and
compatible hierarchies is reserved for later work.

The completed Appell example makes the functional-system perspective
concrete: covariance leaves functions of orbit invariants arbitrary, while
an explicit differential system selects the normalized germ. The same
argument group supports three different analytic parameter chains.
The icosahedral diagonal gives a complementary lesson: its rational
parent has a finite argument action, whereas extraction produces an
algebraic function of degree twenty with a different finite monodromy.
A genus-one kernel in this calculation does not itself imply an elliptic
transcendental answer, since the contour integral is a sum of algebraic
residues. Expanded coefficients of its minimal differential operators,
OEIS identifications of the new signed slices, and increasing-order
self-dual extensions of the Appell chains are left for further work.

For a future implementation, the central architectural object is a
network of parent functions, extraction recipes, certificates, and links
back to the OEIS source records. This adds a constructive navigation layer
while preserving the entry-level interpretations. A finite family may
account for many source entries, and a uniform parameter family may
account for arbitrarily many projections. Such compression is meaningful
only with the stated admissibility and certificate requirements; arbitrary
packing of unrelated coefficient tables does not supply it.

\subsection{A second phase: higher-dimensional parents and compatible faces}
The next structural step is to combine entire two-variable parents as
faces of a function with three or more arguments. For example, seek an
independently specified $H$ with
\[
 F(x,y)=H(x,y,0),\qquad G(x,z)=H(x,0,z),\qquad
 K(y,z)=H(0,y,z).
\]
The faces must agree on common edges. Even when they do, they cannot
alone determine the interior: adding $xyz\,R(x,y,z)$ changes none of them.
A combinatorial construction, a functional system, or suitable differential
recursions must supply the missing constraints. Existence, uniqueness or
controlled freedom of such higher parents is the intended subject of a
subsequent paper on number pyramids and higher-dimensional coefficient
arrays. Coefficient diagonals and other extraction operations remain
separate from geometric face restrictions. This phase is distinct from
increasing the differential order within a two-variable hierarchy.

\subsection{More distant extensions and a zeta boundary example}
The number of arguments, the class of defining operators, and the base
field are independent axes of extension. Nonlinear, difference, integral,
or infinite-order operators would require their own admissibility and
solution theories. An equation of infinite degree is not an algebraic
equation in the usual sense; its interpretation needs a specified formal
completion or analytic convergence condition. Likewise, a $p$-adic atlas
would change the coefficient field and analytic setting without necessarily
requiring infinite-order operators. These are longer-term directions,
not results or implementation requirements of the present phase.

The Riemann zeta function is a useful boundary node, rather than an
obstruction to the architecture. Its Dirichlet-series representation
$\zeta(s)=\sum_{n\ge1}n^{-s}$ for $\operatorname{Re}s>1$ encodes the same
coefficient sequence as the ordinary series $1/(1-z)$, but by a different
transform. These must be different typed constructions in an atlas.
As a function of $s$, $\zeta$ is differentially transcendental over
$\mathbb C(s)$, hence neither D-finite nor Liouvillian over that field;
see~\cite{ChiangFeng}. Nevertheless its completed function satisfies
\[
 \xi(s)=\tfrac12s(s-1)\pi^{-s/2}\Gamma(s/2)\zeta(s),\qquad
 \xi(s)=\xi(1-s),
\]
so $\xi(1/2+w)=\Phi(w^2)$ for an entire function $\Phi$.
This is a reflection quotient, although its completing factor is not
algebraic. There are also exact ordinary value-generating functions
\[
 \sum_{n\ge2}\zeta(n)z^n=-z\bigl(\psi(1-z)+\gamma\bigr),\qquad
 \sum_{n\ge1}\zeta(2n)z^{2n}=\frac{1-\pi z\cot(\pi z)}2,
 \quad |z|<1,
\]
recorded in~\cite{DLMF}. The second is Liouvillian but not D-finite,
since its meromorphic continuation has infinitely many poles. Thus a
future extension can connect analytic sectors through declared transforms,
without treating all of them as members of a finite-order differential
hierarchy. No infinite-order operator is needed merely to register this
node and these known relations.

\subsection{Scope of the present checkpoint}
This manuscript provides the proved family constructions, their analytic
separations, and reproducible certificates for a first finite atlas.
A complete navigation service and classification of all compatible
argument groups and operators remain future project objectives.
Description-length savings and computational savings are independent
evaluation questions, not prerequisites for the structural results. The higher-dimensional and broader analytic
extensions above are recorded to delimit the programme, not to enlarge the
claims of the present results.

The immediate priorities are to enlarge a declared finite corpus with
exact certificates and complete selected parameter-locus classifications.
A later implementation can separately evaluate mathematical navigation,
encoded description costs, and computation time or storage. Further
projection identities should strengthen the common architecture rather
than merely enlarge the list of examples. Higher-dimensional parents
and a general theory of compatible equivariant differential systems
remain subsequent stages.

\appendix
\section{A compact Mathematica coefficient interface}

The following definitions reproduce the basic coefficient arrays.
They avoid any choice of radicals for algebraic branches. The independent
formal-series and operator checks are supplied in the Python scripts.
\begin{verbatim}
HC[p_, q_, m_, n_] :=
  (p m + q n)!/(m! n! ((p - 1) m + (q - 1) n + 1)!)

KC[p_, q_, m_, n_] :=
  ((p - 1) m + (q - 1) n + 1) HC[p, q, m, n]

Triangle[p_, q_, cap_] :=
  Table[Table[HC[p, q, n - k, k], {k, 0, n}], {n, 0, cap}]

Ray[p_, q_, u_, v_, cap_] :=
  Table[HC[p, q, u n, v n], {n, 0, cap}]
\end{verbatim}

\end{document}